\documentclass[11pt]{article}

\usepackage[a4paper,margin=1in]{geometry}
\usepackage[T1]{fontenc}
\usepackage[utf8]{inputenc}
\usepackage{lmodern}
\usepackage{amsmath,amssymb,amsfonts,amsthm,mathtools}
\numberwithin{equation}{section}

\usepackage{enumitem}
\usepackage{microtype}
\usepackage{hyperref}
\usepackage{float}
\usepackage{graphicx}
\usepackage{booktabs}
\usepackage{caption,adjustbox}
\usepackage{array}
\usepackage{multirow}
\usepackage{longtable}
\usepackage{needspace}
\usepackage{xcolor}

\hypersetup{
  hypertexnames=false,
  hidelinks,
  pdftitle={Cohomology-Aware Randomized Trial Spaces for Structure-Preserving PDE Approximation},
pdfauthor={Haixin Wang and Fei Wang}
}

\setlist[itemize]{topsep=2pt,itemsep=2pt,parsep=0pt,leftmargin=1.5em}
\setlist[enumerate]{topsep=2pt,itemsep=2pt,parsep=0pt,leftmargin=1.8em}

\newtheorem{theorem}{Theorem}[section]
\newtheorem{lemma}[theorem]{Lemma}
\newtheorem{proposition}[theorem]{Proposition}
\newtheorem{corollary}[theorem]{Corollary}
\newtheorem{assumption}[theorem]{Assumption}
\theoremstyle{definition}
\newtheorem{definition}[theorem]{Definition}
\newtheorem{remark}[theorem]{Remark}
\newtheorem{example}[theorem]{Example}

\newcommand{\RR}{\mathbb{R}}

\newcommand{\mcA}{\mathcal{A}}
\newcommand{\mcB}{\mathcal{B}}

\newcommand{\mcD}{\mathcal{D}}

\newcommand{\mcH}{\mathcal{H}}
\newcommand{\mcK}{\mathcal{K}}
\newcommand{\mcM}{\mathcal{M}}
\newcommand{\mcT}{\mathcal{T}}
\newcommand{\mcU}{\mathcal{U}}
\newcommand{\mcV}{\mathcal{V}}

\newcommand{\mcX}{\mathcal{X}}
\newcommand{\mcZ}{\mathcal{Z}}
\newcommand{\norm}[1]{\left\lVert #1 \right\rVert}

\newcommand{\spann}{\mathrm{span}}
\newcommand{\cl}{\overline}
\newcommand{\grad}{\nabla}

\newcommand{\diver}{\nabla\!\cdot}
\newcommand{\perpgrad}{\nabla^\perp}
\newcommand{\trans}{\mathsf{T}}
\newcommand{\dd}{\mathrm{d}}

\newcommand{\Ker}{\mathrm{Ker}}

\newcommand{\range}{\mathrm{range}}
\newcommand{\dist}{\mathrm{dist}}

\DeclareMathOperator*{\argmin}{arg\,min}

\title{\textbf{Cohomology-Aware Randomized Trial Spaces for Structure-Preserving PDE Approximation}}

\author{
  Haixin Wang\thanks{School of Mathematics and Statistics, Xi'an Jiaotong University, Xi'an, Shaanxi 710049, China.
  Email: \texttt{wanghaixin@stu.xjtu.edu.cn}.}
  \and
  Fei Wang\thanks{School of Mathematics and Statistics \& State Key Laboratory of Multiphase Flow in Power Engineering,
  Xi'an Jiaotong University, Xi'an, Shaanxi 710049, China.
  The work of this author was partially supported by the National Natural Science Foundation of China (Grant No.\ 92470115).
  Email: \texttt{feiwang.xjtu@xjtu.edu.cn}.}
}

\date{}

\begin{document}

\maketitle

\begin{abstract}

A trial space can satisfy a differential constraint and the prescribed
boundary conditions exactly and still fail to approximate some admissible
fields. Consider nested finite-dimensional admissible spaces
$u_L+L_N$ with a common lift. Suppose the relative exact range $B$ is
closed and the harmonic space $H$ is finite-dimensional. 
We prove that $\bigcup_N(u_L+L_N)$
is dense in the admissible class if and only if
$\bigcup_N(L_N\cap B)$ is dense in $B$ and
$P_HL_N=H$ for all sufficiently large $N$, where $P_H$ denotes
the orthogonal projection onto $H$.
Even with a surjective harmonic projection, exact--harmonic
coupling may obstruct approximation. 
When \(P_HL_N=H\ne\{0\}\), the worst-case error in approximating unit harmonic fields by \(L_N\) is \(\|Q_N\|/\sqrt{1+\|Q_N\|^2}\), where \(Q_Ns\) is the exact component of least norm compatible with \(s\).
We develop a cohomology-aware framework that eliminates this coupling
through independent construction of the exact and harmonic spaces.
The best-approximation bound separates the lifting error, the
exact-component approximation error, and the harmonic-space gap.
Under suitable stability, domain and trace assumptions, residuals over
the computed span control this gap when the dimensions agree.
On multiply connected planar domains, continuous boundary projection
with random exterior logarithmic sources approximates a harmonic basis
almost surely under suitable sampling assumptions.
Exact representations of the harmonic measures with finite variance
yield an $O(N^{-1})$ bound on the expected squared gap for $N$ sources.
Numerical experiments with randomized neural networks illustrate
the role of harmonic components in two- and three-dimensional problems
and examine the approximation of the exact component in Stokes flow.

\end{abstract}


\medskip


\section{Introduction}

Structure-preserving approximations of PDEs often enforce
differential constraints and boundary conditions through the construction
of trial spaces. A fundamental question is whether these spaces can
approximate every admissible field.
Consider a harmonic potential on an annulus that takes different constant
values on the two boundary circles. Its gradient has zero curl and zero
tangential trace. Yet it is orthogonal to every gradient of a function
in $H_0^1$. Enlarging a trial space of such gradients cannot reduce the
error in this direction. On the torus, velocities generated by
periodic stream functions have zero mean, so they cannot approximate
a nonzero constant velocity in $L^2$.

Subtracting a compatible lift reduces the approximation problem to the
homogeneous cycle space $Z$. When the relative exact range $B$ is closed,
the Hodge decomposition $Z=B\oplus^\perp H$ separates $B$ from its
harmonic complement $H$. Let $P_B$ and $P_H$ be the orthogonal
projections onto $B$ and $H$, respectively, and consider finite-dimensional
spaces $L_N\subset Z$.
If $P_HL_N=H$ for every $N$, can we approximate every harmonic field
arbitrarily well as $N$ increases?

The answer is negative. Example~\ref{ex:coupled_non_density} gives two nested families
$L_N$ and $L_N'$ with $P_BL_N=P_BL_N'$ and $P_HL_N=P_HL_N'=H$ at
every level. For the same unit harmonic field $h$, the distance to
$L_N$ is $1/\sqrt{2}$ for every $N$, whereas the distance to $L_N'$
is $1/\sqrt{N+1}$. The two families differ in how small the exact component
can be for a prescribed harmonic projection.

The restriction of $P_H$ to $L_N$ has range $S_N=P_HL_N$ and kernel
$K_N=L_N\cap B$. Only the directions in $K_N$ can be used to adjust
the exact component without changing the harmonic component.
Theorem~\ref{thm:dual_graph_coupling} expresses the best-approximation
error in terms of a linear map that assigns to each harmonic coordinate
the exact component of least norm.
For nested spaces and finite-dimensional $H$,
Theorem~\ref{thm:topology_sensitive_density} shows that the union of
the trial spaces is dense in $B\oplus H$ if and only if
$\bigcup_N K_N$ is dense in $B$ and $S_N=H$ at some finite stage.

This analysis builds on the theory of Hilbert complexes and
finite element exterior calculus (FEEC), which relates harmonic spaces
to cohomology and provides stability results for compatible discretizations
\cite{Arnold2006Finite,Arnold2010Finite,Holst2012Geometric}.
Applications include adaptive approximation of harmonic forms
\cite{Demlow2017HarmonicForms} and the construction of cohomology bases
in three-dimensional magnetostatics \cite{AlonsoRodriguez2013Cohomology}.
Related work addresses exactness of hierarchical de Rham complexes
\cite{ShepherdToshniwal2026Exact} and local decompositions that preserve
finite element spaces \cite{FalkWinther2026Bubble}.

In neural approximations of PDEs, the choice of trial functions can
enforce boundary conditions and differential identities by construction
\cite{BadiaLiMartin2025Compatible,Longo2023De,RichterPowell2022Neural,Sukumar2022Exact}.
Hodge decompositions have also been used to learn dynamics on meshes
\cite{ZhengZhongAllenBlanchette2026Hodge}.
Here we fix the differential complex and boundary conditions and study
the spaces $L_N$ directly in $Z$. We require neither a discrete exact
sequence nor a commuting projection.

Motivated by the completeness and coupling analysis, we develop
a cohomology-aware framework for structure-preserving PDE approximation.
Given a compatible lift $u_L$ and a basis $\{h_\ell\}_{\ell=1}^{r}$ of $H$,
we construct trial fields of the form
\[
  u_N=u_L+D_{k-1}\psi_N+\sum_{\ell=1}^{r}\gamma_\ell h_\ell,
\]
where $D_{k-1}$ is the preceding differential and $\psi_N$
belongs to a finite-dimensional space of admissible potentials.
The independent choice of $\psi_N$ and the harmonic coefficients
$\gamma_\ell$ eliminates the exact--harmonic coupling.
When the lift and the harmonic fields are computed numerically,
Theorem~\ref{thm:perturbed_approximation} separates the errors in these
two approximations from the error in the exact component.
Residual estimates of the type used in FEEC \cite{DemlowHirani2014Posteriori}
control the distance of computed fields to $H$.
For a computed space of the same finite dimension as $H$,
Theorem~\ref{thm:harmonic_gap_certificate} bounds the gap under
homogeneous relative trace conditions. Proposition~\ref{prop:trace_perturbed_hodge}
treats inexact traces by a stable correction.

On multiply connected planar domains we approximate a harmonic basis
by fitting boundary data with exterior logarithmic potentials
\cite{Alves2009SourcePoints}. We consider continuous boundary projection
with i.i.d.\ sources drawn from a law with full support on the prescribed
regions. Theorem~\ref{thm:c1_random_mfs_density} shows that, almost surely,
the gap tends to zero and the computed span eventually has full rank.
If all harmonic measures admit exact representations of finite variance,
Theorem~\ref{thm:c1_gap_transfer} bounds both the expected squared gap and
the probability of rank deficiency.
For the exact component, we use the Stokes problem to show
how approximation of a clamped stream function controls the Galerkin
velocity error under exact integration.

Random-feature methods determine the linear coefficients by collocation
\cite{Calabro2021ELM,Chen2022Bridging,Dwivedi2020PIELM} or variational
testing \cite{Shang2023Randomized}. The approximation properties depend
in part on the scale of the hidden parameters \cite{Dong2022ELMHyper}.
In our experiments we use the adaptive-distribution randomized neural
network (AD-RaNN) of Yang and Wang \cite{YangWang2026ADRaNN} to select
these scales and adopt the potential representations used for
magnetohydrodynamics in \cite{Li2026Structure}.
The numerical experiments examine the roles of harmonic
enrichment, lifting, and boundary adaptation in two- and three-dimensional
problems.

\section{Constrained spaces and the canonical decomposition}
\label{sec:geometry}

This section establishes the decomposition of admissible fields
into a minimum-norm lift, a relative exact component, and a harmonic component.

\subsection{Hilbert complexes, relative subcomplexes, and cycles}

Let
\begin{equation}
	0
	\longrightarrow
	W^0
	\xrightarrow{D_0}
	W^1
	\xrightarrow{D_1}
	\cdots
	\xrightarrow{D_{m-1}}
	W^m
	\longrightarrow
	0
\nonumber
\end{equation}
be a nonnegative finite Hilbert complex in the sense of
\cite{Arnold2010Finite}.
We work over the real numbers and use complex notation only in the
Fourier representations.
At the terminal degree, we set $W^{m+1}:=\{0\}$ and take
$D_m:W^m\to W^{m+1}$ to be the zero operator with
$\mcD(D_m)=W^m$. Thus $V^m=\mcD(D_m)=W^m$, with its usual norm.
Each $D_k$ is a closed operator with domain $V^k:=\mathcal D(D_k)$ dense in $W^k$, with
$D_{k-1}V^{k-1}\subset V^k$ and $D_kD_{k-1}=0$. The graph norm
$\|v\|_{V^k}^2=\|v\|_{W^k}^2+\|D_kv\|_{W^{k+1}}^2$
makes $V^k$ a Hilbert space on which $D_k:V^k\to W^{k+1}$ is bounded.
Our main differential examples are de Rham complexes
\cite{Arnold2006Finite,Arnold2010Finite}.

\begin{definition}[Relative subcomplex]
	A family of subspaces $V_0^k\subset V^k$ is called a relative subcomplex if each $V_0^k$ is closed in $V^k$
	with respect to the graph norm and
	\[
	D_k(V_0^k)\subset V_0^{k+1},
	\qquad\text{for each } k=0,\dots,m-1.
	\]
\end{definition}

For each degree $k$, let $\Gamma^k$ be a normed trace space and
$\mcT^k:V^k\to\Gamma^k$ a bounded linear trace operator. We assume that
the kernels $V_0^k:=\ker\mcT^k$ form a relative subcomplex.
Write $V_g^k=\{u\in V^k:\mcT^ku=g\}$. Without a boundary trace, as on a torus,
take $\Gamma^k=\{0\}$, $\mcT^k=0$ and $V_0^k=V^k$.

Fix $k\in\{1,\dots,m-1\}$ and define
\begin{equation}
\mcZ_0^k:=\{z\in V_0^k:D_kz=0\},
\qquad
\mcB_0^k:=D_{k-1}(V_0^{k-1})\subset \mcZ_0^k,
\nonumber
\end{equation}
and
\begin{equation}
\mcH_0^k:=\mcZ_0^k\cap (\mcB_0^k)^{\perp_{W^k}}.
\nonumber
\end{equation}
We call $b\in\mcB_0^k$ a relative exact field. Any $\psi\in V_0^{k-1}$
such that $b=D_{k-1}\psi$ is a predecessor of $b$.
In the differential examples considered below, such predecessors
serve as scalar or vector potentials.

\begin{assumption}[Closed relative range]
\label{ass:closed_range}
The exact space $\mcB_0^k=D_{k-1}(V_0^{k-1})$ is closed in $W^k$.
\end{assumption}

\begin{lemma}[Relative cycle decomposition]
\label{lem:cycle_decomp}
Under Assumption~\ref{ass:closed_range},
\[
\mcZ_0^k=\mcB_0^k\oplus \mcH_0^k,
\]
orthogonally in $W^k$.
\end{lemma}

\begin{proof}
Since $\mcB_0^k$ is closed in $W^k$, every $z\in\mcZ_0^k$
admits an orthogonal projection $b\in\mcB_0^k$. The inclusion
$\mcB_0^k\subset\mcZ_0^k$ implies that $z-b\in\mcZ_0^k$.
By orthogonality, $z-b\in\mcZ_0^k\cap(\mcB_0^k)^{\perp_{W^k}}=\mcH_0^k$.
\end{proof}

The closed-range assumption holds in standard de Rham settings on
bounded Lipschitz domains when the relevant Poincar\'e or compactness
estimate is available for the chosen homogeneous boundary conditions.

\subsection{Affine constraints and compatible lifts}

Let $c\in W^{k+1}$ and $g\in \Gamma^k$ be prescribed, and define
\begin{equation}
\mcU_{c,g}^k:=\{u\in V_g^k:D_ku=c\}.
\nonumber
\end{equation}
We assume that the data are compatible, i.e., $\mcU_{c,g}^k\ne\varnothing$,
and call any $u_L\in \mcU_{c,g}^k$ a compatible lift.
Within this class we seek a solution of the remaining equations
and boundary conditions, including any prescribed circulations or fluxes.

\begin{proposition}[Affine representation of the admissible class]
\label{thm:lifting}
For every compatible lift $u_L$,
$\mcU_{c,g}^k=u_L+\mcZ_0^k$. Under Assumption~\ref{ass:closed_range} this is $u_L+(\mcB_0^k\oplus^\perp\mcH_0^k)$.
\end{proposition}
\begin{proof}
A field is admissible precisely when its difference from $u_L$ has zero
trace and zero outgoing differential. The second assertion follows from
Lemma~\ref{lem:cycle_decomp}.
\end{proof}

\begin{corollary}[Closedness of the admissible class]
\label{cor:admissible_closed}
	If $\mcU_{c,g}^k$ is nonempty, then it is closed in $W^k$.
\end{corollary}

\begin{proof}
On homogeneous cycles the graph norm equals the $W^k$ norm.
A sequence of such cycles that converges in $W^k$ is therefore Cauchy
in the graph norm. Its limit belongs to $V_0^k$ and has zero differential.
Translation by a compatible lift preserves closedness.
\end{proof}

Under Assumption~\ref{ass:closed_range}, let
\[
P_B:W^k\to\mcB_0^k,\qquad P_H:W^k\to\mcH_0^k
\]
denote the corresponding $W^k$-orthogonal projections.

\subsection{Harmonic representatives and relative boundary conditions}
\label{sec:harmonic_topology}

\begin{definition}[Relative Hilbert-complex cohomology]
\label{def:relative_cohomology}
	The relative Hilbert-complex cohomology space in degree $k$ is
	\[
	\mathfrak C_0^k:=\mcZ_0^k/\mcB_0^k.
	\]
	Let $\pi_{\rm coh}:\mcZ_0^k\to\mathfrak C_0^k$ denote the quotient map, and write
	\[
	[z]:=\pi_{\rm coh}(z)=z+\mcB_0^k
	\]
	for the cohomology class of $z\in\mcZ_0^k$.
\end{definition}

\begin{lemma}[Harmonic representatives]
\label{lem:harmonic_representative}
Under Assumption~\ref{ass:closed_range}, the map
\[
\mathfrak R_{\mcH}:\mathfrak C_0^k\to \mcH_0^k,
\qquad
\mathfrak R_{\mcH}([z])=h
\quad\text{for } z=b+h,\ b\in \mcB_0^k,\ h\in \mcH_0^k,
\]
is a linear isomorphism.
\end{lemma}

\begin{proof}
The projection $P_H$ on cycles has kernel $\mcB_0^k$ by Lemma~\ref{lem:cycle_decomp} and restricts to
the identity on $\mcH_0^k$. It therefore induces the stated isomorphism on the quotient.
\end{proof}
Thus, each relative cohomology class has a unique harmonic
representative, and adding a relative exact field leaves the cohomology
class unchanged.
For the standard relative de Rham complex on a bounded Lipschitz domain with homogeneous
relative trace on the whole boundary, this quotient computes the cohomology of the domain
relative to its boundary. In that setting its dimension is the relative Betti number
\cite{Arnold2006Finite,Arnold2010Finite}. For an abstract subcomplex we use the dimension of the
specified quotient.

\paragraph{An annulus example.}
Let $\Omega_R=\{x\in\mathbb R^2:R<|x|<1\}$, $0<R<1$, and consider
the relative gradient complex with predecessor space $H_0^1(\Omega_R)$.
The function
\[
\omega(x)=\frac{\log|x|}{\log R}
\]
is harmonic, with boundary values one on the inner circle and zero on
the outer circle.
Although $h=\nabla\omega$ has a globally defined potential, $h\notin\nabla H_0^1(\Omega_R)$
because no additive constant makes both boundary values of $\omega$ zero. Moreover,
$(h,\nabla\psi)_{L^2}=0$ for every $\psi\in H_0^1(\Omega_R)$, by weak
harmonicity. The tangential trace of $h$ vanishes, so $h$ is a relative
harmonic field. The boundary conditions on the potential thus determine
which gradients belong to the relative exact space.

\subsection{Canonical lifting and the three-block representation}
\label{sec:three_orthogonal}
Assume $\mcU_{c,g}^k\ne\varnothing$. By
Corollary~\ref{cor:admissible_closed}, it is a closed affine subspace of $W^k$.
Define its minimum-norm representative by
\begin{equation}
u_{\mathrm{mL}}
=\argmin_{v\in\mcU_{c,g}^k}\|v\|_{W^k}.
\label{eq:minimum_norm_lift}
\end{equation}

\begin{theorem}[Minimum-norm lift and orthogonal decomposition]
\label{thm:min_lift}
\label{thm:three_orthogonal_decomposition}
\label{cor:three_orthogonal_pythagoras}
A unique minimum-norm lift exists. Among compatible lifts, it is characterized by orthogonality
to $\mcZ_0^k$. For any compatible lift $u_L$,
\[
u_{\mathrm{mL}}=(I-P_{\mcZ_0^k})u_L.
\]
If, in addition, Assumption~\ref{ass:closed_range} holds, every
$u\in\mcU_{c,g}^k$ has the unique decomposition
\[
u=u_{\mathrm{mL}}+b+h,\qquad
b\in\mcB_0^k,\quad h\in\mcH_0^k.
\]
The three components are mutually orthogonal in $W^k$, and hence
\[
\|u\|_{W^k}^2
=\|u_{\mathrm{mL}}\|_{W^k}^2+\|b\|_{W^k}^2+\|h\|_{W^k}^2.
\]
In the representation $b=D_{k-1}\psi$, the field $b$ is unique and
$\psi$ is determined up to an element of $V_0^{k-1}\cap\Ker D_{k-1}$.
\end{theorem}
\begin{proof}
Projecting the origin onto the nonempty closed affine space
$u_L+\mcZ_0^k$ gives a unique minimum-norm element.
For $z\in\mcZ_0^k$, differentiating
$\|u_{\mathrm{mL}}+tz\|_{W^k}^2$ at $t=0$ shows
$u_{\mathrm{mL}}\perp\mcZ_0^k$. Conversely, this orthogonality and the
Pythagorean identity characterize the minimum. Since
$(I-P_{\mcZ_0^k})u_L$ is compatible and orthogonal to $\mcZ_0^k$, it
equals $u_{\mathrm{mL}}$. Under the closed-range assumption,
Lemma~\ref{lem:cycle_decomp} applied to $u-u_{\mathrm{mL}}$ gives the
remaining orthogonal splitting and the norm identity. Two relative
predecessors yield the same field precisely when their difference lies
in the kernel of $D_{k-1}$.
\end{proof}

All compatible lifts define the same continuous affine class. For fixed
$L_N\subset\mcZ_0^k$ of finite dimension, two lifts give the same trial
space only when their difference lies in $L_N$. The minimum-norm lift
gives a canonical choice. Orthogonality in $W^k$ still allows the PDE
and the sampled least-squares system to couple the three components.

For planar divergence with prescribed normal trace, the canonical lift is the gradient of a
Neumann potential. Proposition~\ref{prop:planar_neumann_lift} gives the data compatibility condition and
the weak construction used as a reference for the numerical lifts.

\section{Completeness and coupling in admissible trial spaces}
\label{sec:randomized_exact_spaces}

\subsection{The cost of coupling exact and harmonic directions}

Fix a compatible lift $u_L$. By Proposition~\ref{thm:lifting}, every field
in $u_L+L_N$ is admissible if and only if $L_N\subset\mcZ_0^k$.
Under Assumption~\ref{ass:closed_range}, we call the direction space
$L_N$ \emph{split-stable} if $P_BL_N\subset L_N$.
For a prescribed harmonic coordinate, how small can the accompanying
exact component be?

\begin{theorem}[Best approximation in coupled spaces]
\label{thm:dual_graph_coupling}
Under Assumption~\ref{ass:closed_range}, let $L_N\subset\mcZ_0^k$ be finite-dimensional. Set
\[
K_N:=L_N\cap\mcB_0^k,\qquad S_N:=P_H(L_N)\subset\mcH_0^k.
\]
There is a unique linear map
\[
Q_N:S_N\longrightarrow\mcB_0^k\cap K_N^{\perp_{W^k}}
\]
such that
\begin{equation}
L_N=K_N\overset{\perp}{\oplus}\{Q_Ns+s:s\in S_N\}.
\label{eq:dual_graph_normal_form}
\end{equation}
For each $s\in S_N$, $Q_Ns$ is the least-norm exact component
compatible with $s$ in $L_N$.
For $u=u_L+b+h\in\mcU_{c,g}^k$ with $b\in\mcB_0^k$ and $h\in\mcH_0^k$, the best-approximation
error satisfies
\begin{equation}
\dist_{W^k}(u,u_L+L_N)^2
=\min_{s\in S_N}\Bigl(
\|P_{K_N^\perp}b-Q_Ns\|_{W^k}^2
+\|h-s\|_{W^k}^2\Bigr).
\label{eq:sharp_graph_coupling_error}
\end{equation}
Here $P_{K_N^\perp}=I-P_{K_N}$ is the orthogonal projection on
$K_N^\perp$ in $W^k$. In particular, if $S_N=\mcH_0^k\neq\{0\}$,
then, writing $T_N=Q_N^*Q_N$ on $\mcH_0^k$,
\begin{equation}
\begin{aligned}
\dist_{W^k}(u_L+h,u_L+L_N)^2
  &=\langle T_N(I+T_N)^{-1}h,h\rangle_{W^k},\\[2pt]
\sup_{\substack{h\in\mcH_0^k\\ \|h\|_{W^k}=1}}
  \dist_{W^k}(u_L+h,u_L+L_N)
  &=\frac{\|Q_N\|}{\sqrt{1+\|Q_N\|^2}}.
\end{aligned}
\label{eq:sharp_pure_harmonic_coupling}
\end{equation}
Moreover, $L_N$ is split-stable if and only if $Q_N=0$.
\end{theorem}
\begin{proof}
The kernel of $P_H|_{L_N}$ is precisely $K_N$. The restriction
\[
P_H|_{L_N\cap K_N^{\perp_{W^k}}}:
L_N\cap K_N^{\perp_{W^k}}\longrightarrow S_N
\]
is thus a linear isomorphism. For $s\in S_N$, denote its inverse image
by $z_s$ and set $Q_Ns=P_Bz_s$. Because $z_s$ is orthogonal to $K_N$
and $s\perp\mcB_0^k$, the vector $Q_Ns$ belongs to
$\mcB_0^k\cap K_N^\perp$.
This proves \eqref{eq:dual_graph_normal_form} and uniquely determines the graph map.

Every $z\in L_N$ can be written $z=b_0+Q_Ns+s$ with
$b_0\in K_N$ and $s\in S_N$. Orthogonality of the ambient exact and
harmonic components gives
\[
\|b+h-z\|_{W^k}^2
=\|b-b_0-Q_Ns\|_{W^k}^2+\|h-s\|_{W^k}^2.
\]
For each fixed $s$, the minimizer over $b_0\in K_N$ is $P_{K_N}b$,
since $Q_Ns\perp K_N$. Minimizing over $s$ gives
\eqref{eq:sharp_graph_coupling_error}.

If $b=0$ and $S_N=\mcH_0^k$, the minimization becomes
$\min_s\{\|Q_Ns\|^2+\|h-s\|^2\}$.
The optimality condition $(I+Q_N^*Q_N)s=h$ gives the unique
minimizer $s=(I+T_N)^{-1}h$. The minimum is
$\langle T_N(I+T_N)^{-1}h,h\rangle$. The spectral theorem for the
finite-dimensional nonnegative operator $T_N$ yields the supremum in
\eqref{eq:sharp_pure_harmonic_coupling}.
Finally, $P_B(L_N)\subset L_N$ holds exactly when $Q_Ns\in L_N$ for
every $s\in S_N$. Since $Q_Ns\in\mcB_0^k\cap K_N^\perp$ and
$L_N\cap\mcB_0^k=K_N$, this is equivalent to $Q_N=0$.
\end{proof}

For a purely harmonic target, the first term in
\eqref{eq:sharp_graph_coupling_error} measures the error due to the
exact component forced by $s$. Omitting it gives
\begin{equation}
 \dist_{W^k}(u_L+h,u_L+L_N)\ge \dist_{W^k}(h,S_N).
 \label{eq:top_sensitive_lower}
\end{equation}
Equality holds for split-stable spaces.
If $h\in\mcH_0^k$ is orthogonal to every $S_N$, then
$\dist_{W^k}(h,L_N)=\|h\|_{W^k}$ for every $N$. Theorem~\ref{thm:normal_form_architecture}
gives the complementary graph representation over $P_BL_N$.

\subsection{Completeness of nested admissible spaces}
\label{sec:cohomological_completeness}

Let $\mathfrak G_N=\pi_{\rm coh}(L_N)$. By Lemma~\ref{lem:harmonic_representative},
the harmonic representatives of these classes form $S_N$. The directions
in $L_N$ with zero harmonic component form $K_N$.

\begin{theorem}[Density of admissible trial spaces]
\label{thm:topology_sensitive_density}
Suppose that Assumption~\ref{ass:closed_range} holds and that
$\dim\mcH_0^k<\infty$. Let $\mcM_N=u_L+L_N\subset\mcU_{c,g}^k$
be nested finite-dimensional admissible trial spaces with a common
lift $u_L$. The spaces $L_N$ need not be split-stable. Then
\[
\cl{\bigcup_{N\ge1}\mcM_N}^{\,W^k}=\mcU_{c,g}^k
\]
if and only if both
\begin{equation}
\cl{\bigcup_{N\ge1}(L_N\cap\mcB_0^k)}^{\,W^k}=\mcB_0^k
\label{eq:exact_density_criterion}
\end{equation}
and
\begin{equation}
\spann\Bigl(\bigcup_{N\ge1}\mathfrak G_N\Bigr)=\mathfrak C_0^k
\label{eq:cohomology_density_criterion}
\end{equation}
hold. Equivalently, the latter condition is
\begin{equation}
\spann\Bigl(\bigcup_{N\ge1}S_N\Bigr)=\mcH_0^k.
\label{eq:harmonic_density_criterion}
\end{equation}
Since the $S_N$ are nested and $H:=\mcH_0^k$ is finite-dimensional,
\eqref{eq:harmonic_density_criterion} is equivalent to $S_N=H$ for all
sufficiently large $N$.
If every $L_N$ is split-stable, then
$L_N\cap\mcB_0^k=P_B(L_N)$. In this case $P_B(L_N)$ can replace
$L_N\cap\mcB_0^k$ in \eqref{eq:exact_density_criterion}.
\end{theorem}
\begin{proof}
Put $L_\infty:=\bigcup_{N\ge1}L_N$, a linear subspace by nestedness,
and abbreviate $B:=\mcB_0^k$, $H:=\mcH_0^k$.
Lemma~\ref{lem:harmonic_representative} identifies the condition on
cohomology classes with the condition on their harmonic representatives.

Suppose first that $L_\infty$ is dense in $B\oplus H$.
Continuity of $P_H$ and finite dimensionality of $H$ imply
$P_H(L_\infty)=H$.
To remove harmonic components within $L_\infty$, choose a basis
$\{h_i\}_{i=1}^r$ of $H$ and one preimage $v_i\in L_\infty$ of each $h_i$
under $P_H$. Extending $Rh_i=v_i$ linearly gives a right inverse
$R:H\to L_\infty$ with $P_HR=I_H$.
Since $H$ is finite-dimensional, $R$ is bounded.
For $b\in B$, choose $z_j\in L_\infty$ with $z_j\to b$ and set
\[
k_j:=z_j-R(P_Hz_j)\in L_\infty\cap B.
\]
By nestedness, all $v_i$ belong to a common space $L_{N_0}$.
Thus each $k_j$ lies in
$K_{\max(N_0,N_j)}$ if $z_j\in L_{N_j}$.
Since $P_Hz_j\to0$, we have $k_j\to b$, proving
\eqref{eq:exact_density_criterion}.

Conversely, assume \eqref{eq:exact_density_criterion} and
\eqref{eq:harmonic_density_criterion}. Since $H$ is finite-dimensional
and the spaces are nested, $P_H(L_\infty)=H$. Construct a bounded
right inverse $R:H\to L_\infty$ as above. Given $b+h\in B\oplus H$,
write $R(h)=b_h+h$ with $b_h\in B$. By density in $B$, we can choose
$k_j\in L_\infty\cap B$ with $k_j\to b-b_h$. It follows that
\[
R(h)+k_j\longrightarrow b+h
\qquad\text{in }W^k.
\]
Thus $L_\infty$ is dense in $B\oplus H$, and translating by $u_L$
proves the assertion for the affine trial family.
\end{proof}

\begin{corollary}[Vanishing coupling]
\label{cor:asymptotic_coupling_decay}
Assume that the hypotheses of Theorem~\ref{thm:topology_sensitive_density}
hold and that $\bigcup_N\mcM_N$ is dense in $\mcU_{c,g}^k$.
Then $S_N=\mcH_0^k$ for all sufficiently large $N$, and the graph map
of Theorem~\ref{thm:dual_graph_coupling} satisfies
\[
\|Q_N\|_{\mathcal L(\mcH_0^k,\mcB_0^k)}\longrightarrow0.
\]
Consequently, if $\mcH_0^k\ne\{0\}$,
\[
\sup_{\substack{h\in\mcH_0^k\\\|h\|_{W^k}=1}}
\dist_{W^k}(u_L+h,u_L+L_N)\longrightarrow0.
\]
\end{corollary}
\begin{proof}
By Theorem~\ref{thm:topology_sensitive_density} and finite dimensionality,
there is $N_0$ with $S_{N_0}=\mcH_0^k=:H$. Choose a linear right
inverse $R:H\to L_{N_0}$ of $P_H|_{L_{N_0}}$, and let
$A:=P_BR:H\to\mcB_0^k$. For $N\ge N_0$, write
$K_N:=L_N\cap\mcB_0^k$. Since $R(h)=Ah+h\in L_N$, subtracting
$P_{K_N}Ah$ minimizes the norm of the exact component while preserving
the harmonic projection $h$. Hence
\[
Q_Nh=(I-P_{K_N})Ah,\qquad h\in H.
\]
The density criterion gives $\overline{\bigcup_NK_N}=\mcB_0^k$,
so $P_{K_N}b\to b$ for every $b\in\mcB_0^k$. Since $H$ is
finite-dimensional, so is the range of $A$. The convergence of
$I-P_{K_N}$ to zero is uniform on the unit ball of this range,
which gives $\|Q_N\|\to0$.
The last assertion follows from \eqref{eq:sharp_pure_harmonic_coupling}.
\end{proof}

\begin{example}[Persistent and vanishing coupling]
\label{ex:coupled_non_density}
Let $B=\ell^2$ be the space of square-summable real sequences
with standard orthonormal basis $\{e_j\}_{j\ge1}$. Let
$H=\spann\{h\}\perp B$ with $\|h\|=1$, and set
\[
L_N=\spann\{e_1+h,e_2,\ldots,e_N\}\subset B\oplus H.
\]
These spaces are nested, $\cl{\bigcup_NP_BL_N}=B$, and
$P_HL_N=H$ for every $N$. Nevertheless,
$L_N\cap B=\spann\{e_2,\ldots,e_N\}$, so the density condition on the
intersections in Theorem~\ref{thm:topology_sensitive_density} fails.
The orthogonal projection of $h$ onto $L_N$ is $(e_1+h)/2$, so
\[
\dist(h,L_N)=\frac1{\sqrt2}\qquad(N\ge1).
\]
Thus density of the projected exact spaces and surjectivity of the
harmonic projection do not suffice for density in the absence of
split-stability. The error agrees with \eqref{eq:sharp_pure_harmonic_coupling}
for $\|Q_N\|=1$.

For $L_N'=\spann\{e_1+h,\ldots,e_N+h\}$, the average of its $N$ generators converges to $h$.
The closure of the union therefore contains every $e_i=(e_i+h)-h$ and is all of $B\oplus H$.
A vector with harmonic coordinate $h$ has exact part $\sum_{j=1}^N c_j e_j$ with
$\sum_j c_j=1$. The norm of the exact part is minimized by $c_j=1/N$, giving
$Q_N' h=N^{-1}\sum_{j=1}^N e_j$ and $\dist(h,L_N')=1/\sqrt{N+1}$ by
\eqref{eq:sharp_pure_harmonic_coupling}. Linear independence of the $e_j$
implies $L_N'\cap H=\{0\}$ for every finite $N$.
At each level both spaces project onto
$\spann\{e_1,\ldots,e_N\}$ in $B$ and onto $H$ in the harmonic
component. These two projected spaces do not determine the error.
\end{example}

\begin{remark}[Dimension of a space with surjective harmonic projection]
At any stage with $S_N=H:=\mcH_0^k$, rank--nullity gives
$\dim L_N=\dim K_N+\dim H$. The minimum possible dimension is
$\dim H$. It is attained precisely when the quotient map restricts
to an isomorphism from $L_N$ onto $\mathfrak C_0^k$.
If $L_N$ is also split-stable, then $H\subset L_N$, so in this case
the only space of minimum dimension is $H$.
\end{remark}

\subsection{Independent exact and harmonic spaces}
\label{subsec:three_block_overview}

For a finite-dimensional split-stable $L_N\subset Z:=\mcZ_0^k$, the graph map vanishes.
Equation~\eqref{eq:dual_graph_normal_form} therefore gives
\[
 L_N=K_N\oplus^\perp S_N,\qquad K_N=L_N\cap B,\quad S_N=P_H L_N .
\]
Here $B=\mcB_0^k$ and $H=\mcH_0^k$. The summand $S_N$ may be a proper subspace of $H$.
To cover every harmonic direction when $\dim H=r<\infty$, choose $S_N=H$ and supply a basis
$h_1,\ldots,h_r$ independently of the exact block. A finite-dimensional predecessor span
$\mcA_N\subset V_0^{k-1}$ generates that block. For a prescribed $K_N$, one can take
predecessors of its basis vectors.

\begin{definition}[Hard-constrained trial space]
\label{def:hard_trial_space}
For a compatible lift $u_L\in \mcU_{c,g}^k$, define
\begin{equation}
\mcU_N^{\mathrm{hard}}(u_L)
:=
\left\{
 u_L+D_{k-1}\psi_N+\sum_{\ell=1}^r \gamma_\ell h_\ell:
 \psi_N\in \mcA_N,\ \gamma_\ell\in \RR
\right\}.
\label{eq:Uhard}
\end{equation}
\end{definition}

Each correction in \eqref{eq:Uhard} belongs to $Z$, so it preserves both the differential and
trace data. For the canonical lift the ideal space is
\begin{equation}
\mcU_N^{\mathrm{ideal}}=u_{\mathrm{mL}}+\mcB_N+\mcH_0^k,
\qquad \mcB_N=D_{k-1}\mcA_N .
\label{eq:mc_ideal_three_block}
\end{equation}
More generally, for closed $\mcB_N\subset\mcB_0^k$, $\mcH_N\subset\mcH_0^k$, and $u=u_L+b+h$,
orthogonality and independent minimization give
\begin{equation}
\dist(u,u_L+\mcB_N+\mcH_N)^2
 =\dist(b,\mcB_N)^2+\dist(h,\mcH_N)^2 .
\label{eq:incomplete_harmonic_error_floor}
\end{equation}
If $\mcH_N=\{0\}$, the approximation error is at least $\|h\|_{W^k}$.
For $\mcB_N=D_{k-1}\mcA_N$ and $\mcH_N=\mcH_0^k$ at every level,
graph-norm density of
$\bigcup_N\mcA_N$ in $V_0^{k-1}$ suffices for density of the trial-space
union in the admissible class, since
$\|D_{k-1}(\psi-\psi_N)\|_{W^k}\le\|\psi-\psi_N\|_{V^{k-1}}$.

\section{Approximation errors and residual bounds}
\label{sec:graph_norm_rates}

\subsection{Computed lifts and harmonic fields}
\label{subsec:perturbed_blocks}

The error identity in \eqref{eq:incomplete_harmonic_error_floor} assumes
a compatible lift and a harmonic subspace contained in $\mcH_0^k$.
In practice, both the lift and the harmonic fields may be computed only
approximately. We therefore estimate the resulting approximation error in $W^k$.

Suppose that Assumption~\ref{ass:closed_range} holds and
$\mcU_{c,g}^k\ne\varnothing$. Write $u=u_{\mathrm{mL}}+b+h$,
with $b\in\mcB_0^k$ and $h\in\mcH_0^k$. For a finite-dimensional space
$\mcA_N\subset V_0^{k-1}$, set $\mcB_N=D_{k-1}\mcA_N\subset\mcB_0^k$.
Given a computed lift $\widetilde u_L\in V^k$ and $m_H$ candidate harmonic
fields in $V^k$, let $r_N$ be the dimension of the span of these fields
and define
\begin{equation}
 {\widetilde{\mcH}_N:=\spann\{\widetilde h_j:1\le j\le m_H\}},
 \qquad
 \widetilde{\mcU}_N:=\widetilde u_L+\mcB_N+\widetilde{\mcH}_N.
 \label{eq:perturbed_trial_space}
\end{equation}
The sum need not be direct or orthogonal. We allow both inclusions
$\widetilde{\mcH}_N\subset\mcH_0^k$ and
$\widetilde{\mcU}_N\subset\mcU_{c,g}^k$ to fail.

Define the lift error and the one-sided harmonic approximation gap by
\begin{equation}
 \epsilon_L:=\|\widetilde u_L-u_{\mathrm{mL}}\|_{W^k},\qquad
 \delta_H:=\sup_{\substack{h_0\in\mcH_0^k\\\|h_0\|_{W^k}=1}}
           \dist_{W^k}(h_0,\widetilde{\mcH}_N).
 \label{eq:coverage_gap_definition}
\end{equation}
We set $\delta_H=0$ if $\mcH_0^k=\{0\}$.
The gap measures how well the computed span approximates unit
vectors in $\mcH_0^k$.

\begin{theorem}[Best approximation with computed lifts and harmonic fields]
\label{thm:perturbed_approximation}
With the spaces and indicators above,
\begin{align}
 \dist_{W^k}(u,\widetilde{\mcU}_N)
 &\le\epsilon_L+\dist_{W^k}(b,\mcB_N)+\delta_H\|h\|_{W^k},
 \label{eq:perturbed_approximation}\\
 \dist_{W^k}(u,\widetilde{\mcU}_N)^2
 &\le3\epsilon_L^2+3\dist_{W^k}(b,\mcB_N)^2
       +3\delta_H^2\|h\|_{W^k}^2.
\end{align}
\end{theorem}

\begin{proof}
Let $b_N$ and $\widetilde h_N$ be the orthogonal projections of $b$ and $h$
onto $\mcB_N$ and $\widetilde{\mcH}_N$, respectively. Applying the triangle
inequality to the error of $\widetilde u_L+b_N+\widetilde h_N$ and using
$\|h-\widetilde h_N\|_{W^k}\le\delta_H\|h\|_{W^k}$ gives the first bound.
The second follows by squaring and applying Cauchy--Schwarz.
\end{proof}
For random blocks with measurable, square-integrable errors, Minkowski's inequality gives
\begin{equation}
\begin{aligned}
 \big(\mathbb E\dist_{W^k}(u,\widetilde{\mcU}_N)^2\big)^{1/2}
 &\le (\mathbb E\epsilon_L^2)^{1/2}
   +\big(\mathbb E\dist_{W^k}(b,\mcB_N)^2\big)^{1/2}
 +\|h\|_{W^k}(\mathbb E\delta_H^2)^{1/2}.
\end{aligned}
\label{eq:random_block_transfer}
\end{equation}
The random spaces and lift may be dependent. Estimating the error of
a discrete PDE solution also requires stability and consistency in the
norm of the problem.

\paragraph{Approximation of the exact component.}
Write $b=D_{k-1}\psi$. Since adding an element of
$V_0^{k-1}\cap\Ker D_{k-1}$ to $\psi$ leaves $b$ unchanged, we use the
quotient space $\widehat V_0^{k-1}=V_0^{k-1}/(V_0^{k-1}\cap\Ker D_{k-1})$
with the quotient graph norm. By Proposition~\ref{prop:quotient_lift_isomorphism},
\begin{equation}\label{eq:graph_rate_transfer_equivalence}
 C_{\rm lift}^{-1}\inf_{\phi\in\mcA_N}\|[\psi-\phi]\|_{\widehat V_0^{k-1}}
 \le \dist_{W^k}(b,\mcB_N)
 \le \inf_{\phi\in\mcA_N}\|[\psi-\phi]\|_{\widehat V_0^{k-1}} .
\end{equation}
For the canonical lift and the full ideal harmonic block, this distance equals the best field
error in \eqref{eq:incomplete_harmonic_error_floor}. With another compatible lift $u_L$, the
identity uses $b=P_B(u-u_L)$. On admissible differences the degree-$k$
graph norm equals the $W^k$ norm because $D_k(u-u_N)=0$. An energy containing other derivatives,
such as divergence in the annular curl problem, requires a separate estimate.

\paragraph{Structural residuals.}
To bound the differential and trace residuals of an individual trial field, define
\begin{align}
 \epsilon_{L,D}&:=\|D_k\widetilde u_L-c\|_{W^{k+1}},&
 \epsilon_{L,T}&:=\|\mcT^k\widetilde u_L-g\|_{\Gamma^k},\nonumber\\
 \epsilon_{H,D}&:=\sup_{\substack{\widetilde h\in\widetilde{\mcH}_N\\\|\widetilde h\|_{W^k}=1}}
                 \|D_k\widetilde h\|_{W^{k+1}},&
 \epsilon_{H,T}&:=\sup_{\substack{\widetilde h\in\widetilde{\mcH}_N\\\|\widetilde h\|_{W^k}=1}}
                 \|\mcT^k\widetilde h\|_{\Gamma^k}.
 \label{eq:structural_defect_indicators}
\end{align}
Both harmonic residuals are finite since the computed span is a
finite-dimensional subspace of $V^k$. We set them to zero for the zero
space. The operators $D_k$ and $\mcT^k$ are continuous in the graph
norm but need not be bounded in the $W^k$ norm. Thus $\epsilon_L$ and
$\delta_H$ alone do not, in general, control these residuals.

\begin{proposition}[Constraint residuals and loss of orthogonality]
For any $\widetilde u_N=\widetilde u_L+b_N+\widetilde h_N$ in \eqref{eq:perturbed_trial_space},
\begin{align}
 \|D_k\widetilde u_N-c\|_{W^{k+1}}
 &\le\epsilon_{L,D}+\epsilon_{H,D}\|\widetilde h_N\|_{W^k},\\
 \|\mcT^k\widetilde u_N-g\|_{\Gamma^k}
 &\le\epsilon_{L,T}+\epsilon_{H,T}\|\widetilde h_N\|_{W^k}.
\end{align}
If $e_L=\widetilde u_L-u_{\mathrm{mL}}$, then for every $b_0\in\mcB_0^k$ and $h_0\in\mcH_0^k$,
\[
 |(\widetilde u_L,b_0)_{W^k}|\le\|e_L\|_{W^k}\|b_0\|_{W^k},
 \qquad
 |(\widetilde h,b_0)_{W^k}|
 \le\|\widetilde h-h_0\|_{W^k}\|b_0\|_{W^k}
 \quad(\widetilde h\in\widetilde{\mcH}_N).
\]
\end{proposition}
\begin{proof}
Since $b_N\in\mcB_0^k$, we have $D_kb_N=0$ and $\mcT^kb_N=0$.
The residual bounds follow by linearity, the triangle inequality and
\eqref{eq:structural_defect_indicators} applied to $\widetilde h_N$.
For the orthogonality estimates, use $(u_{\mathrm{mL}},b_0)_{W^k}=0$
and $(h_0,b_0)_{W^k}=0$ and apply Cauchy--Schwarz.
\end{proof}

\subsection{Residual estimates for the harmonic space}

Even a field with zero relative trace and zero outgoing differential
can have a large exact component. To estimate this component we use the
adjoint of the incoming differential, following the residual analysis
of harmonic forms in \cite{DemlowHirani2014Posteriori}.

\begin{assumption}[Degree-$k$ Hodge stability]
\label{ass:degree_k_hodge_stability}
Suppose that $V_0^{k-1}$ is dense in $W^{k-1}$ and that
$D_k(V_0^k)$ is closed in $W^{k+1}$. We retain
Assumption~\ref{ass:closed_range} on the incoming range.
\end{assumption}

Closedness in the graph norm alone does not imply density in the
ambient space. We use the density assumption to define the adjoint
of the restriction
\[
 D_{k-1,0}:=D_{k-1}|_{V_0^{k-1}},\qquad
 \mcD(D_{k-1,0})=V_0^{k-1}\subset W^{k-1}.
\]
This restriction is closed because $V_0^{k-1}$ is closed in the graph
norm of $V^{k-1}$. Its Hilbert adjoint has domain
\begin{equation}
\begin{split}
 \mcD(D_{k-1,0}^*):=&\{v\in W^k:\ \text{there exists }f\in W^{k-1}\text{ such that}\\
 &(D_{k-1,0}\psi,v)_{W^k}=(\psi,f)_{W^{k-1}}
 \quad\text{for all }\psi\in V_0^{k-1}\},
 \qquad D_{k-1,0}^*v:=f.
\end{split}
\end{equation}
Density of the predecessor domain ensures that $f$ is unique.
Since $\range D_{k-1,0}=\mcB_0^k$, a vector orthogonal to $\mcB_0^k$ belongs to this adjoint domain with $f=0$, and the converse follows from the defining identity. Consequently,
\begin{equation}
 (\mcB_0^k)^\perp=\Ker D_{k-1,0}^*,\qquad
 \mcH_0^k=\{v\in V_0^k\cap\mcD(D_{k-1,0}^*):
             D_kv=0,\ D_{k-1,0}^*v=0\}.
\end{equation}
In particular, the homogeneous trace condition is retained through $V_0^k$.

We shall use the following two Poincar\'e inequalities.
\begin{align}
 \|b\|_{W^k}&\le C_{k,-}\|D_{k-1,0}^*b\|_{W^{k-1}},
 &&b\in\mcB_0^k\cap\mcD(D_{k-1,0}^*),\label{eq:incoming_hodge_stability}\\
 \|w\|_{W^k}&\le C_{k,+}\|D_kw\|_{W^{k+1}},
 &&w\in V_0^k\cap(\mcZ_0^k)^\perp.
 \label{eq:outgoing_hodge_stability}
\end{align}

The first inequality follows from the closed-range theorem for the
densely defined operator $D_{k-1,0}$, since
$(\ker D_{k-1,0}^*)^\perp=\mcB_0^k$.
For the second, $D_k$ induces a bounded bijection from the graph-norm
quotient $V_0^k/\mcZ_0^k$ onto its closed range. The inverse is bounded,
and for $w\perp\mcZ_0^k$ the quotient norm dominates $\|w\|_{W^k}$.
This argument does not require $V_0^k$ to be dense in $W^k$.
Numerical bounds for $C_{k,-},C_{k,+}$ require further information.

\begin{theorem}[Distance to the harmonic space]
\label{thm:hodge_residual_distance}
Under Assumptions~\ref{ass:closed_range} and~\ref{ass:degree_k_hodge_stability}, every $v\in V_0^k\cap\mcD(D_{k-1,0}^*)$ satisfies
\begin{equation}
 \dist_{W^k}(v,\mcH_0^k)^2
 \le C_{k,-}^2\|D_{k-1,0}^*v\|_{W^{k-1}}^2
    +C_{k,+}^2\|D_kv\|_{W^{k+1}}^2.
\end{equation}
\end{theorem}
\begin{proof}

Corollary~\ref{cor:admissible_closed} with homogeneous data gives
closedness of $\mcZ_0^k$. Lemma~\ref{lem:cycle_decomp} then yields the
orthogonal decomposition

\[
 W^k=\mcB_0^k\oplus\mcH_0^k\oplus(\mcZ_0^k)^\perp.
\]
Write $v=b+h+w$, with $b\in\mcB_0^k$, $h\in\mcH_0^k$ and
$w\in(\mcZ_0^k)^\perp$. Since $b,h$ belong to $\mcZ_0^k\subset V_0^k$,
we have $w=v-b-h\in V_0^k$ and $D_kw=D_kv$.
Also, $h+w\in(\mcB_0^k)^\perp=\Ker D_{k-1,0}^*$, so
$h+w\in\mcD(D_{k-1,0}^*)$ and $D_{k-1,0}^*(h+w)=0$.
Thus $b=v-(h+w)$ belongs to the adjoint domain and
$D_{k-1,0}^*b=D_{k-1,0}^*v$. Orthogonality and the estimates
\eqref{eq:incoming_hodge_stability} for $b$ and
\eqref{eq:outgoing_hodge_stability} for $w$ give
\[
 \dist_{W^k}(v,\mcH_0^k)^2
 =\|b\|_{W^k}^2+\|w\|_{W^k}^2
 \le C_{k,-}^2\|D_{k-1,0}^*v\|_{W^{k-1}}^2
    +C_{k,+}^2\|D_kv\|_{W^{k+1}}^2.
\]
\end{proof}

Let $\widetilde{\mcH}_N\subset V_0^k\cap\mcD(D_{k-1,0}^*)$ have finite dimension $r_N$. Define its residual certificate by
\begin{equation}
 \rho_{H,N}^2:=
 \sup_{0\ne\widetilde h\in\widetilde{\mcH}_N}
 \frac{C_{k,-}^2\|D_{k-1,0}^*\widetilde h\|_{W^{k-1}}^2
       +C_{k,+}^2\|D_k\widetilde h\|_{W^{k+1}}^2}
      {\|\widetilde h\|_{W^k}^2},
 \label{eq:harmonic_residual_certificate}
\end{equation}
with value zero for the zero space. Finite dimensionality ensures that
the supremum is finite. For the orthogonal projection
$P_H:W^k\to\mcH_0^k$, Theorem~\ref{thm:hodge_residual_distance} gives
\begin{equation}
 \|(I-P_H)\widetilde h\|_{W^k}
 =\dist_{W^k}(\widetilde h,\mcH_0^k)
 \le\rho_{H,N}\|\widetilde h\|_{W^k}
 \quad(\widetilde h\in\widetilde{\mcH}_N).
 \label{eq:harmonic_forward_proximity}
\end{equation}
This bound on the distance from the computed span to the harmonic
space requires neither $\rho_{H,N}<1$ nor equality of dimensions.
The gap $\delta_H$ is measured in the reverse direction. For spaces of
equal finite dimension, the two gaps coincide
\cite[Lemma~2]{DemlowHirani2014Posteriori}.

\begin{theorem}[A residual bound for the harmonic-space gap]
\label{thm:harmonic_gap_certificate}
Under the hypotheses of Theorem~\ref{thm:hodge_residual_distance}, assume
$\widetilde{\mcH}_N\subset V_0^k\cap\mcD(D_{k-1,0}^*)$ and
$\dim\widetilde{\mcH}_N=\dim\mcH_0^k=r<\infty$. Then
\begin{equation}
 \delta_H\le\rho_{H,N}.
 \label{eq:sharp_equal_dimension_gap}
\end{equation}
If, in addition, $\rho_{H,N}<1$, then
$P_H|_{\widetilde{\mcH}_N}:\widetilde{\mcH}_N\to\mcH_0^k$ is an isomorphism, with
\begin{equation}
 \bigl\|(P_H|_{\widetilde{\mcH}_N})^{-1}\bigr\|
 \le(1-\rho_{H,N}^2)^{-1/2}.
 \label{eq:certified_harmonic_gap}
\end{equation}
The operator norm in \eqref{eq:certified_harmonic_gap} uses the inherited $W^k$ norms on both subspaces.
\end{theorem}
\begin{proof}
For $r=0$, both spaces are zero, $\delta_H=\rho_{H,N}=0$, and the
inverse has norm zero. For $r>0$, choose orthonormal bases
$e_1,\ldots,e_r$ of $\mcH_0^k$ and $f_1,\ldots,f_r$ of $\widetilde{\mcH}_N$,
and form the real matrix $A=[(e_i,f_j)_{W^k}]$. For $\|c\|_2=1$,
the projection of $\sum_jc_jf_j$ onto $\mcH_0^k$ has coordinates $Ac$,
so the squared distance is $1-\|Ac\|_2^2$. Its maximum is
$1-\lambda_{\min}(A^\trans A)$. Reversing the roles of the spaces gives
$\delta_H^2=1-\lambda_{\min}(AA^\trans)$. Since $A$ is square, the two
Gram matrices have the same eigenvalues by the singular value decomposition.
Thus the gaps coincide, and \eqref{eq:harmonic_forward_proximity} gives
\eqref{eq:sharp_equal_dimension_gap}.

If $\rho_{H,N}<1$, orthogonality of $P_H$ and \eqref{eq:harmonic_forward_proximity} give
\[
 \|P_H\widetilde h\|_{W^k}^2
 =\|\widetilde h\|_{W^k}^2-\|(I-P_H)\widetilde h\|_{W^k}^2
 \ge(1-\rho_{H,N}^2)\|\widetilde h\|_{W^k}^2,
\]
Hence the restriction is injective and, by equality of dimensions,
bijective. The same bound gives \eqref{eq:certified_harmonic_gap}.
\end{proof}
The dimension hypothesis matters even when the residual vanishes.
Every element of a proper subspace of $\mcH_0^k$ has zero residual,
but the gap from the full harmonic space to that subspace is one.

Substitution of \eqref{eq:sharp_equal_dimension_gap} into \eqref{eq:perturbed_approximation}
bounds the harmonic contribution by $\rho_{H,N}\|h\|_{W^k}$.
For inexact traces, Proposition~\ref{prop:trace_perturbed_hodge}
uses a correction with matching trace for each vector in the computed
span. The bound in \eqref{eq:stable_trace_correction} must hold uniformly
over that span in the ambient, adjoint and outgoing differential norms.

\begin{proposition}[A generalized eigenvalue formula]
\label{prop:harmonic_certificate_matrix}
In the exact-trace setting, let $\widetilde h_1,\ldots,\widetilde h_s$ be a linearly independent basis of $\widetilde{\mcH}_N$, where $s=r_N\ge1$. Define
\begin{align}
 M_H&=[(\widetilde h_i,\widetilde h_j)_{W^k}]_{i,j=1}^s,\nonumber\\
 G_-&=[(D_{k-1,0}^*\widetilde h_i,D_{k-1,0}^*\widetilde h_j)_{W^{k-1}}]_{i,j=1}^s,
 \qquad
 G_+=[(D_k\widetilde h_i,D_k\widetilde h_j)_{W^{k+1}}]_{i,j=1}^s.
\end{align}
Then $M_H$ is positive definite and $G_-,G_+$ are positive semidefinite. The value $\rho_{H,N}^2$ is the largest generalized eigenvalue of
\begin{equation}
 (C_{k,-}^2G_-+C_{k,+}^2G_+)c=\lambda M_Hc.
\end{equation}
All matrices here are real symmetric Gram matrices.
\end{proposition}
\begin{proof}
For $\widetilde h=\sum_jc_j\widetilde h_j$, the squared norm
$c^\trans M_Hc$ is positive for $c\ne0$ by linear independence.
The numerator is $c^\trans(C_{k,-}^2G_-+C_{k,+}^2G_+)c$.
The supremum of this Rayleigh quotient is the largest generalized
eigenvalue, or equivalently the largest eigenvalue after congruence
by $M_H^{-1/2}$. A change of basis acts on both matrices by the same
invertible congruence and leaves the supremum unchanged.
\end{proof}
When bounds for $C_{k,-}$ and $C_{k,+}$ are unavailable, the
unweighted residuals $\sqrt{\lambda_{\max}(G_\pm,M_H)}$ provide separate
diagnostics for the computed harmonic space. For inexact traces, if
$\Gamma^k$ is Hilbert and Proposition~\ref{prop:trace_perturbed_hodge}
applies to the whole span, the numerator matrix becomes
$3(C_{k,-}^2G_-+C_{k,+}^2G_++C_{k,T}^2G_T)$, where $G_T$ is the Gram
matrix of the traces. A rigorous numerical bound also requires upper
bounds on the stability constants and control of quadrature and residual
evaluation errors.

\section{Randomized recovery of harmonic and exact directions}
\label{sec:random_rates}

The decomposition in Section~\ref{sec:randomized_exact_spaces} leads
to two approximation problems. On multiply connected planar domains
we approximate the harmonic space by exterior potentials. For the
exact component we study a simply connected Stokes problem, where
the harmonic space is trivial and the velocity is the rotated gradient
of a clamped stream function.

\subsection{Random dictionaries}
\label{subsec:random_tools}

Neufeld and Schmocker \cite{Neufeld2026Universal} study random features
in Bochner spaces. We ask when a single sequence of independent samples
almost surely generates a dense span.

\begin{lemma}[Almost-sure density]
\label{lem:as_density_full_support}
Let \(X\) be a separable Banach space and \(\Xi\) a second-countable space. Suppose that \(\Phi:\Xi\to X\) is continuous and that \(\{\xi_j\}_{j\ge1}\) are i.i.d.\ \(\Xi\)-valued random variables with a full-support law. If
\begin{equation}
\cl{\spann\Phi(\Xi)}^{\,X}=X,
\label{eq:deterministic_dictionary_density}
\end{equation}
then, almost surely,
\begin{equation}
\cl{\spann\{\Phi(\xi_j):j\ge1\}}^{\,X}=X.
\label{eq:sampled_dictionary_density}
\end{equation}
\end{lemma}

\begin{proof}
Let $\{U_q\}_{q\ge1}$ be a countable basis of nonempty open subsets of
$\Xi$. Full support gives $\mathbb P(\xi_1\in U_q)>0$ for every $q$.
Independence and the second Borel--Cantelli lemma imply that, with probability
one, the sampled sequence visits every $U_q$ infinitely often. Thus
$\{\xi_j:j\ge1\}$ is dense in $\Xi$ almost surely. On this event, continuity
of $\Phi$ shows that every finite linear combination of elements of
$\Phi(\Xi)$ can be approximated in $X$ by a linear combination of sampled
elements. Taking closures and using
\eqref{eq:deterministic_dictionary_density} proves
\eqref{eq:sampled_dictionary_density}.
\end{proof}

\paragraph{A bias--variance identity.}
Let $\mathsf X$ be a separable real Hilbert space, let
$Y_1,\ldots,Y_N$ be independent copies of a strongly measurable random
variable $Y\in L^2(\mathbb P;\mathsf X)$, and let
$f,z_0\in\mathsf X$ be deterministic. Writing
$\mu=\mathbb EY$ and
$v_N=z_0+N^{-1}\sum_{j=1}^N Y_j$, one has
\begin{equation}
\begin{aligned}
 \mathbb E\|f-v_N\|_{\mathsf X}^2
 &=\|f-z_0-\mu\|_{\mathsf X}^2
   +\frac1N\mathbb E\|Y-\mu\|_{\mathsf X}^2\\
 &\le\|f-z_0-\mu\|_{\mathsf X}^2
   +\frac1N\mathbb E\|Y\|_{\mathsf X}^2.
\end{aligned}
\label{eq:r1_common_bias_variance}
\end{equation}
The identity follows by centering the samples and using independence.

\subsection{Approximation of harmonic fields by random exterior sources}
\label{subsubsec:randomized_harmonic_recovery}

\paragraph{Domain and source regions.}
Let $\Omega\subset\mathbb R^2$ be bounded, connected, and Lipschitz,
with finitely many disjoint boundary components
$\Gamma_0,\ldots,\Gamma_r$ ($r\ge1$), where $\Gamma_0$ is outermost.
Let $G_0,\ldots,G_r$ be the components of
$\mathbb R^2\setminus\overline\Omega$, labeled so that $G_0$ is
unbounded. For each $j=0,\ldots,r$, choose a nonempty bounded open set
$S_j$ with $\overline{S_j}\subset G_j$, and set
$S=\bigcup_{j=0}^r S_j$. Let $\rho$ be a Borel probability measure on
$S$ with $\rho(U)>0$ for every nonempty relatively open
$U\subset S$. In particular, every $S_j$ has positive probability.
Put
\[
 X:=H^{1/2}(\partial\Omega),\qquad
 W:=L^2(\Omega)^2,\qquad
 F(s):=\gamma\Phi_s,\quad
 \Phi_s(x):=\log|x-s|,
\]
where $\gamma$ denotes the $H^1$ trace. Because the finitely many
source regions have positive separation from $\overline\Omega$,
$\Phi_s$ is smooth near $\overline\Omega$, harmonic in $\Omega$,
and $F:S\to X$ is continuous. The Dirichlet harmonic extension
$\mathcal P:X\to H^1(\Omega)$ is bounded; in particular, for harmonic
$v,w\in H^1(\Omega)$,
\begin{equation}
 \|\nabla(v-w)\|_{L^2(\Omega)}
 \le C_D\|\gamma(v-w)\|_X.
 \label{eq:c1_dirichlet_stability}
\end{equation}
The constant $C_D$ depends only on $\Omega$ and the choice of trace norm.

For $\ell=1,\ldots,r$, let $g_\ell\in X$ equal $1$ on
$\Gamma_\ell$ and $0$ on all other boundary components, and let
$\omega_\ell=\mathcal P g_\ell$ be its harmonic measure. For a fixed
choice $\mathcal R=\nabla$ (relative curl) or
$\mathcal R=\nabla^\perp$ (relative divergence), set
$h_\ell=\mathcal R\omega_\ell$.

\begin{lemma}[A basis from harmonic measures]
\label{lem:c1_harmonic_measure_basis}
For the standard planar relative curl or divergence de~Rham
realization on $\Omega$,
\[
 H:=\mcH_0^k=\operatorname{span}\{h_1,\ldots,h_r\}\subset W,
 \qquad\dim H=r.
\]
\end{lemma}
\begin{proof}
Each $\omega_\ell$ is harmonic and constant on each boundary
component. Thus $\nabla\omega_\ell$ has zero tangential trace,
whereas $\nabla^\perp\omega_\ell$ has zero normal trace. Both
have vanishing divergence and scalar curl in $\Omega$; Green's
identity against $H_0^1(\Omega)$ shows orthogonality to the
respective incoming relative exact space. Hence $h_\ell\in H$.
If $\sum_\ell c_\ell h_\ell=0$, then
$\sum_\ell c_\ell\omega_\ell$ is constant in connected $\Omega$.
Its outer-boundary value is zero and its inner-boundary values
are $c_\ell$, so $c_\ell=0$. Finally, the planar relative
Hodge--de~Rham dimension formula gives $\dim H=r$ for $r$
holes \cite{Arnold2006Finite,Arnold2010Finite}; thus these $r$
independent fields form a basis. 
\end{proof}

For i.i.d.\ sources $s_j\sim\rho$, define the nested random spaces
\begin{equation}
 \mathcal V_N:=\operatorname{span}\{1,\Phi_{s_1},\ldots,\Phi_{s_N}\}
 \subset H^1(\Omega)\cap\ker\Delta,
 \qquad
 \omega_{\ell,N}:=\operatorname*{argmin}_{v\in\mathcal V_N}
  \|\gamma v-g_\ell\|_X,
 \label{eq:c1_ideal_harmonic_projection}
\end{equation}
where the minimizing harmonic function is unique even if its coefficients
are not. Set $h_{\ell,N}:=\mathcal R\omega_{\ell,N}$ and
$H_N:=\operatorname{span}\{h_{1,N},\ldots,h_{r,N}\}$.
At finite $N$ these fields may have nonzero relative trace. We therefore
measure the one-sided gap $\delta(H,H_N)$ from $H$ to $H_N$ in the
$W$ norm, as in \eqref{eq:coverage_gap_definition}. Let
\begin{equation}
 \sigma_H^2:=\lambda_{\min}([(h_i,h_j)_W]_{i,j=1}^r)>0
 \label{eq:harmonic_basis_gram}
\end{equation}
by Lemma~\ref{lem:c1_harmonic_measure_basis}.
To see that the random fields are strongly measurable, put
$f_0=\mathbf1_{\partial\Omega}$ and $f_j=F(s_j)$. The boundary projection
of $g_\ell$ has a coefficient vector $G_N^\dagger d_N$, where
$G_N=[(f_i,f_j)_X]$ and $d_N=[(g_\ell,f_i)_X]$.
Continuity of $F$ gives measurable entries, and the Moore--Penrose
pseudoinverse is Borel measurable even where the rank changes.
Applying the bounded harmonic extension and $\mathcal R$ gives strongly
measurable $W$-valued fields $h_{\ell,N}$.
Distances to $H_N$ can be computed by taking infima over rational
coefficient vectors. The gap is the supremum of these distances over
a countable dense subset of the unit sphere of $H$.

\begin{theorem}[Density of exterior source potentials]
\label{thm:c1_random_mfs_density}
Under the preceding assumptions,
\begin{equation}
 \overline{\operatorname{span}\{F(s):s\in S\}}^{\,X}=X,
 \qquad
 \overline{\bigcup_{N\ge1}\gamma\mathcal V_N}^{\,X}=X
 \quad\text{almost surely}.
 \label{eq:c1_trace_density}
\end{equation}
Consequently, for every $\ell=1,\ldots,r$,
\begin{equation}
 \|h_{\ell,N}-h_\ell\|_W\longrightarrow0
 \quad\text{almost surely},
 \qquad
 \delta(H,H_N)\longrightarrow0
 \quad\text{almost surely},
 \label{eq:c1_as_gap}
\end{equation}
and, almost surely, $\dim H_N=r$ for all sufficiently large $N$.
\end{theorem}
\begin{proof}
We adapt a classical potential-theoretic density argument from the method of fundamental
solutions \cite{Alves2009SourcePoints,Bogomolny1985MFS} to the boundary norm
of $H^{1/2}(\partial\Omega)$. Suppose
$f\in H^{-1/2}(\partial\Omega)$ annihilates every $F(s)$,
$s\in S$. Define its (unnormalized) Laplace single-layer potential
\[
 U(y):=\langle f,\gamma_x\log|x-y|\rangle,
 \qquad y\notin\partial\Omega.
\]
The standard Lipschitz-boundary single-layer theory
\cite{McLean2000BIE} gives harmonicity off the boundary,
continuity of its Dirichlet trace from both sides, and a jump of its
weak normal derivatives equal to a nonzero constant multiple of $f$.
Since $f$ annihilates every source trace, $U=0$ on each open set $S_j$. Unique continuation then
gives $U=0$ throughout the connected component $G_j$.
Thus the exterior-side traces vanish on every boundary component,
so the interior trace vanishes by single-layer continuity. Uniqueness
of the interior weak Dirichlet problem gives $U=0$ in $\Omega$.
The jump relation then forces $f=0$. Hahn--Banach proves the first
identity in \eqref{eq:c1_trace_density} (even without the constant
feature).

The source space $S\subset\mathbb R^2$ is second countable,
$X=H^{1/2}(\partial\Omega)$ is separable and $F:S\to X$ is continuous.
Lemma~\ref{lem:as_density_full_support} applied to the full-support
law $\rho$ now gives the second identity in \eqref{eq:c1_trace_density}.

On this probability-one event, nestedness and the minimizing property
in \eqref{eq:c1_ideal_harmonic_projection} yield
$\|\gamma\omega_{\ell,N}-g_\ell\|_X\to0$ for each of the
finitely many indices $\ell$. By \eqref{eq:c1_dirichlet_stability},
$\|h_{\ell,N}-h_\ell\|_W\to0$.
For $h=\sum_\ell c_\ell h_\ell$ with $\|h\|_W=1$,
$\|c\|_2\le\sigma_H^{-1}$ and
$\sum_\ell c_\ell h_{\ell,N}\in H_N$. Hence
\begin{equation}
 \delta(H,H_N)\le\sigma_H^{-1}
 \left(\sum_{\ell=1}^r\|h_{\ell,N}-h_\ell\|_W^2\right)^{1/2}.
 \label{eq:c1_samplewise_gap}
\end{equation}
The right-hand side tends to zero. The image of $c$ under the map
$c\mapsto\sum_\ell c_\ell h_{\ell,N}$ has norm at least
$(\sigma_H-(\sum_\ell\|h_{\ell,N}-h_\ell\|^2)^{1/2})\|c\|_2$.
The map is therefore injective once the square root in
\eqref{eq:c1_samplewise_gap} is less than $\sigma_H$.
Hence $\dim H_N=r$ for all sufficiently large $N$.
\end{proof}

\begin{theorem}[Mean-square error for harmonic measures]
\label{thm:c1_bias_variance}
Under the preceding assumptions, fix $\ell$ and choose
$c\in\mathbb R$ and a measurable $a:S\to\mathbb R$ such that
\[
 V(a):=\int_S|a(s)|^2\|F(s)\|_X^2\,d\rho(s)<\infty,
 \qquad
 \eta_\ell(a,c):=
 \left\|g_\ell-c\mathbf1_{\partial\Omega}
              -\int_Sa(s)F(s)\,d\rho(s)\right\|_X.
\]
Then the ideal boundary-projection solution satisfies
\begin{equation}
 \mathbb E\|h_{\ell,N}-h_\ell\|_W^2
 \le C_D^2\left(\eta_\ell(a,c)^2+\frac{V(a)}{N}\right).
 \label{eq:c1_bias_variance}
\end{equation}
Consequently, under the full-support assumptions of
Theorem~\ref{thm:c1_random_mfs_density},
$\mathbb E\|h_{\ell,N}-h_\ell\|_W^2\to0$.
If, more strongly, there are $c_\ell,a_\ell$ with
$\eta_\ell(a_\ell,c_\ell)=0$ and $V_\ell:=V(a_\ell)<\infty$,
then
\begin{equation}
 \mathbb E\|h_{\ell,N}-h_\ell\|_W^2
 \le\frac{C_D^2V_\ell}{N}.
 \label{eq:c1_unbiased_rate}
\end{equation}
Neither density nor full support alone guarantees such an exact
representation of finite variance.
\end{theorem}
\begin{proof}
Put $Y(s)=a(s)F(s)\in X$. It is Bochner square-integrable since
$\mathbb E\|Y\|_X^2=V(a)<\infty$. The random comparison function
\[
 v_N^{\rm MC}:=c+\frac1N\sum_{j=1}^Na(s_j)\Phi_{s_j}
 \in\mathcal V_N
\]
has boundary trace $c\mathbf1_{\partial\Omega}+N^{-1}\sum_jY(s_j)$.

With $f=g_\ell$ and $z_0=c\mathbf1_{\partial\Omega}$, \eqref{eq:r1_common_bias_variance} bounds
the expected squared trace error of this candidate by $\eta_\ell(a,c)^2+V(a)/N$.

For each realization, the minimizer in \eqref{eq:c1_ideal_harmonic_projection}
has boundary error no larger than that of the comparison function.
Since the minimizer and the target are harmonic, \eqref{eq:c1_dirichlet_stability}
gives \eqref{eq:c1_bias_variance} after squaring and taking expectations.

To prove mean-square convergence, recall from
Theorem~\ref{thm:c1_random_mfs_density} that
$\|h_{\ell,N}-h_\ell\|_W\to0$ almost surely.
Comparison with $v=0\in\mathcal V_N$ gives the uniform bound
$\|h_{\ell,N}-h_\ell\|_W\le C_D\|g_\ell\|_X$.
The result follows by dominated convergence. When the bias vanishes,
\eqref{eq:c1_bias_variance} gives \eqref{eq:c1_unbiased_rate}.
\end{proof}

\begin{theorem}[Approximation of the harmonic space]
\label{thm:c1_gap_transfer}

Suppose all $r$ harmonic measures admit exact representations of finite variance as in
Theorem~\ref{thm:c1_bias_variance}. Set $A_H=C_D^2\sum_{\ell=1}^rV_\ell$, with $\sigma_H$ from
\eqref{eq:harmonic_basis_gram}. Then
\begin{align}
 \mathbb E\delta(H,H_N)^2
 &\le\frac{A_H}{N\sigma_H^2},
 \label{eq:c1_mean_square_gap}\\
 \mathbb P(\dim H_N<r)
 &\le\frac{A_H}{N\sigma_H^2},
 \qquad
 \mathbb P(\delta(H,H_N)>\varepsilon)
 \le\frac{A_H}{N\sigma_H^2\varepsilon^2}
 \quad(\varepsilon>0).
 \label{eq:c1_probability_gap}
\end{align}
The approximations of different harmonic measures may be dependent.

For an admissible field $u=u_{\mathrm{mL}}+b+h$ in the corresponding
relative complex, let
$\widetilde{\mcU}_N=\widetilde u_L+\mcB_N+H_N$ with
$\mcB_N\subset\mcB_0^k$. If the indicated random errors are measurable
and square-integrable, then
\begin{align}
 &\left(\mathbb E\dist_W(u,\widetilde{\mcU}_N)^2\right)^{1/2}
 \le
 \left(\mathbb E\|\widetilde u_L-u_{\mathrm{mL}}\|_W^2\right)^{1/2}
 +\left(\mathbb E\dist_W(b,\mcB_N)^2\right)^{1/2}
 +\frac{\sqrt{A_H}}{\sigma_H\sqrt N}\|h\|_W.
 \label{eq:c1_ad3o_transfer}
\end{align}
\end{theorem}
\begin{proof}
Square \eqref{eq:c1_samplewise_gap}, take expectations and apply
\eqref{eq:c1_unbiased_rate} term by term.
By the injectivity argument in the proof of Theorem~\ref{thm:c1_random_mfs_density},
a loss of rank requires the sum of squared perturbations to be at least
$\sigma_H^2$. Markov's inequality applied to this sum and to the squared
gap gives \eqref{eq:c1_probability_gap}. Substituting
\eqref{eq:c1_mean_square_gap} into \eqref{eq:random_block_transfer}
gives the field estimate.
\end{proof}

\paragraph{Sampling on an annulus.} On $\Omega_R=\{R<|x|<1\}$, $0<R<1$, let
$\rho=p\rho_{\rm in}+(1-p)\rho_{\rm out}$ ($0<p<1$), where
$\rho_{\rm in}$ is uniform on the disk $B_a(0)$, $0<a<R$, and
$\rho_{\rm out}$ has full support on a bounded open set compactly
contained in the unbounded complement. Both source regions are
separated from $\overline\Omega_R$. The mean-value property in
the source variable gives
$\int_{B_a(0)}\log|x-s|\,d\rho_{\rm in}(s)=\log|x|$
for $x\in\Omega_R$. Thus taking the coefficient density equal to
$1/(p\log R)$ on $B_a(0)$ and zero on the outer source region
gives an exact, finite-variance representation of $\omega(x)=\log|x|/\log R$.
This choice meets the hypotheses of Theorem~\ref{thm:c1_random_mfs_density}
and the representation condition in Theorem~\ref{thm:c1_bias_variance}.
For comparison, Proposition~\ref{prop:c1_annulus} gives an explicit error
formula for sources sampled on a single circle.

\paragraph{Discrete projection and sampling stability.}
The projection in \eqref{eq:c1_ideal_harmonic_projection} minimizes
the $H^{1/2}(\partial\Omega)$ error. Pointwise boundary collocation
typically minimizes a discrete $L^2$ error. For a discrete seminorm
$\|\cdot\|_{N,M}$ on boundary functions, a sufficient condition for
quasi-optimality is the norm equivalence
\[
 c_-\|z\|_X^2\le\|z\|_{N,M}^2
 \le c_+\|z\|_X^2
 \quad\bigl(z\in\gamma\mathcal V_N
       +\operatorname{span}\{g_1,\ldots,g_r\}\bigr),
 \qquad 0<c_-\le c_+<\infty.
\]
Apply the lower bound to the trace error of the discrete minimizer
and the upper bound to that of the continuous minimizer. By discrete
minimality, the former error in the continuous norm is at most
$\sqrt{c_+/c_-}$ times the latter.
Estimate~\eqref{eq:c1_dirichlet_stability} then bounds the field error.

Even the continuous $L^2$ norm need not control the $H^{1/2}$ norm
uniformly as the spaces grow. On the unit circle, for example,
$\cos(n\theta)$ has constant $L^2$ norm for $n\ge1$, whereas its
$H^{1/2}$ norm grows like $\sqrt n$.
The constants may depend on the sampled sources and boundary points.
If a deterministic constant bounds $c_+/c_-$ almost surely, it also
bounds the factor in the mean-square estimate. If norm equivalence holds only on a
stability event, an unconditional estimate requires control of the
error on the complementary event.

\subsection{Random stream functions for the Stokes problem}
\label{sec:stokes}
\subsubsection{Stream-function formulation}
\label{subsubsec:stokes_stream_galerkin}

Let $\Omega\subset\RR^2$ be bounded, simply connected and $C^{1,1}$. For the no-slip Stokes
problem with $\nu>0$ and $f\in L^2(\Omega)^2$, divergence-free tests in $V_\sigma=\{v\in
H_0^1(\Omega)^2:\diver v=0\}$ eliminate pressure. The velocity solves
\begin{equation}
	a(u,v)=\ell(v)\quad\text{for all }v\in V_\sigma,
	\qquad
	a(u,v):=\nu(\grad u,\grad v)_{L^2},
	\quad \ell(v):=(f,v)_{L^2}.
\label{eq:stokes_weak}
\end{equation}

We use the bounded Hilbert complex
\[
 0\longrightarrow W^0=H_0^2(\Omega)
 \xrightarrow{D_0=\nabla^\perp}W^1=H_0^1(\Omega)^2
 \xrightarrow{D_1=\operatorname{div}}W^2=L_0^2(\Omega)
 \longrightarrow0,
\]
where $L_0^2(\Omega)=\{f\in L^2(\Omega):\int_\Omega f=0\}$.
The differentials are bounded and satisfy $D_1D_0=0$.
The divergence has mean zero because the velocity has zero trace.
The spaces already incorporate the homogeneous boundary conditions,
so $V^j=V_0^j=W^j$. The $W^1$ norm is the $H^1$ norm of the velocity.
On $H_0^1(\Omega)^2$ the energy norm
$\|v\|_a=\sqrt{\nu}\|\nabla v\|_{L^2}$ is equivalent to
$\sqrt{\nu}\|v\|_{H^1}$.

Define the linear predecessor map
\[
J:H_0^2(\Omega)\to H_0^1(\Omega)^2,
\qquad J\psi:=\perpgrad\psi.
\]

\begin{proposition}[Clamped stream-function representation]
\label{prop:J_into_Vsigma}
The map $J:H_0^2(\Omega)\to V_\sigma$ is a linear isomorphism and
\begin{equation}
\norm{\grad(J\psi)}_{L^2(\Omega)}=\norm{D^2\psi}_{L^2(\Omega)}.
\label{eq:isometry_grad_hess}
\end{equation}
Consequently,
\[
\norm{J\psi}_{H^1(\Omega)}
\simeq
\norm{\psi}_{H^2(\Omega)}
\qquad
\text{for all }\psi\in H_0^2(\Omega).
\]
\end{proposition}

Proposition~\ref{prop:J_into_Vsigma}, proved in
Appendix~\ref{app:stokes_details}, shows that the harmonic space
of this clamped complex is trivial.

Hence \eqref{eq:stokes_weak} is equivalent to finding
$\psi\in H_0^2(\Omega)$ such that
\begin{equation}
\mathfrak a(\psi,\phi)=\mathfrak\ell(\phi)
\quad\text{for all }\phi\in H_0^2(\Omega),
\qquad
\mathfrak a(\psi,\phi):=\nu(D^2\psi,D^2\phi)_{L^2},
\quad \mathfrak\ell(\phi):=(f,J\phi)_{L^2}.
\nonumber
\end{equation}

Take $d_\Gamma\in C^2(\cl\Omega)$ positive in $\Omega$ and zero on its boundary. No condition on
$\partial_n d_\Gamma$ is needed. For $\sigma\in C^2(\RR)$ and parameters
$(\omega_j,b_j)\in\RR^2\times\RR$, set
\begin{equation}
	\varphi_j(x):=d_\Gamma(x)^2\sigma(\omega_j^\trans x+b_j),
	\qquad
	\mcX_N:=\spann\{\varphi_1,\ldots,\varphi_N\},
	\qquad U_N:=J\mcX_N.
\nonumber
\end{equation}
The value and gradient of $d_\Gamma^2$ vanish on the boundary. Hence $\mcX_N\subset H_0^2$ and
every velocity in $U_N$ is divergence-free and satisfies the no-slip boundary condition.
With exact integration the discrete
problem is
\begin{equation}
	\mathfrak a(\psi_N,\phi_N)=\mathfrak\ell(\phi_N)
	\quad\text{for all }\phi_N\in\mcX_N,
	\qquad u_N:=J\psi_N.
\nonumber
\end{equation}

Throughout this Stokes specialization, we use the equivalent Sobolev norm
$\|v\|_{H^2}^2=\|v\|_{L^2}^2+\|\nabla v\|_{L^2}^2+\|D^2v\|_{L^2}^2$,
where the Hessian has the Frobenius norm.

We use the corresponding energy norms
\[
\norm{v}_a:=a(v,v)^{1/2},
\qquad
\norm{\phi}_{\mathfrak a}:=\mathfrak a(\phi,\phi)^{1/2}.
\]

\begin{proposition}[Galerkin best approximation with exact integration]
\label{thm:best_approx}
The discrete problem has a unique solution and
\begin{equation}
\norm{\psi-\psi_N}_{\mathfrak a}
=\inf_{\phi_N\in\mcX_N}\norm{\psi-\phi_N}_{\mathfrak a},
\qquad
\norm{u-u_N}_{a}
=\inf_{v_N\in U_N}\norm{u-v_N}_{a}.
\nonumber
\end{equation}
\end{proposition}

\begin{proof}
The form $\mathfrak a$ is an inner product on $H_0^2(\Omega)$.
Finite-dimensional well-posedness and Galerkin orthogonality give the first
identity, and \eqref{eq:isometry_grad_hess} gives the second.
\end{proof}

\subsubsection{Almost-sure density}

\begin{theorem}[Density of boundary-adapted $\tanh$ functions]
\label{thm:stokes_density_tanh}
Assume $\sigma(t)=\tanh t$ and that $d_\Gamma\in C^2(\cl\Omega)$ satisfies
\begin{equation}
d_\Gamma(x)>0\quad\text{for every }x\in\Omega,
\qquad
d_\Gamma=0\quad\text{on }\partial\Omega.
\nonumber
\end{equation}
If $\{(\omega_j,b_j)\}_{j\ge1}$ are i.i.d.\ with a law having full support
in $\RR^2\times\RR$, then
\begin{equation}
\cl{\bigcup_{N\ge1}\mcX_N}^{\,H_0^2(\Omega)}=H_0^2(\Omega)
\qquad\text{almost surely}.
\label{eq:stokes_tanh_as_density}
\end{equation}
\end{theorem}

\begin{proof}
For $v\in C_c^\infty(\Omega)$ the quotient $v/d_\Gamma^2$ extends by zero near the boundary to a
$C^2$ function. Finite $\tanh$ ridge combinations approximate that function and its first two
derivatives uniformly \cite{Hornik1990Derivatives}. Multiplication by $d_\Gamma^2$ transfers
this to $H^2$ approximation by Lemma~\ref{lem:boundary_factor_mult_est}. Since $C_c^\infty$ is dense
in $H_0^2$, the deterministic span is dense. The same multiplication estimate and continuity of
the first two ridge derivatives in the parameters give continuity into $H_0^2$. Apply
Lemma~\ref{lem:as_density_full_support}.
\end{proof}
The spaces are nested, and their union is dense almost surely.
Proposition~\ref{thm:best_approx} and the equivalence of the Hessian
and $H^2$ norms on the clamped space then give $\psi_N\to\psi$ in
$H_0^2$ and $u_N\to u$ in $H_0^1$.

\subsubsection{An integral representation with a fixed sampling law}
\label{subsubsec:stokes_direct_representation}

Take $\sigma=\tanh$, let $\rho$ be the sampling law of $(\omega,b)$, and write
$\Phi(\omega,b)=d_\Gamma^2\tanh(\omega^\trans x+b)$. Assume that there exists a measurable coefficient function
$\zeta:\RR^2\times\RR\to\RR$ such that
\begin{equation}
\psi=\int \zeta(\omega,b)\Phi(\omega,b)\,\dd\rho(\omega,b)
\quad\text{in }H_0^2(\Omega),
\qquad
\int |\zeta(\omega,b)|^2(1+|\omega|^4)\,\dd\rho<\infty.
\label{eq:stokes_representation_class_identity}
\end{equation}
The product rule and boundedness of the first two derivatives of $\tanh$ give
\begin{equation}
\norm{\Phi(\omega,b)}_{H^2(\Omega)}
\le C_{\Omega,d_\Gamma}(1+|\omega|^2).
\label{eq:stokes_feature_growth_bound}
\end{equation}

\begin{proposition}[Mean-square error for a fixed sampling law]
\label{thm:stokes_representation_rate}
	Let $(\omega_j,b_j)$ be i.i.d.\ with law $\rho$, and suppose
	\eqref{eq:stokes_representation_class_identity} holds.
Let $\psi_N$ be the Galerkin stream function obtained with exact
integration. With expectation taken over the $N$ parameter draws,
there is a constant $C>0$, depending only on $\Omega$ and $d_\Gamma$,
such that
	\begin{equation}
		\mathbb E\norm{\psi-\psi_N}_{H^2(\Omega)}^2
		\le
		\frac{C}{N}
		\int
		|\zeta(\omega,b)|^2(1+|\omega|^4)\,\dd\rho,
	\label{eq:stokes_mc_predecessor_rate_representation}
	\end{equation}
	and
	\begin{equation}
		\mathbb E\norm{u-u_N}_{a}^2
		\le
		\frac{2\nu C_{\Omega,d_\Gamma}^2}{N}
		\int
		|\zeta(\omega,b)|^2(1+|\omega|^4)\,\dd\rho.
	\label{eq:stokes_mc_velocity_rate_representation}
	\end{equation}

\end{proposition}

\begin{proof}
The Galerkin solution $\psi_N$ is measurable by the pseudoinverse argument in Section~\ref{subsubsec:randomized_harmonic_recovery}.
Use $N^{-1}\sum_j\zeta(\omega_j,b_j)\Phi(\omega_j,b_j)$ as a comparison function. Its bias
vanishes by \eqref{eq:stokes_representation_class_identity}, and
\eqref{eq:stokes_feature_growth_bound} bounds the second moment by $2C_{\Omega,d_\Gamma}^2\int
|\zeta|^2(1+|\omega|^4)\,\dd\rho$. Apply \eqref{eq:r1_common_bias_variance}. Galerkin best
approximation bounds the velocity energy error by $\sqrt\nu$ times the comparison error in
$H^2$, and the clamped norm equivalence bounds the predecessor error by a fixed multiple of that
comparison error.
\end{proof}

\subsubsection{Truncation and sampling for spectral Barron functions}
\label{subsubsec:stokes_barron_route}

For a quantitative estimate of $\psi=d_\Gamma^2g$ in $H_0^2(\Omega)$
by this construction, we assume that $g=\psi/d_\Gamma^2$ belongs to
the fourth Fourier-moment class $B^4(\Omega)$ of
Definition~\ref{def:spectral_barron_space}. For $g\ne0$, set
$A=\|g\|_{B^4}$ and choose an extension of $\bar g=g/A$ with weighted
Fourier norm at most two. We
use the corresponding $\tanh$ coefficient density $\alpha_{\bar g}$ and derivative truncation
estimate \eqref{eq:barron_truncation_input} of Hu and Wu
\cite[preprint version, Theorem~4.3 and Lemma~4.4]{HuWuInterfaceRaNN}. For $q\ge1$ truncate to $K_q=[-q,q]^3$.

Let $\pi_q$ be a probability density positive almost everywhere on $K_q$ and zero outside.
For each fixed $q$, draw $\xi_j=(\omega_j,b_j)$ independently from this prescribed law, which
does not depend on the sampled residuals. Set
\[
 \Phi_{\omega,b}:=d_\Gamma^2\tanh(\omega^\trans x+b),\qquad
 \mcX_{M,q}:=\spann\{\Phi_{\omega_j,b_j}:1\le j\le M\}\subset H_0^2(\Omega).
\]
For the selected normalized representation, define
\begin{equation}
 I_q:=\max_{|\beta|\le2}\int_{K_q}
 \frac{|\omega^\beta\alpha_{\bar g}(\omega,-b)|^2(1+|\omega|^2)}{\pi_q(\omega,b)}\,\dd\omega\,\dd b.
 \label{eq:barron_sampling_variance}
\end{equation}
Assume $I_q<\infty$. This moment depends on the Fourier extension,
the coefficient representation, the sampling density and $q$.
Since the coefficient density is bounded on each fixed cube, a positive
lower bound on $\pi_q$ there suffices for finiteness.
Uniform control as $q$ increases requires a separate assumption.
For instance, if $\pi_q$ is uniform on $K_q$, then $1/\pi_q=(2q)^3$
there. For a fixed representation of a nonzero target, $|\alpha_{\bar g}|^2$
has positive integral over some fixed cube $K_{q_0}$. Restricting
the term with $\beta=0$ in \eqref{eq:barron_sampling_variance} to that
cube gives $I_q\ge c q^3$ for all sufficiently large $q$, with $c>0$.

\begin{theorem}[Approximation under a Barron regularity assumption]
\label{thm:stokes_barron_predecessor}
Under the Stokes domain and boundary-factor assumptions, let $\psi=d_\Gamma^2g$ with $g\in B^4(\Omega)$. For $g\ne0$, use the normalized representation, deterministic truncation estimate \eqref{eq:barron_truncation_input}, and sampling law above with $I_q<\infty$. Then
\begin{equation}
 \mathbb E_{\pi_q^{\otimes M}}
 \inf_{\phi_M\in\mcX_{M,q}}\|\psi-\phi_M\|_{H^2(\Omega)}^2
 \le C_{\Omega,d_\Gamma}\|g\|_{B^4(\Omega)}^2
 \left(q^{-2}+\frac{I_q}{M}\right).
\end{equation}
The constant depends on $\Omega$, $d_\Gamma$, and the fixed $\tanh$ representation and auxiliary Fourier construction, but not on $M$, $q$, $g$, or $\pi_q$ except through $I_q$. The zero target has zero error without normalization or a sampling-moment assumption.
\end{theorem}

The proof in Appendix~\ref{app:barron} bounds the squared truncation bias by $C A^2q^{-2}$ and the sampling variance by $C A^2 I_q/M$.

\begin{corollary}[Energy error for the Stokes velocity]
\label{cor:stokes_barron_velocity}
Let $u=J\psi$ solve \eqref{eq:stokes_weak} with $\psi=d_\Gamma^2g$,
and suppose that the hypotheses of Theorem~\ref{thm:stokes_barron_predecessor}
hold.
The Galerkin velocity $u_{M,q}$ computed in $J\mcX_{M,q}$ with exact integration satisfies
\[
\mathbb E\|u-u_{M,q}\|_a^2\le C_{\Omega,d_\Gamma}\nu\|g\|_{B^4}^2(q^{-2}+I_q/M)
\]
for $g\ne0$, with zero error for the zero target. For a fixed target and representation, the
choice $q=q(M)$ depends on how $I_q$ grows under the prescribed sampling laws $\pi_q$. If
$\sup_{q\ge1}I_q<\infty$, choosing $q\asymp\sqrt M$ gives $O(M^{-1})$ mean-square error.
\end{corollary}
\begin{proof}
By Propositions~\ref{prop:J_into_Vsigma} and~\ref{thm:best_approx},
the squared energy error is
$\nu\inf_{\phi\in\mcX_{M,q}}\|D^2(\psi-\phi)\|_{L^2}^2$.
Bounding the Hessian norm by the $H^2$ norm and applying
Theorem~\ref{thm:stokes_barron_predecessor} proves the estimate.
\end{proof}
\begin{center}
\small
\begin{tabular}{>{\raggedright\arraybackslash}p{0.21\textwidth}>{\raggedright\arraybackslash}p{0.35\textwidth}>{\raggedright\arraybackslash}p{0.35\textwidth}}
\toprule
Construction & Error and norm & Sampling assumptions \\
\midrule
Stokes stream functions &
Stream function in $H_0^2$, velocity in $H_0^1$ or the Stokes energy
norm under exact Galerkin projection &
Full support and i.i.d.\ sampling give density. The fixed-law rate uses
\eqref{eq:stokes_representation_class_identity}. The truncation estimate
uses the prescribed laws $\pi_q$ and the corresponding moments $I_q$. \\
\addlinespace
Planar harmonic fields &
Field error and subspace gap in $L^2(\Omega)^2$ for continuous
$H^{1/2}$ boundary projection &
Independent draws from a common law with full support on the source
regions give density. The mean-square rate uses exact integral representations
of finite variance. \\
\bottomrule
\end{tabular}
\end{center}

\section{Implementation and localization}
\label{sec:computational-realization}

The estimates for harmonic measures in Section~\ref{subsubsec:randomized_harmonic_recovery}
concern continuous boundary projection under a prescribed sampling law.
In the experiments we group exterior sources by boundary component,
adapt their locations through scale parameters and fit the data at
boundary points. These samples need not satisfy the open-set support
and independence assumptions of Theorem~\ref{thm:c1_random_mfs_density}.
The Stokes computation likewise uses quadrature in place of exact
integration. The errors below refer to the solutions of the resulting
discrete systems.

\subsection{Random features and trial spaces}
\label{subsec:ad-rann}

For the Cartesian features of AD-RaNN \cite{YangWang2026ADRaNN}, we draw
\(w_j^{(0)}\sim U([-1,1]^d)\) and \(b_j^{(0)}\sim U(\Omega)\)
independently, with centers uniform in area in two dimensions and in
volume in three dimensions. We keep these weights and centers fixed
while adapting the coordinate scales \(\mathbf r=(r_1,\dots,r_d)\).
The resulting features are
\begin{equation}
\phi_j^{(\mathbf r)}(x)
 =\rho\!\left((\mathbf r\odot w_j^{(0)})^\top
 (x-b_j^{(0)})\right),
\label{eq:mc_existing_feature}
\end{equation}
where \(\odot\) denotes componentwise multiplication.
For strong-form least squares, let \(A(\mathbf r)\mu-b\)
denote the sampled residuals with linear coefficients \(\mu\) and right-hand
side \(b\). With ridge parameter \(\lambda\), AD-RaNN updates the scales
using the reduced objective
\[
J_\lambda(\mathbf r)
 =\min_\mu\left\{
 \|A(\mathbf r)\mu-b\|_2^2
 +\lambda\|\mu\|_2^2\right\}.
\]
Among the initial scales and all iterates, we retain the scales that
give the smallest regularized objective. We then refit the output
coefficients by unregularized least squares. The update rule is given
in \cite{YangWang2026ADRaNN}, and we specify the parameters for each
experiment.

Unless otherwise specified, we take $\rho=\tanh$ in
\eqref{eq:mc_existing_feature} and write $\phi_j$ when the scale is clear.
We indicate when different fields use independent features.
Let $e_i$ denote the coordinate vectors. We use $m$ scalar
features $\phi_j$ for direct approximation and $m_S$ predecessor functions
$w_j$ for the differentiated fields. With $d_h=\dim\mcH_0^k$, we compare
the following representations.
\begin{equation}
\label{eq:generic-rann-trial-fields}
	\begin{aligned}
		&\text{AD-RaNN:}\qquad
		&&u^{\mathrm{AD}}
		=
		\sum_{i=1}^{d}\sum_{j=1}^{m}a_{ji}\phi_j e_i,
		\\[2pt]
		&\text{ADSP-RaNN:}\qquad
		&&u^{\mathrm{ADSP}}
		=
		\sum_{j=1}^{m_S} b_j D_{k-1}w_j,
		\\[2pt]
		&\text{ADSP-RaNN-H:}\qquad
		&&u^{\mathrm{ADSP-H}}
		=
		\sum_{j=1}^{m_S} b_j D_{k-1}w_j
		+
		\sum_{\ell=1}^{d_h}c_\ell h_\ell,
		\\[2pt]
		&\text{AD3O-RaNN:}\qquad
		&&u_h^{\mathrm{AD3O}}
        =\widetilde u_L
        +\sum_{j=1}^{m_S}b_jD_{k-1}w_j
        +\sum_{\ell=1}^{d_h}c_\ell\widetilde h_\ell.
	\end{aligned}
\end{equation}

AD-RaNN approximates the field directly and enforces any remaining
constraints through the residual equations.
The adaptive-distribution structure-preserving randomized neural
network (ADSP-RaNN) differentiates
the predecessor functions, so $D_kD_{k-1}w_j=0$ for every column.
If $w_j\in V_0^{k-1}$, the column for $D_{k-1}w_j$ has zero
entries in the relative trace rows. A row can be omitted when the
full trial field satisfies that condition identically. A residual
independent of the linear coefficients can still affect the choice of
scales if it varies with them.
For unrestricted predecessors we impose the traces in the discrete equations.
ADSP-RaNN-H adds harmonic fields.
Following the decomposition in
Theorem~\ref{thm:three_orthogonal_decomposition}, the adaptive-distribution
three-orthogonal randomized neural network (AD3O-RaNN) combines the lift,
exact corrections and harmonic fields in \eqref{eq:perturbed_trial_space}.
The harmonic columns in \eqref{eq:generic-rann-trial-fields} may be
analytic ($h_\ell$) or computed ($\widetilde h_\ell$).

\subsection{Construction of the lift and harmonic fields}
\label{subsubsec:ad3o-lifting}

\paragraph{Lift.}
Given $m_{\mathrm{lift}}$ potential features $\rho_j^L$, the auxiliary solve
determines the coefficients $\widehat\mu_j^L$ by fitting
$\widetilde u_L=\sum_{j=1}^{m_{\mathrm{lift}}}\widehat\mu_j^L\mathcal R_k\rho_j^L$ to
the prescribed differential and trace data. The potential space $X_k$ and map
$\mathcal R_k:X_k\to V^k$ are chosen so that $\rho_j^L\in X_k$ and
$\mathcal R_k X_k\subset(\mcZ_0^k)^\perp$.
For the planar problems with prescribed normal trace, we use the
gradient representation in Proposition~\ref{prop:planar_neumann_lift}.
The range condition gives orthogonality in $W^k$. For the computed
lift to coincide with the canonical lift, it must also satisfy the
data exactly.

\paragraph{Harmonic representatives.}\label{subsec:harmonic-computation}
On multiply connected planar domains, we fit the harmonic measures
in Lemma~\ref{lem:c1_harmonic_measure_basis} using $m_h$ features per
potential. Any constant included in the fit disappears on differentiation.
Exterior logarithmic potentials are harmonic throughout the domain.
Their gradients and rotated gradients therefore have zero interior
divergence and curl in exact arithmetic. The boundary fit determines
the relative traces.
With the convention $\nabla^\perp=(\partial_y,-\partial_x)^\trans$, the divergence of
$\nabla\widetilde\omega_\ell$ is $\Delta\widetilde\omega_\ell$, and the scalar curl of
$\nabla^\perp\widetilde\omega_\ell$ is $-\Delta\widetilde\omega_\ell$.
The mass Gram matrix tests linear independence.
For zero relative traces,
Proposition~\ref{prop:harmonic_certificate_matrix} gives the generalized
eigenvalue formula for the residual bound. For fitted traces the two
interior residuals alone do not control the gap. One can use
Proposition~\ref{prop:trace_perturbed_hodge} if its trace correction
estimate holds uniformly on the computed span. The boundary residual
of a single fitted solution does not provide this estimate.

\paragraph{Main solve.}
We keep the fitted lift and harmonic fields fixed and move the lift
contribution to the right-hand side. The main system determines the
coefficients of the exact corrections, the harmonic amplitudes and any
other unknowns fitted jointly. In AD3O-combine the lifting coefficients
are also unknowns. For identical columns, the resulting space contains
the fixed-lift space. Scale adaptation may select different columns
in the two calculations.

\subsection{Structure-preserving localization}
\label{subsec:predecessor_localization_implementation}
\label{sec:localization_and_cohomology}
Weighting a potential before differentiation preserves the differential
constraint. For a scalar stream function and a smooth multiplier,
\begin{equation}
\nabla^\perp(\chi\psi)
=\chi\nabla^\perp\psi+\psi\nabla^\perp\chi,
\qquad
\nabla\cdot\nabla^\perp(\chi\psi)=0.
\label{eq:r1_local_stream_correction}
\end{equation}
In contrast,
$\nabla\cdot(\chi\nabla^\perp\psi)
=\nabla\chi\cdot\nabla^\perp\psi$.
In three dimensions the corresponding correction is
\[
\nabla\times(\chi A)
=\chi\nabla\times A+\nabla\chi\times A.
\]
Differentiating the weighted predecessor retains the product-rule terms.
Under the assumptions of Appendix~\ref{app:localization_theory},
a partition of unity $\{\chi_\kappa\}$ and local predecessors
$\psi_{\kappa,N}\in V_0^{k-1}$ yield
\[
u_N=u_L+D_{k-1}\!\left(\sum_\kappa
\chi_\kappa\psi_{\kappa,N}\right)+h,\qquad h\in\mcH_0^k.
\]
We localize the exact component and use global harmonic amplitudes.
A weighted sum of different harmonic fields need not be harmonic.

On nonoverlapping subdomains we match the normal traces for
$H(\operatorname{div})$, the tangential traces for $H(\operatorname{curl})$
and any higher-order traces required by the space.
Appendix~\ref{app:localization_theory} gives the precise conditions for
assembly. Harmonic approximation must still be assessed
on the assembled space as a whole.

\section{Numerical experiments}
\label{sec:numerical-examples}

On the annulus we first keep the boundary factor fixed and compare
three choices for the harmonic direction. We omit it, supply it
analytically or compute it numerically.
The two-wire and two-hole problems separate the role of the lift,
which carries the nonhomogeneous trace data, from that of the harmonic
amplitudes determined in the main solve.

\paragraph{Errors, degrees of freedom and timings.}
For a nonzero reference field $v^*$ the relative $L^2$ error is
$\|v_h-v^*\|_{L^2(\Omega)}/\|v^*\|_{L^2(\Omega)}$, evaluated with the spatial rule of the
example. On the Stokes disk $p^*=0$, so the pressure-field error is $\|p_h\|_{L^2(\Omega)}$.
For a single-run error or residual $E^{(s)}$, the tables give its root-mean-square value
over the five main seeds 2026--2030,
$E^{\rm RMS}=(S^{-1}\sum_{s=1}^S(E^{(s)})^2)^{1/2}$, $S=5$.
On the annulus and in the two-wire and two-hole problems we
construct the numerical harmonic fields with seed~1 and keep them
fixed across the five main solves. These RMS errors therefore describe the numerical solutions
for a fixed harmonic space. They do not estimate the expected squared
gap in Theorem~\ref{thm:c1_gap_transfer}.
MainDOF counts the free coefficients in the main system, including
harmonic amplitudes and any pressure coefficients fitted jointly.
The columns $\mathrm{dof}_L,\mathrm{dof}_H$ give the number of frozen lift
coefficients and the total number of coefficients used to construct the
harmonic fields, respectively. The latter count includes constant
potential modes for all right-hand sides. The column $\mathrm{dof}_p$
gives the size of the pressure basis. For Stokes flow in the disk,
AD3O-RaNN recovers the pressure separately and excludes its coefficients
from MainDOF. A dash indicates that a stage is absent.

We report mean times in seconds over the five seeds. The times
$t_L,t_H,t_s$ include adaptation, assembly and fitting for the lift,
the harmonic fields and the main system, respectively.
The total time is $t_\Sigma=t_L+t_H+t_s$, with $t_s=t_\Sigma$ when
neither auxiliary stage is needed. We count the original construction
time for cached fields and exclude loading, error evaluation and
diagnostic postprocessing. For the disk, $t_s$ includes the pressure
recovery time $t_p$. Computations used two Intel Xeon Gold 6530 CPUs and an NVIDIA GeForce RTX 5090 GPU, with Python 3.12.3, NumPy 2.5.3,
SciPy 1.18.1, PyTorch 2.13.0, and CUDA 13.0.

\subsection[Harmonic completion and boundary adaptation on an annulus]{Harmonic completion and boundary adaptation on an annulus}

\begin{example}[Irrotational shifted Hodge--Laplace problem]
\label{subsec:irrotational-annulus}

We take the two-dimensional annulus
\begin{equation}
	\Omega
	=
	\left\{
	(x,y)\in\mathbb R^2:
	\frac{1}{2}<r<1
	\right\},
	\qquad
	r=\sqrt{x^2+y^2}.
\nonumber
\end{equation}
For a vector field $u=(u_1,u_2)^\top$, we define
\begin{equation}
	\operatorname{curl}u
	=
	\partial_xu_2-\partial_yu_1.\nonumber
\end{equation}
The problem is
\begin{equation}
	\left\{
	\begin{aligned}
	u-\nabla(\nabla\cdot u) &= f
		&&\text{in }\Omega,\\
		\operatorname{curl}u &=0
		&&\text{in }\Omega,\\
	u\cdot\tau &=0
		&&\text{on }\partial\Omega,\\
		\nabla\cdot u &=0
		&&\text{on }\partial\Omega,
	\end{aligned}
	\right.
\nonumber
\end{equation}
where $\tau$ denotes the unit tangential vector on the boundary.

For the manufactured solution, define
\begin{equation}
	q(x,y)
	=
	\left(
	r^2-\frac{1}{4}
	\right)
	\left(
	1-r^2
	\right),
	\qquad
	q_{\max}
	=
	\frac{9}{64},
	\qquad
	Q_3(x,y)
	=
	\left(
	\frac{q(x,y)}{q_{\max}}
	\right)^3.
\label{eq:irrotational-annulus-Q3}
\end{equation}
We construct the exact solution as
\begin{equation}
u^\ast
	=
	0.06\,\nabla\left(Q_3(x,y)G_3(x,y)\right)
	+
	\frac{1}{2\log(1/2)}
	\begin{pmatrix}
		x/r^2\\
		y/r^2
	\end{pmatrix}.
\end{equation}

The oscillatory factor is
\begin{equation}
	\begin{aligned}
		G_3(x,y)
		={}&
		1.10e^{-13\left[1.7(x-0.57)^2+(y+0.23)^2\right]}
		\!\times\sin\left(15\pi(0.81x-0.36y+0.14)+7\pi xy+2\pi y^2\right)
		\\
		&-0.88e^{-15\left[(x+0.48)^2+1.9(y-0.51)^2\right]}
	    \!\times\cos\left(18\pi(0.27x+0.91y-0.08)+5\pi(x^2+0.6xy)\right)
		\\
		&+0.73e^{-11\left[1.4(x+0.16)^2+(y+0.73)^2\right]}
		\!\times\sin\left(13\pi(-0.62x+0.47y+0.19)+6\pi y(x-y)\right)
		\\
		&+0.38\sin\left(12\pi(x+0.29y+0.07)\right)
		\cos\left(10\pi(y-0.17x+0.12)\right).
	\end{aligned}
\nonumber
\end{equation}
We obtain the source term by substituting the manufactured field into the governing equation.

\end{example}

We use the relative de~Rham complex
\begin{equation}
	H_0^1(\Omega)
	\xrightarrow{\nabla}
	H_0(\operatorname{curl};\Omega)
	\xrightarrow{\operatorname{curl}}
	L^2(\Omega).
\nonumber
\end{equation}
For this annulus, the harmonic space is one-dimensional, with the explicit
basis function
\begin{equation}
	h(x,y)
	=
	\frac{1}{\log(1/2)}
	\begin{pmatrix}
		x/r^2\\
		y/r^2
	\end{pmatrix}.
\nonumber
\end{equation}
Since the boundary constraints are homogeneous, the lifting component
vanishes in this example. The irrotational solution is therefore represented
by a relative exact component and a harmonic component.
Set $Q_1=q/q_{\max}$ and use $Q_3$ from \eqref{eq:irrotational-annulus-Q3}. The main
dictionaries use the Cartesian $\tanh$ features of \eqref{eq:mc_existing_feature}.

For the structure-preserving methods, we set
$D_{k-1}=\nabla$ and use $w_j=Q_1\phi_j^{(\mathbf r)}$. The factor $Q_1$ enforces
the homogeneous tangential trace. ADSP-RaNN contains only this exact block,
whereas ADSP-RaNN-H supplements it with the explicit harmonic basis function
$h$. AD3O-RaNN uses the same exact block together with the numerically
computed harmonic field $h_N$.
In the $Q_3$ variant we replace $Q_1$ by $Q_3$.
The higher order of vanishing at the boundary enforces the divergence
condition there for the relative exact component.
The harmonic field obtained from exterior logarithmic potentials is
harmonic in the interior, but its boundary trace is approximate.
The residuals reported for the full field include the contribution
of this approximation and the effects of floating-point differentiation.

The strong-form systems use $4000$ interior points and $500$ points on each
boundary circle. Let $m$ denote the number of randomized main features. We take $m\in\{1500,2500,3500,4500\}$ and five independent random seeds, 2026--2030. The main feature scale is initialized at $\mathbf r=(7,7)$ and adapted for four steps with learning rate $0.05$ and ridge
parameter $10^{-7}$, followed by an unregularized final solve. The PDE, curl,
tangential-trace, and boundary-divergence residual weights are $1$, $10$,
$10$, and $10$, respectively.

\begin{table}[H]
	\centering
	\setlength{\tabcolsep}{2pt}
	\caption{Harmonic enrichment and boundary adaptation on the annulus (Example~\ref{subsec:irrotational-annulus}).}
	\label{tab:annulus_rann_comparison}
	\footnotesize
	\begin{adjustbox}{max width=\linewidth}
		\begin{tabular}{@{}lccccccccc@{}}
			\toprule
			Method & $m$ & MainDOF & $\mathrm{dof}_H$
			& $E_{u,\mathrm{rel}L^2}^{\mathrm{RMS}}$
			& $E_{\mathrm{curl}}^{\mathrm{RMS}}$
			& $E_{\tau}^{\mathrm{RMS}}$
			& $E_{\mathrm{div},\partial\Omega}^{\mathrm{RMS}}$
			& $(t_L,t_H,t_s)$ (s) & $t_{\Sigma}$ (s) \\
			\midrule
			AD-RaNN & 1500 & 3000 & -- & 4.160 & 29.832 & 4.270 & 17.207 & $(--,--,28.90)$ & 28.90 \\
			AD-RaNN & 2500 & 5000 & -- & 2.179e-1 & 4.865 & 1.551e-1 & 7.946e-1 & $(--,--,88.62)$ & 88.62 \\
			AD-RaNN & 3500 & 7000 & -- & 4.113e-2 & 1.928 & 1.569e-2 & 8.824e-2 & $(--,--,280.37)$ & 280.37 \\
			AD-RaNN & 4500 & 9000 & -- & 4.832e-2 & 3.002 & 4.815e-3 & 3.203e-2 & $(--,--,748.75)$ & 748.75 \\
			\midrule
			ADSP-RaNN & 1500 & 1500 & -- & 8.952e-1 & 1.812e-6 & 3.976e-6 & 12.489 & $(--,--,7.01)$ & 7.01 \\
			ADSP-RaNN & 2500 & 2500 & -- & 8.836e-1 & 9.517e-8 & 2.664e-7 & 4.213e-1 & $(--,--,16.11)$ & 16.11 \\
			ADSP-RaNN & 3500 & 3500 & -- & 8.836e-1 & 1.641e-8 & 3.956e-8 & 1.968e-1 & $(--,--,29.68)$ & 29.68 \\
			ADSP-RaNN & 4500 & 4500 & -- & 8.836e-1 & 8.535e-9 & 2.326e-8 & 1.701e-1 & $(--,--,52.19)$ & 52.19 \\
			\midrule
			ADSP-RaNN-H & 1500 & 1501 & -- & 1.398 & 1.799e-6 & 4.155e-6 & 12.588 & $(--,--,6.99)$ & 6.99 \\
			ADSP-RaNN-H & 2500 & 2501 & -- & 1.150e-1 & 9.914e-8 & 2.494e-7 & 3.929e-1 & $(--,--,16.07)$ & 16.07 \\
			ADSP-RaNN-H & 3500 & 3501 & -- & 7.574e-3 & 1.629e-8 & 4.334e-8 & 4.840e-2 & $(--,--,29.63)$ & 29.63 \\
			ADSP-RaNN-H & 4500 & 4501 & -- & 5.355e-3 & 5.163e-9 & 1.378e-8 & 1.437e-2 & $(--,--,51.94)$ & 51.94 \\
			\midrule
			AD3O-RaNN & 1500 & 1501 & 501 & 1.496 & 1.812e-6 & 3.981e-6 & 12.560 & $(--,4.11,7.00)$ & 11.11 \\
			AD3O-RaNN & 2500 & 2501 & 501 & 1.040e-1 & 1.033e-7 & 2.662e-7 & 4.152e-1 & $(--,4.11,16.12)$ & 20.23 \\
			AD3O-RaNN & 3500 & 3501 & 501 & 7.651e-3 & 1.624e-8 & 4.267e-8 & 4.831e-2 & $(--,4.11,29.54)$ & 33.65 \\
			AD3O-RaNN & 4500 & 4501 & 501 & 5.484e-3 & 5.394e-9 & 1.344e-8 & 1.441e-2 & $(--,4.11,51.56)$ & 55.68 \\
			\midrule
			AD3O-RaNN-$Q_3$ & 1500 & 1501 & 501 & 4.031e-1 & 2.155e-7 & 1.913e-11 & 2.371e-14 & $(--,4.11,6.50)$ & 10.62 \\
			AD3O-RaNN-$Q_3$ & 2500 & 2501 & 501 & 9.062e-3 & 8.121e-9 & 2.242e-11 & 7.429e-15 & $(--,4.11,14.96)$ & 19.07 \\
			AD3O-RaNN-$Q_3$ & 3500 & 3501 & 501 & 1.407e-3 & 1.101e-9 & 2.227e-11 & 7.020e-15 & $(--,4.11,27.84)$ & 31.95 \\
			AD3O-RaNN-$Q_3$ & 4500 & 4501 & 501 & 2.974e-4 & 4.232e-10 & 2.228e-11 & 7.074e-15 & $(--,4.11,48.90)$ & 53.01 \\
			\bottomrule
		\end{tabular}
	\end{adjustbox}
\end{table}

With seed $1$, we fit the harmonic potential using $m_h=500$ logarithmic
features and $2000$ points on each boundary circle. We check the divergence
and curl of the resulting field at independently sampled interior points.
The two feature scales are
initialized at $(0.4,0.4)$ and $(1.8,1.8)$ and adapted for four steps with
learning rate $0.03$ and ridge parameter $10^{-7}$. The logarithmic features $\Phi_s(x)=\log|x-s|$ from Section~\ref{subsubsec:randomized_harmonic_recovery} are supplemented by the constant function $1$. The $500$ source points are divided equally between the hole and the exterior of the outer boundary. Their locations are obtained by sampling independent uniform
angles on the inner and outer boundary circles, then scaling the coordinates by the corresponding adaptive scales. The sampled angles remain fixed, with the inner and outer scales constrained to $(0,1)$ and $(1,\infty)$, respectively. Errors are evaluated using an $80\times160$ Gauss--Legendre rule in the annulus and $200$ Gauss--Legendre nodes on each boundary circle, with area and arc-length weights, respectively. Curl and boundary residuals are integral $L^2$ norms without training multipliers.

\begin{figure}[H]
\centering
\includegraphics[width=0.82\textwidth]{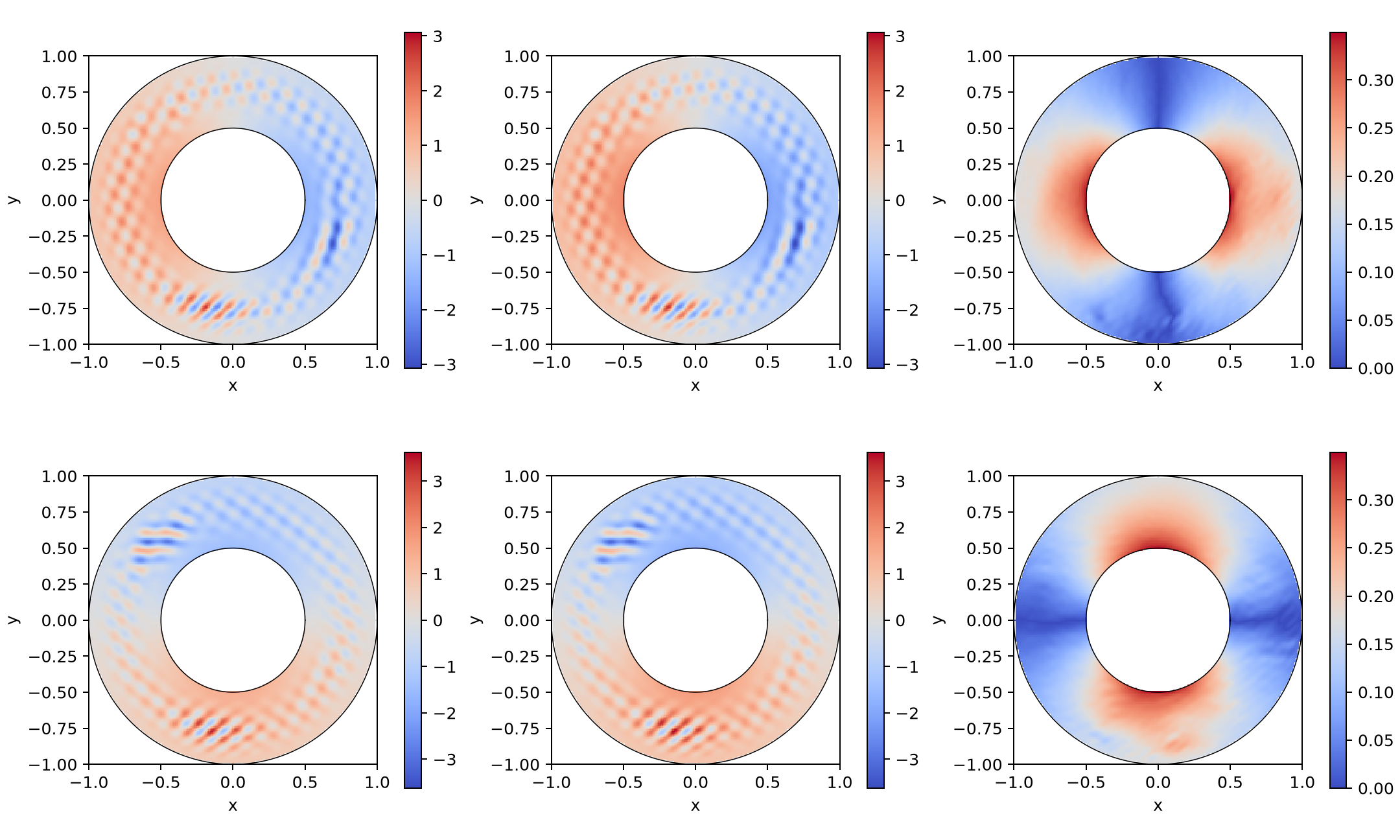}
\caption{AD3O-RaNN-$Q_3$ approximation for Example~\ref{subsec:irrotational-annulus} with $m=1500$ and seed $2026$. Rows correspond to $u_1$ and $u_2$, and columns to the exact solution, numerical approximation, and absolute error.}
\label{fig:annulus_result}
\end{figure}

Both harmonic representations add one free amplitude to the main system.
Computing the numerical representative also requires $501$ auxiliary
potential coefficients, including the constant.

For the three methods using $Q_1$ in Table~\ref{tab:annulus_rann_comparison},
the main difference is the treatment of the harmonic direction.
With relative gradients alone, the RMS relative field error remains at
$0.8836$ to four decimal places for widths from $2500$ to $4500$.
The manufactured field has harmonic component $h/2$, so every
$v_N$ in the relative-gradient trial space satisfies, by
\eqref{eq:incomplete_harmonic_error_floor},
\[
 \|u^*-v_N\|\ge\frac{\|h\|}{2},
 \qquad
 \frac{\|u^*-v_N\|}{\|u^*\|}\ge\frac{\|h\|}{2\|u^*\|},
 \qquad \|\cdot\|=\|\cdot\|_{L^2(\Omega)} .
\]
This continuous $L^2$ lower bound is independent of width.
Here $\|h/2\|^2=\pi/(2\log 2)$. Evaluating $\|u^*\|$ by the
stated quadrature gives a relative lower bound of approximately
$0.8836$, in agreement with the last three ADSP-RaNN entries in
Table~\ref{tab:annulus_rann_comparison}.
At $m=4500$,
adding the analytic harmonic field reduces the RMS relative error
to $5.355\times10^{-3}$. The computed field gives almost the same
error, $5.484\times10^{-3}$.
\par
At $m=1500$ with $Q_1$ fixed, the corresponding errors are $0.8952$
without a harmonic field, $1.398$ with the analytic field and $1.496$
with the computed field. Enlarging a fixed trial space cannot increase
its best $L^2$ approximation error. The tabulated errors, however,
come from separate residual fits with adaptive scales.
At $m=4500$, replacing $Q_1$ by $Q_3$ while keeping the
computed harmonic field fixed reduces the RMS relative error to
$2.974\times10^{-4}$.
The tangential trace and boundary divergence residuals are then of
orders $10^{-11}$ and $10^{-14}$, respectively.
Figure~\ref{fig:annulus_result} shows the $Q_3$ solution for $m=1500$ and seed~2026.

\subsection{Lifting and circulation in two-wire magnetostatics}

The domain is the unit disk with two circular holes removed. The magnetic field $H$ satisfies
$\nabla\cdot H=\operatorname{curl}H=0$ in the domain. The data prescribe $H\cdot n$ on the
boundary and the circulation on a counterclockwise loop around each hole. The manufactured
solution and the auxiliary fits are given in Appendix~\ref{app:two_wire_details}.

The Neumann lift $H_{\rm mL}=\nabla\phi$ carries the prescribed normal
trace and has zero periods. Subtracting this lift and the relative harmonic component leaves
$\nabla^\perp\psi$ with $\psi\in H_0^1(\Omega)$ and $-\Delta\psi=0$. Hence the relative exact
correction vanishes for this manufactured field.

With the lift constructed from $m$ logarithmic features and held fixed,
only the two circulation amplitudes
remain free. For $m\ge500$, the RMS relative field error is
$1.137\times10^{-10}$ at all reported widths.
Over the same widths, fitting the lift jointly gives RMS relative field errors between $1.538\times10^{-14}$
and $1.122\times10^{-13}$ (Table~\ref{tab:rann_2wire_comparison}).
For exterior logarithmic potentials, both interior differential
residuals vanish analytically. Under the $300$-node normalization rule,
the two harmonic coefficients equal the discrete circulations of the
harmonic component. For $m_{\rm exact}=0$ the normal trace still depends on
the boundary fit. The other comparisons also involve a
change of lifting functions (tanh or logarithmic) or the use of
unrestricted predecessors with boundary conditions imposed through
residual equations.

\subsection{Oseen--Brinkman flow in a domain with two holes}

The lift supplies the normal data and a $Q$-weighted stream function
generates the relative exact correction.
By Lemma~\ref{lem:c1_harmonic_measure_basis}, two independent directions
are needed to span the harmonic space.
The momentum equation couples velocity and pressure. We impose the
boundary curl condition in the main system.

\begin{example}[Oseen--Brinkman problem on a two-hole domain]
\label{subsec:oseen-brinkman-two-hole}

We consider the steady incompressible Oseen--Brinkman problem on a
two-dimensional domain with two elliptical holes.

The domain and its boundary components are defined by
\begin{equation}
\left\{
\begin{aligned}
 \Omega&=E_0\setminus\bigl(\overline{E_1}\cup\overline{E_2}\bigr),\quad \partial\Omega=\Gamma_0\cup\Gamma_1\cup\Gamma_2,\quad
 \Gamma_i=\partial E_i,\quad i=0,1,2\\
 E_0&=\left\{(x,y):
 \frac{x^2}{1.2^2}+\frac{y^2}{0.9^2}<1\right\},\\
 E_1&=\left\{(x,y):
 \frac{(x+0.5)^2}{0.2^2}+\frac{(y-0.2)^2}{0.1^2}<1\right\},\quad E_2=\left\{(x,y):
 \frac{(x-0.4)^2}{0.1^2}+\frac{(y+0.2)^2}{0.2^2}<1\right\}.
\end{aligned}
\right.
\nonumber
\end{equation}

The problem is
\begin{equation}
	\left\{
	\begin{aligned}
		\alpha u-\nu\Delta u+(\beta\cdot\nabla)u+\nabla p
		&=f
		&&\text{in }\Omega,\\
		\nabla\cdot u
		&=0
		&&\text{in }\Omega,\\
	u\cdot n
		&=g_n
		&&\text{on }\partial\Omega,\\
		\operatorname{curl}u
		&=g_{\operatorname{curl}}
		&&\text{on }\partial\Omega,\\
		\int_\Omega p\,\mathrm{d}x
		&=0.
	\end{aligned}
	\right.
\nonumber
\end{equation}
Here $u=(u_1,u_2)^\top$, and for a two-dimensional vector field
\begin{equation}
	\operatorname{curl}u
	=
	\partial_xu_2-\partial_yu_1.
\nonumber
\end{equation}
We take
\begin{equation}
	\alpha=2,
	\qquad
	\nu=0.05,
	\qquad
	\beta(x,y)=(1+y,-x)^\top.
\nonumber
\end{equation}

Define
\begin{equation}
	Q(x,y)=(1-\frac{x^2}{1.2^2}-\frac{y^2}{0.9^2})[(x+0.5)^2+4(y-0.2)^2-0.2^2][4(x-0.4)^2+(y+0.2)^2-0.2^2],
\nonumber
\end{equation}
so that \(Q=0\) on \(\partial\Omega\). Let
\begin{equation}
	F(x,y)
	=
	\sin(2\pi x)\sin(\pi y)
	+
	0.3\cos(\pi x)\sin(2\pi y)
	+
	0.2x^2y.
\nonumber
\end{equation}
The exact velocity is constructed as
\begin{equation}
u^*
	=
	0.2\nabla^\perp(QF)
	+
	\frac{2}{5\pi}
	\begin{pmatrix}
		-\dfrac{y-0.2}{R_1^2}\\[1mm]
		\dfrac{x+0.5}{R_1^2}
	\end{pmatrix}
	-
	\frac{3}{10\pi}
	\begin{pmatrix}
		-\dfrac{y+0.2}{R_2^2}\\[1mm]
		\dfrac{x-0.4}{R_2^2}
	\end{pmatrix},
\nonumber
\end{equation}
where
\begin{equation}
	R_1^2=(x+0.5)^2+(y-0.2)^2,
	\qquad
	R_2^2=(x-0.4)^2+(y+0.2)^2.
\nonumber
\end{equation}

The exact pressure is defined by
\begin{equation}
p^*(x,y)
	=
p_0(x,y)
	-
	\frac{1}{|\Omega|}
	\int_\Omega p_0(\mathbf{x})\,\mathrm{d}\mathbf{x},\quad p_0(x,y)
	=
	0.4\sin(\pi x)\cos(2\pi y)
	+
	0.2xy
	+
	0.1x^2.
\nonumber
\end{equation}
The source $f$ and the boundary data $g_n$ and
$g_{\operatorname{curl}}$ are computed from $(u^*,p^*)$.

\end{example}

We use the divergence-free complex
\begin{equation}
	H_0^1(\Omega)
	\xrightarrow{\nabla^\perp}
	H_0(\operatorname{div};\Omega)
	\xrightarrow{\nabla\cdot}
	L^2(\Omega).
\end{equation}

In \eqref{eq:generic-rann-trial-fields}, AD-RaNN uses componentwise
tanh features and ADSP-RaNN uses unrestricted tanh predecessors.
Both impose the boundary conditions by least squares. AD3O-RaNN combines a fixed lift
$\widetilde u_L=\nabla\widetilde\phi$, exact corrections
$\nabla^\perp(Q\phi_j^{(r_u)})$, and two computed harmonic
candidates $\widetilde h_\ell=\nabla^\perp\widetilde\omega_\ell$,
$\ell=1,2$. Exterior logarithms enforce the interior Laplace
equations for the lifting and harmonic potentials.
The exact corrections have zero normal trace. In the fixed-lift
space only the two harmonic amplitudes can change the normal trace.
In AD3O-combine the lifting coefficients are also free, so the
normal trace can depend on both sets of coefficients. Both main
systems retain the normal-trace and boundary curl equations.
The pressure uses an independent bank of mean-zero tanh features,
\begin{equation}
p_h
	=
	\sum_{\ell=1}^{m_p}d_\ell\eta_\ell,
	\qquad
	\eta_\ell
	=
	\phi_{\ell,p}^{(r_p)}
	-
	\frac{1}{|\Omega|}
	\int_\Omega\phi_{\ell,p}^{(r_p)}\,\mathrm{d}x.
	\label{eq:pressure-zero-mean-normalization}
\end{equation}

	We use $1400$ interior collocation points sampled uniformly
	by area, $700$ outer-boundary points, and $400$ points on each
	hole boundary, with boundary points equally spaced in the
	parameter angle. The widths are $m\in\{250,500,750,1000\}$:
	the baselines use velocity and pressure width $m$, while the
	AD3O variants use
	$m_{\mathrm{lift}}=m_{\mathrm{exact}}=m_p=m$.
	Each setting is run with seeds $2026$--$2030$.

	Starting from $r_u=r_p=(1,1)$, we use four adaptive steps
	with learning rate $0.05$ and ridge parameter $10^{-10}$,
	then refit without regularization. All main residual
	multipliers are $1$.
	Velocity errors and interior residuals use area-weighted
	Monte Carlo integration with $30000$ independent points;
	boundary residuals use arc-length weights on the sampled
	nodes. Residuals are integral $L^2$ norms without training
	multipliers. Pressure errors and mean-zero normalization use
	a $32\times128$ radial--angular Gauss--Legendre rule per ellipse,
	subtracting both hole integrals from the outer integral.
	$E_{p,\mathrm{mean}}^{\mathrm{RMS}}$ is the RMS absolute mean
	of the normalized pressure.

	\begin{table}[H]
	\centering
	\setlength{\tabcolsep}{2pt}
	\caption{Velocity and pressure errors for Oseen--Brinkman flow with two holes (Example~\ref{subsec:oseen-brinkman-two-hole}).}
	\label{tab:rann_comparison}
	\footnotesize
	\begin{adjustbox}{max width=\linewidth}
		\begin{tabular}{@{}l*{12}{c}@{}}
			\toprule
			Method & $m$ & MainDOF & $(\mathrm{dof}_L,\mathrm{dof}_H)$
			& $\mathrm{dof}_p$
			& $E_{u,\mathrm{rel}L^2}^{\mathrm{RMS}}$
			& $E_{p,\mathrm{rel}L^2}^{\mathrm{RMS}}$
			& $E_{\mathrm{div}}^{\mathrm{RMS}}$
			& $E_{u,n}^{\mathrm{RMS}}$
			& $E_{\mathrm{curl},\partial\Omega}^{\mathrm{RMS}}$
			& $E_{p,\mathrm{mean}}^{\mathrm{RMS}}$
			& $(t_L,t_H,t_s)$ (s) & $t_{\Sigma}$ (s) \\
			\midrule
			AD-RaNN & 250 & 750 & $(--,--)$ & 250 & 2.357e-1 & 1.299 & 3.036e-1 & 4.622e-1 & 5.465e-1 & 1.442e-7 & $(--,--,2.92)$ & 2.92 \\
			AD-RaNN & 500 & 1500 & $(--,--)$ & 500 & 2.489e-1 & 1.333 & 4.460e-1 & 4.727e-1 & 4.794e-1 & 1.218e-7 & $(--,--,6.36)$ & 6.36 \\
			AD-RaNN & 750 & 2250 & $(--,--)$ & 750 & 2.553e-1 & 1.379 & 4.984e-1 & 4.685e-1 & 4.454e-1 & 9.238e-8 & $(--,--,11.79)$ & 11.79 \\
			AD-RaNN & 1000 & 3000 & $(--,--)$ & 1000 & 2.603e-1 & 1.387 & 5.151e-1 & 4.684e-1 & 4.319e-1 & 8.706e-8 & $(--,--,19.92)$ & 19.92 \\
			\midrule
			ADSP-RaNN & 250 & 500 & $(--,--)$ & 250 & 2.292e-1 & 1.206 & 2.678e-8 & 4.725e-1 & 5.688e-1 & 9.796e-8 & $(--,--,1.35)$ & 1.35 \\
			ADSP-RaNN & 500 & 1000 & $(--,--)$ & 500 & 2.502e-1 & 1.270 & 8.491e-8 & 4.758e-1 & 4.892e-1 & 2.175e-7 & $(--,--,3.37)$ & 3.37 \\
			ADSP-RaNN & 750 & 1500 & $(--,--)$ & 750 & 2.635e-1 & 1.338 & 1.051e-7 & 4.780e-1 & 4.691e-1 & 8.858e-8 & $(--,--,5.64)$ & 5.64 \\
			ADSP-RaNN & 1000 & 2000 & $(--,--)$ & 1000 & 2.734e-1 & 1.364 & 1.093e-7 & 4.779e-1 & 4.394e-1 & 1.372e-7 & $(--,--,8.57)$ & 8.57 \\
			\midrule
			AD3O-RaNN & 250 & 502 & $(250,1002)$ & 250 & 4.966e-4 & 3.220e-3 & 2.383e-10 & 8.727e-4 & 1.094e-3 & 4.564e-12 & $(0.33,2.20,1.51)$ & 4.04 \\
			AD3O-RaNN & 500 & 1002 & $(500,1002)$ & 500 & 5.296e-5 & 3.651e-4 & 6.490e-11 & 8.890e-5 & 2.118e-4 & 1.802e-12 & $(0.61,2.20,3.47)$ & 6.28 \\
			AD3O-RaNN & 750 & 1502 & $(750,1002)$ & 750 & 5.166e-5 & 3.698e-4 & 4.770e-11 & 8.933e-5 & 2.207e-4 & 1.066e-12 & $(1.18,2.20,5.69)$ & 9.07 \\
			AD3O-RaNN & 1000 & 2002 & $(1000,1002)$ & 1000 & 5.283e-5 & 3.817e-4 & 5.445e-11 & 8.932e-5 & 2.331e-4 & 1.706e-12 & $(1.62,2.20,8.80)$ & 12.63 \\
			\midrule
			AD3O-combine & 250 & 752 & $(--,1002)$ & 250 & 4.577e-5 & 1.745e-4 & 1.174e-10 & 1.032e-3 & 8.092e-5 & 7.131e-13 & $(--,2.20,2.49)$ & 4.69 \\
			AD3O-combine & 500 & 1502 & $(--,1002)$ & 500 & 1.516e-6 & 7.596e-6 & 1.715e-11 & 4.117e-5 & 1.183e-5 & 1.803e-13 & $(--,2.20,5.73)$ & 7.93 \\
			AD3O-combine & 750 & 2252 & $(--,1002)$ & 750 & 5.513e-7 & 3.601e-6 & 7.218e-12 & 1.078e-5 & 4.683e-6 & 1.380e-13 & $(--,2.20,10.80)$ & 13.00 \\
			AD3O-combine & 1000 & 3002 & $(--,1002)$ & 1000 & 3.973e-7 & 2.844e-6 & 4.751e-12 & 3.678e-6 & 3.205e-6 & 5.377e-14 & $(--,2.20,18.33)$ & 20.53 \\
			\bottomrule
		\end{tabular}
	\end{adjustbox}
\end{table}

\begin{figure}[H]
	\centering
	\includegraphics[width=0.82\textwidth]{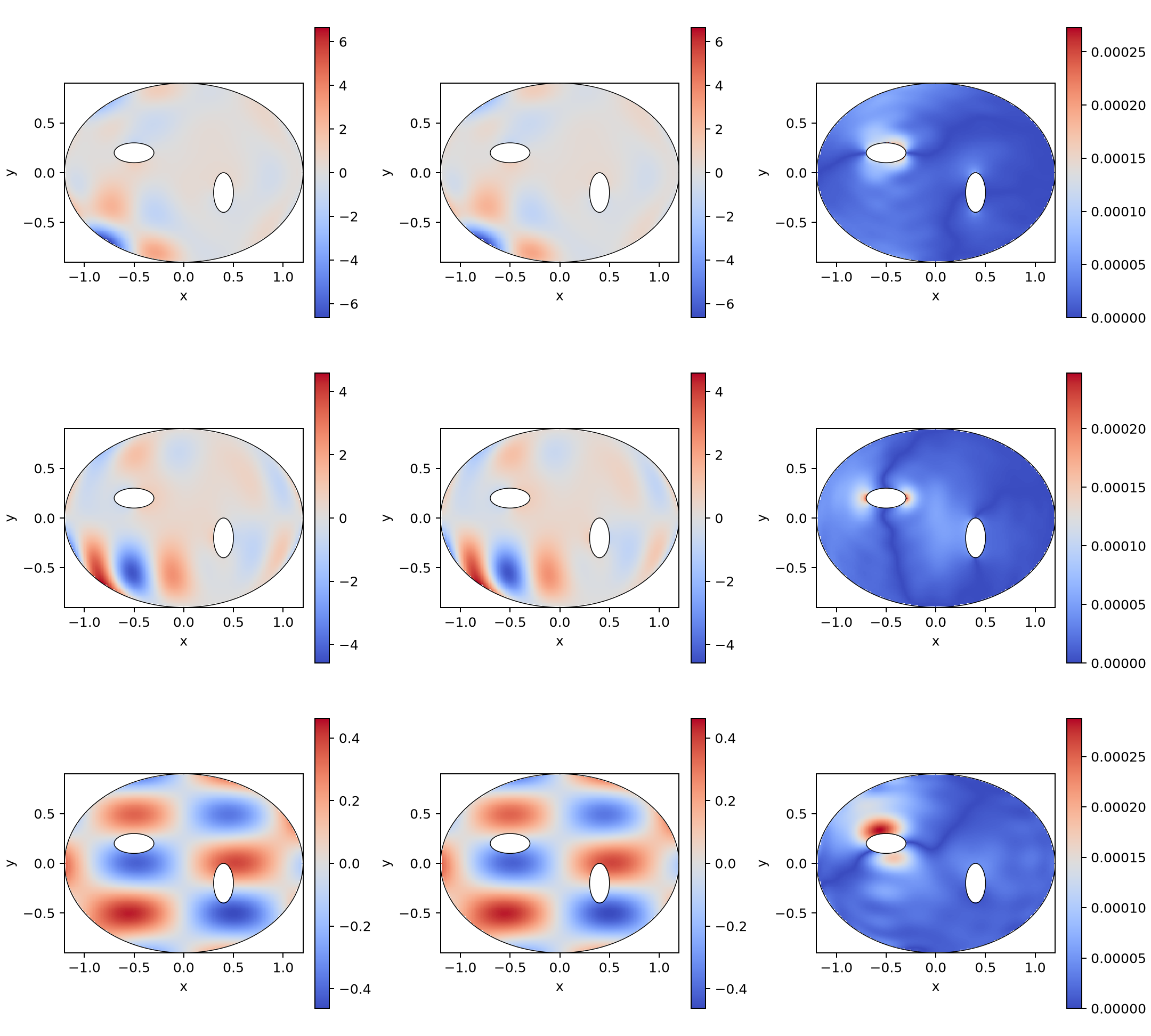}
	\caption{Fixed-lift AD3O-RaNN solution for Example~\ref{subsec:oseen-brinkman-two-hole}
		with $(m_{\mathrm{lift}},m_{\mathrm{exact}},m_p)=(500,500,500)$ and seed
		$2026$. The rows correspond to $u_1,u_2,p$. The columns show the
		exact solution, numerical solution and absolute error.}
	\label{fig:oseen_result}
\end{figure}

	The fixed lift uses the main adaptation settings and has
	$\mathrm{dof}_L=m_{\mathrm{lift}}$.
	Each harmonic fit uses $m_h=500$ features, $2000$ points per
	boundary component, base seed $1$, four adaptive steps, learning rate
	$0.03$, and ridge parameter $10^{-7}$.
	Interior points serve only to check $\Delta\widetilde\omega_\ell$.
	Both logarithmic banks start from
	$r_{\log}=((0.7,0.7),(0.7,0.7),(1.3,1.3))$.
	Each harmonic potential uses $167$ sources per hole and $166$
	outside the outer ellipse. Source angles are
	independent draws from $U([0,2\pi))$.
	With angles and centers fixed, the semiaxis scales lie in $(0,1)$ for
	the holes and $(1,\infty)$ for the outer ellipse. The lifting bank follows the same construction,
	distributing $m_{\mathrm{lift}}$ sources as evenly as possible
	among the two inner groups and the outer group, with remainders
	assigned in that order. Including constant modes gives
	$\mathrm{dof}_H=2(500+1)=1002$.

With a fixed lift, the RMS relative velocity error stays near
$5.2\times10^{-5}$ for the three largest widths
(Table~\ref{tab:rann_comparison}). At $m=1000$, the fixed-lift
system has $2002$ unknowns and gives an RMS relative velocity error of
$5.283\times10^{-5}$. Fitting the $1000$ lifting coefficients jointly
increases the number of unknowns to $3002$. The resulting RMS relative
errors are $3.973\times10^{-7}$ for velocity and
$2.844\times10^{-6}$ for pressure.

In this example the unrestricted ADSP-RaNN predecessors allow the
normal trace to vary. A small divergence residual alone gives no
bound on the velocity error. Figure~\ref{fig:oseen_result} shows the
fixed-lift velocity and pressure for $m=500$ and seed~2026.

\subsection{Stokes flow, periodic flow and magnetic flux}

On the disk the harmonic space is trivial. The stream-function error
in the $H^2$ norm decreases with the width. Both methods use the factor
$d^2$, which forces the normal derivative of the direct velocity
approximation to vanish at the boundary. The normal derivative of a
velocity obtained by differentiating the stream function may be nonzero.
The slopes in Appendix~\ref{app:disk} are for adaptive scales
and numerical quadrature.

On the torus, periodic predecessors miss the two constant velocity
modes. After adding these modes, both ways of localizing the trial
functions give comparable velocity errors at width $2000$.
The RMS divergence error is $2.330\times10^{-12}$ when the partition
weights are applied before differentiation and $3.729\times10^{-3}$
when they are applied afterwards. The product rule in
\eqref{eq:r1_local_stream_correction} accounts for this difference
(Appendix~\ref{app:periodic}).

In the cylindrical shell, curls of vector potentials with
vanishing tangential trace have zero flux across the cut.
At $m=1600$, adding the analytic harmonic mode reduces the RMS relative
error in $B$ to $3.099\times10^{-7}$ and the RMS absolute flux error to
$1.529\times10^{-9}$ (Appendix~\ref{app:shell}).

\section{Conclusions}

The domain and boundary conditions of the predecessor determine the
relative exact range $B$. Suppose that $B$ is closed and $H$ is
finite-dimensional. For nested finite-dimensional admissible direction
spaces, density of their union in $B\oplus H$ is equivalent to density of
$\bigcup_N(L_N\cap B)$ in $B$ and eventual surjectivity of the harmonic
projection. Even when $P_H L_N=H$, the graph map $Q_N$ identifies the
exact component forced by each harmonic coordinate.
Our cohomology-aware framework removes this coupling by constructing
the two components independently.

The missing harmonic component predicts relative $L^2$ error
lower bounds of approximately $0.8836$ on the annulus and $0.3106$
for the magnetic field in the cylindrical shell. Both match the
ADSP-RaNN results at large widths.
On the annulus ($m=4500$, $Q_1$ fixed), the RMS relative error
drops to \mbox{5.355e-3} with the analytic harmonic field and
\mbox{5.484e-3} with the computed one.

The best-approximation bound separates the lift error, the exact-component
approximation error and the harmonic-space gap. Under the stated stability
and dimension assumptions, residuals over the entire computed span bound
this gap, with a correction for nonzero relative traces.

Under the stated sampling assumptions, the harmonic-space gap for
continuous boundary projection with random exterior sources converges to zero
almost surely. Extending this analysis to adaptive computations requires
accounting for source selection, relating the sampled boundary norm to the
trace norm and establishing stability of the discrete PDE solve.


\paragraph{Code availability.}
The code and configuration files for all six numerical experiments
are available on
\href{https://github.com/XJTU-AI4SciComp-Lab/ad3o-rann-structure-preserving-paper-code}{GitHub}.
Version~1.0.2 is archived on Zenodo~\cite{WangWang2026AD3OCode}
at \url{https://doi.org/10.5281/zenodo.25594032}.

\paragraph{Disclosure on AI Use}
The authors used OpenAI ChatGPT to improve the exposition of the manuscript, check mathematical statements and references. The authors reviewed and verified all AI-assisted content and assume responsibility for all content of the paper.

\appendix

\section{Lifting, graph coordinates and auxiliary estimates}
\label{app:functional}

\subsection{Planar Neumann lifting}
\label{subsec:planar_neumann_lift}

For a bounded connected Lipschitz domain $\Omega\subset\mathbb R^2$,
consider the planar divergence complex
\[
H^1(\Omega)\xrightarrow{\nabla^\perp}H(\operatorname{div};\Omega)
\xrightarrow{\nabla\cdot}L^2(\Omega).
\]

For data $c\in L^2(\Omega)$ and $g\in H^{-1/2}(\partial\Omega)$, with the outward normal trace interpreted in $H^{-1/2}(\partial\Omega)$, define
\[
 \mcU_{c,g}^{\operatorname{div}}
 :=\{v\in H(\operatorname{div};\Omega):\nabla\cdot v=c,\ v\cdot n=g\}.
\]
Assume the compatibility condition
\[
 \langle g,1\rangle_{H^{-1/2}(\partial\Omega),H^{1/2}(\partial\Omega)}
 =\int_\Omega c\,\dd x.
\]
We use this duality pairing on the boundary and write $\gamma q$ for the $H^{1/2}$ trace of
$q\in H^1(\Omega)$.

The homogeneous direction space of $\mcU_{c,g}^{\operatorname{div}}$ is
\[
\mcZ_0^{\operatorname{div}}
:=
\left\{
z\in H(\operatorname{div};\Omega):
\nabla\cdot z=0,\quad z\cdot n=0
\right\}.
\]
For the homogeneous relative realization associated with the zero normal
trace, the predecessor space is \(H_0^1(\Omega)\). Accordingly, define
\[
\mcB_0^{\operatorname{div}}
:=
\nabla^\perp H_0^1(\Omega),
\]
and
\[
\mcH_0^{\operatorname{div}}
:=
\mcZ_0^{\operatorname{div}}
\cap
\left(
\mcB_0^{\operatorname{div}}
\right)^{\perp_{L^2(\Omega)^2}}.
\]

\begin{proposition}[Minimum lift for the planar divergence constraint]
\label{prop:planar_neumann_lift}
	Let \(\phi\in H^1(\Omega)/\mathbb R\) be the weak solution of the Neumann problem
	\begin{equation}
		\int_\Omega\nabla\phi\cdot\nabla q\,\dd x
		=
		-\int_\Omega cq\,\dd x
		+
		\langle g,\gamma q\rangle_{\partial\Omega}
		\qquad
		(q\in H^1(\Omega)).
\nonumber
\end{equation}
	Then the minimum-\(L^2\)-norm element of
	\(\mcU_{c,g}^{\operatorname{div}}\) is
	\begin{equation}
	u_{\mathrm{mL}}=\nabla\phi.
\nonumber
\end{equation}
	Moreover,
	\[
	(u_{\mathrm{mL}},z)_{L^2(\Omega)}=0
	\qquad
	(z\in\mcZ_0^{\operatorname{div}}).
	\]
\end{proposition}
\begin{proof}
By compatibility, the right-hand side of the weak equation vanishes on constants. Trace
continuity bounds this functional on $H^1(\Omega)/\RR$, and Poincar\'e's inequality gives
coercivity of the gradient form on the same quotient.
The Lax--Milgram theorem gives a unique solution modulo constants.
Testing with compactly supported functions gives $\Delta\phi=c\in L^2$,
so $\nabla\phi\in H(\operatorname{div};\Omega)$. Green's identity and the
weak equation give \(\nabla\phi\cdot n=g\) in $H^{-1/2}(\partial\Omega)$.
Thus \(\nabla\phi\in\mcU_{c,g}^{\operatorname{div}}\).

	For \(z\in\mcZ_0^{\operatorname{div}}\), Green's identity gives
	\[
	(\nabla\phi,z)_{L^2(\Omega)}
	=
	-(\phi,\nabla\cdot z)_{L^2(\Omega)}
	+
	\langle z\cdot n,\gamma\phi\rangle_{\partial\Omega}
	=
	0.
	\]
By Theorem~\ref{thm:min_lift}, this orthogonality characterizes the
unique minimum-norm lift.
\end{proof}

For $c=0$, $\Delta\phi=0$ and $\nabla\phi$ has zero divergence and curl while carrying the
specified normal trace. This is the continuous reference for the two-wire and two-hole lifts.

\subsection{Graph over the projected exact space}

\begin{theorem}[Graph normal form]
\label{thm:normal_form_architecture}
Under Assumption~\ref{ass:closed_range}, fix a compatible lift $u_L\in \mcU_{c,g}^k$. Let
\[
\mcM_N=u_L+L_N,
\qquad
L_N\subset W^k,
\qquad
\dim L_N<\infty.
\]
Then $\mcM_N$ is exactly admissible if and only if there exist finite-dimensional spaces
\[
\mcA_N^\sharp\subset V_0^{k-1},
\qquad
\mcH_N^\sharp\subset \mcH_0^k,
\]
and a linear map
\[
\Theta_N:D_{k-1}\mcA_N^\sharp\to \mcH_0^k
\]
such that
\begin{equation}
\mcM_N
=
u_L+
\left\{
D_{k-1}\psi+\Theta_N(D_{k-1}\psi)+h:
\psi\in \mcA_N^\sharp,\ h\in \mcH_N^\sharp
\right\}.
\label{eq:graph_normal_form_architecture}
\end{equation}
Moreover, when $\mcM_N$ is exactly admissible, one may choose
\[
\mcH_N^\sharp=L_N\cap \mcH_0^k.
\]
\end{theorem}

\begin{proof}
If $\mcM_N$ is admissible, then $L_N\subset\mcZ_0^k$ by
Proposition~\ref{thm:lifting}. Put
$\mcH_N^\sharp=L_N\cap\mcH_0^k$ and
$L_N^\sharp=L_N\cap(\mcH_N^\sharp)^\perp$.
The restriction
$P_B|_{L_N^\sharp}:L_N^\sharp\to P_B L_N$
is bijective. Its kernel is $L_N^\sharp\cap\mcH_N^\sharp=\{0\}$, and
removing the $\mcH_N^\sharp$ component leaves the exact projection
unchanged.
Its inverse defines
$\Theta_N=(I-P_B)(P_B|_{L_N^\sharp})^{-1}$.
Choose predecessors of a basis of $P_B L_N$ and let their span be
$\mcA_N^\sharp$. This gives the displayed representation.
Conversely, every homogeneous direction in that representation belongs
to $\mcB_0^k+\mcH_0^k=\mcZ_0^k$, so adding $u_L$ preserves
admissibility.
\end{proof}

The kernel in these coordinates is $L_N\cap\mcH_0^k$, whereas \eqref{eq:dual_graph_normal_form}
uses $L_N\cap\mcB_0^k$. The two graph maps therefore need not be inverses.

\subsection{Predecessors modulo the differential kernel}

\begin{definition}[Quotient graph norm]
\label{def:quotient_predecessor_space}
Define
\[
\widehat V_0^{k-1}
:=
V_0^{k-1}\big/\bigl(V_0^{k-1}\cap \Ker D_{k-1}\bigr).
\]
For an equivalence class \([\psi]\in \widehat V_0^{k-1}\), define the quotient graph norm by
\begin{equation}
\|[\psi]\|_{\widehat V_0^{k-1}}
:=
\inf_{\chi\in V_0^{k-1}\cap \Ker D_{k-1}}
\|\psi+\chi\|_{V^{k-1}}.
\nonumber
\end{equation}
\end{definition}

\begin{proposition}[Quotient-lift isomorphism]
\label{prop:quotient_lift_isomorphism}
Under Assumption~\ref{ass:closed_range}, the map
\[
\widehat D_{k-1}:\widehat V_0^{k-1}\to \mcB_0^k,
\qquad
\widehat D_{k-1}[\psi]:=D_{k-1}\psi,
\]
is a well-defined Banach-space isomorphism.
Consequently, there exists a constant \(C_{\mathrm{lift}}\ge 1\), depending only on the complex
and the degree \(k\), such that for every \(\psi\in V_0^{k-1}\),
\begin{equation}
\|D_{k-1}\psi\|_{W^k}
\le
\|[\psi]\|_{\widehat V_0^{k-1}}
\le
C_{\mathrm{lift}}\|D_{k-1}\psi\|_{W^k}.
\label{eq:quotient_lift_equivalence}
\end{equation}
\end{proposition}

\begin{proof}
The kernel $V_0^{k-1}\cap\Ker D_{k-1}$ is closed in the graph
norm, so the quotient is a Hilbert space. The induced map is
well defined and bijective by the definitions of the kernel and
$\mcB_0^k$. For each kernel element $\chi$,
\[
\|D_{k-1}\psi\|_{W^k}
=\|D_{k-1}(\psi+\chi)\|_{W^k}
\le\|\psi+\chi\|_{V^{k-1}}.
\]
Taking the infimum bounds the operator norm by one. By Assumption~\ref{ass:closed_range}, the range is
closed in the ambient Hilbert space and hence complete. The bounded inverse theorem gives the
reverse estimate and thus \eqref{eq:quotient_lift_equivalence}.
\end{proof}

\subsection{Trace correction for nonconforming harmonic fields}

\begin{proposition}[Extension by stable trace correction]
\label{prop:trace_perturbed_hodge}
Under the hypotheses of Theorem~\ref{thm:hodge_residual_distance},
fix $\mcV\subset V^k\cap\mcD(D_{k-1,0}^*)$. Suppose that there is a
constant $C_{k,T}\ge0$ such that each $v\in\mcV$ admits a correction
$e_v\in V^k\cap\mcD(D_{k-1,0}^*)$ satisfying
\begin{align}
 \mcT^ke_v&=\mcT^kv,\nonumber\\
 \|e_v\|_{W^k}+C_{k,-}\|D_{k-1,0}^*e_v\|_{W^{k-1}}
       +C_{k,+}\|D_ke_v\|_{W^{k+1}}
 &\le C_{k,T}\|\mcT^kv\|_{\Gamma^k}.
 \label{eq:stable_trace_correction}
\end{align}
Then every $v\in\mcV$ satisfies
\begin{equation}
 \dist_{W^k}(v,\mcH_0^k)
 \le C_{k,-}\|D_{k-1,0}^*v\|_{W^{k-1}}
     +C_{k,+}\|D_kv\|_{W^{k+1}}
     +C_{k,T}\|\mcT^kv\|_{\Gamma^k}.
\end{equation}
\end{proposition}
\begin{proof}
For $v\in\mcV$, choose $e_v$ as above and set $v_0=v-e_v$. Then $\mcT^kv_0=0$, so $v_0\in V_0^k$.
Since $v$ and $e_v$ belong to the adjoint domain, so does their difference $v_0$.
The triangle inequality and Theorem~\ref{thm:hodge_residual_distance} give
\begin{align*}
 \dist_{W^k}(v,\mcH_0^k)
 &\le\|e_v\|_{W^k}+\dist_{W^k}(v_0,\mcH_0^k)\\
 &\le\|e_v\|_{W^k}+C_{k,-}\|D_{k-1,0}^*(v-e_v)\|_{W^{k-1}}
                       +C_{k,+}\|D_k(v-e_v)\|_{W^{k+1}}\\
 &\le C_{k,-}\|D_{k-1,0}^*v\|_{W^{k-1}}
       +C_{k,+}\|D_kv\|_{W^{k+1}}
       +C_{k,T}\|\mcT^kv\|_{\Gamma^k},
\end{align*}
where the last step uses \eqref{eq:stable_trace_correction} with the same constant $C_{k,T}$.
\end{proof}
Only fields in $\mcV$ require a correction. The bound must be uniform,
but the correction may depend nonlinearly on $v$.
For instance, if $\mcT^k$ has a global right inverse $E_T^k$ bounded into
$V^k\cap\mcD(D_{k-1,0}^*)$ in the weighted sum of norms in
\eqref{eq:stable_trace_correction}, one can take $e_v=E_T^k\mcT^kv$.

For a finite-dimensional space $\widetilde{\mcH}_N\subset\mcV$ admitting
such corrections throughout its span, define
\begin{equation}
 (\rho_{H,N}^{\mathrm{tr}})^2:=3
 \sup_{0\ne\widetilde h\in\widetilde{\mcH}_N}
 \frac{C_{k,-}^2\|D_{k-1,0}^*\widetilde h\|_{W^{k-1}}^2
       +C_{k,+}^2\|D_k\widetilde h\|_{W^{k+1}}^2
       +C_{k,T}^2\|\mcT^k\widetilde h\|_{\Gamma^k}^2}
      {\|\widetilde h\|_{W^k}^2},
\end{equation}
with value zero for the zero space. The inequality
$(a+b+c)^2\le3(a^2+b^2+c^2)$ gives \eqref{eq:harmonic_forward_proximity}
with $\rho_{H,N}^{\mathrm{tr}}$. For equal finite dimensions,
the argument in the proof of Theorem~\ref{thm:harmonic_gap_certificate}
then gives $\delta_H\le\rho_{H,N}^{\mathrm{tr}}$.
We may therefore replace $\delta_H$ in \eqref{eq:perturbed_approximation}
by this bound without a smallness assumption. If $\rho_{H,N}^{\mathrm{tr}}<1$, the projection is an
isomorphism and its inverse has norm at most
$(1-(\rho_{H,N}^{\mathrm{tr}})^2)^{-1/2}$.
The bound need not be sharp. For exact traces,
\eqref{eq:harmonic_residual_certificate} avoids the factor $3$.

\section{Estimates for random approximation}

\subsection{Sources on a circle}

\begin{proposition}[Monte Carlo error on an annulus]
\label{prop:c1_annulus}
For $\Omega_R=\{x\in\mathbb R^2:R<|x|<1\}$, $0<a<R<1$,
let the angles $\theta_j$ be independent and uniformly distributed on $[0,2\pi)$, and set
\[
 \omega(x)=\frac{\log|x|}{\log R},\qquad
 v_N(x)=\frac1{N\log R}\sum_{j=1}^N
             \log|x-a(\cos\theta_j,\sin\theta_j)|.
\]
Then $v_N$ is harmonic in $\Omega_R$, and
\begin{equation}
 \mathbb E\|\nabla v_N-\nabla\omega\|_{L^2(\Omega_R)}^2
 =\frac{\pi}{N(\log R)^2}
   \log\left(\frac{1-a^2}{1-a^2/R^2}\right).
 \label{eq:c1_annulus_exact_mc}
\end{equation}
In particular, for $H=\operatorname{span}\{\nabla\omega\}$ and
$H_N^{\rm MC}=\operatorname{span}\{\nabla v_N\}$,
\begin{equation}
 \mathbb E\delta(H,H_N^{\rm MC})^2
 \le\frac1{2N|\log R|}
 \log\left(\frac{1-a^2}{1-a^2/R^2}\right).
 \label{eq:c1_annulus_gap}
\end{equation}
Here the sources lie on a fixed circle. This construction does not
require the open source regions in Theorem~\ref{thm:c1_random_mfs_density}.
The Monte Carlo average $v_N$ need not minimize either the continuous
or the discrete least-squares functional.
\end{proposition}
\begin{proof}
For $x=re^{i\varphi}$ with $r>R>a$, the uniformly convergent
Fourier expansion on $\overline\Omega_R$ is
\[
 \log|re^{i\varphi}-ae^{i\theta}|
 =\log r-\sum_{n=1}^\infty
   \frac{a^n}{nr^n}\cos(n(\varphi-\theta)).
\]
Averaging in $\theta$ gives $\mathbb Ev_N=\omega$.
Equation~\eqref{eq:r1_common_bias_variance} gives the expected squared gradient
error as $1/[N(\log R)^2]$ times the variance of the gradient
of one logarithmic source. Orthogonality of distinct angular Fourier
modes and direct integration of their radial and angular gradients
give
\[
 \mathbb E\|\nabla v_N-\nabla\omega\|^2
 =\frac{\pi}{N(\log R)^2}
   \sum_{n=1}^\infty\frac{a^{2n}}n(R^{-2n}-1).
\]
The series equals
$\log((1-a^2)/(1-a^2/R^2))$, proving
\eqref{eq:c1_annulus_exact_mc}. Since
$\|\nabla\omega\|_{L^2(\Omega_R)}^2=2\pi/|\log R|$ and
$\dist(\nabla\omega,H_N^{\rm MC})
\le\|\nabla\omega-\nabla v_N\|$, the one-dimensional gap
bound \eqref{eq:c1_annulus_gap} follows.
\end{proof}

\subsection{Clamped stream functions and multiplication}
\label{app:stokes_details}

\begin{proof}[Proof of Proposition~\ref{prop:J_into_Vsigma}]
		For $\psi\in H_0^2(\Omega)$, $\diver(J\psi)=0$.
	Since $\psi=0$ and $\partial_n\psi=0$ on $\partial\Omega$, one also has
	\[
	J\psi\cdot n=\partial_\tau\psi=0,
	\qquad
	J\psi\cdot\tau=-\partial_n\psi=0.
	\]
	Hence $J\psi\in V_\sigma$. Direct differentiation gives
	\eqref{eq:isometry_grad_hess}.

    Conversely, let $u=(u_1,u_2)\in V_\sigma$. Since $\partial_x u_1+\partial_y u_2=0$, the rotated field $(-u_2,u_1)$ is curl-free.
    On the simply connected domain $\Omega$, the weak Poincar\'e
    lemma gives a potential $\psi\in H^1(\Omega)$ such that
	\[
	\grad\psi=(-u_2,u_1),
	\]
	and therefore $u=J\psi$. Since $u\in H_0^1(\Omega)^2$, one has
	$\grad\psi\in H^1(\Omega)^2$, hence $\psi\in H^2(\Omega)$. Moreover,
	$u=0$ on $\partial\Omega$ implies
	\[
	\partial_\tau\psi=\partial_n\psi=0
	\quad\text{on }\partial\Omega.
	\]
Since $\partial\Omega$ is connected, the vanishing tangential
derivative makes the trace of $\psi$ constant on the entire boundary.
Subtracting this constant gives $\psi\in H_0^2(\Omega)$.

	If $J\psi=0$, then $\grad\psi=0$, and the zero boundary trace gives
	$\psi=0$. Hence $J$ is injective.

	Finally, Poincar\'e inequalities on $H_0^1(\Omega)^2$ and $H_0^2(\Omega)$,
	together with \eqref{eq:isometry_grad_hess}, yield
	\[
	\norm{J\psi}_{H^1(\Omega)}
	\simeq
	\norm{\psi}_{H^2(\Omega)}.
	\]
\end{proof}

\begin{lemma}[Boundary-factor multiplication estimate]
\label{lem:boundary_factor_mult_est}
There exists $C>0$, depending only on $\Omega$ and $d_\Gamma$, such that
\begin{equation}
\norm{d_\Gamma^2 g}_{H^2(\Omega)}
\le C\norm{g}_{C^2(\cl\Omega)}
\qquad\text{for every }g\in C^2(\cl\Omega).
\nonumber
\end{equation}
\end{lemma}

\begin{proof}
Apply the Leibniz rule to every derivative of order at most two and use the
boundedness of the derivatives of $d_\Gamma^2$ on $\cl\Omega$.
\end{proof}

\subsection{Fourier representation and truncated sampling}
\label{app:barron}

Following the Fourier approach of Barron \cite{Barron1993Universal},
we use the spectral $B^4$ class and the representation and truncation
estimates of Hu and Wu. All theorem, lemma and equation
numbers cited from \cite{HuWuInterfaceRaNN} refer to arXiv:2609.26534v1.

\begin{definition}[Spectral Barron space]
\label{def:spectral_barron_space}
Use the spectral Barron space $B^4(\Omega)$ of \cite[Eq.~(1)]{HuWuInterfaceRaNN}, with
\[
 \|g\|_{B^4(\Omega)}
 :=\inf_{G\in L^1(\RR^2),\,G|_\Omega=g}
 \int_{\RR^2}(1+\|\xi\|_1)^4|\widehat G(\xi)|\,\dd\xi,
 \qquad
 \widehat G(\xi)=\int_{\RR^2}G(x)e^{-i\xi\cdot x}\,\dd x.
\]
A function $g\in L^2(\Omega)$ belongs to $B^4(\Omega)$ precisely when
this norm is finite.
\end{definition}

For any extension $G$ with finite weighted integral, Fourier
inversion gives continuous representatives of the derivatives,
\[
 \partial^\alpha G(x)=(2\pi)^{-2}\int_{\RR^2}
 (i\xi)^\alpha\widehat G(\xi)e^{i\xi\cdot x}\,\dd\xi,
 \qquad |\alpha|\le2.
\]
The fourth weighted Fourier moment justifies differentiation under the
integral by dominated convergence and bounds the derivatives uniformly.
Extensions that agree almost everywhere in $\Omega$ have the same
continuous representatives and derivatives on $\cl\Omega$.
Taking the infimum over the extensions yields
\begin{equation}
 \|g\|_{C^2(\cl\Omega)}\le C_\Omega\|g\|_{B^4(\Omega)},
 \qquad
 \|d_\Gamma^2g\|_{H^2(\Omega)}
 \le C_{\Omega,d_\Gamma}\|g\|_{B^4(\Omega)},
\end{equation}
where the second estimate uses Lemma~\ref{lem:boundary_factor_mult_est}.

\paragraph{Fourier representation and truncation.}
We use the $\tanh$ representation and the truncation estimate for
derivatives in Hu and Wu \cite[Theorem~4.3 and Lemma~4.4]{HuWuInterfaceRaNN}.
Fix $\Omega\subset[-R,R]^2$ and the smooth cutoff and Fourier construction
used there. For $g\ne0$, set $A:=\|g\|_{B^4(\Omega)}$ and $\bar g:=g/A$.
Choose an extension $G\in L^1(\RR^2)$ of $\bar g$ whose weighted Fourier
integral in Definition~\ref{def:spectral_barron_space} is at most $2$.
Apply the construction to $\chi G$, where $\chi\in C_c^\infty(\RR^2)$
is fixed and equals one on a neighborhood of
$\cl\Omega$. Let $\alpha_{\bar g}$ be the real part of the resulting measurable coefficient density.
Since both the target and the features are real, this choice preserves the representation and
does not increase the absolute moments. With the sign convention of Hu and Wu,
\[
 \bar g(x)=\int_{\RR^2\times\RR}
 \alpha_{\bar g}(\omega,-b)\tanh(\omega^\trans x+b)\,\dd\omega\,\dd b.
\]
The same integral identity holds after differentiation through order two. For $q\ge1$, put $K_q=[-q,q]^3$ and
\[
 \bar g_q(x):=\int_{K_q}
 \alpha_{\bar g}(\omega,-b)\tanh(\omega^\trans x+b)\,\dd\omega\,\dd b.
\]
The deterministic truncation estimate of the cited lemma is
\begin{equation}
 \|\partial^\beta(\bar g-\bar g_q)\|_{L^\infty(\Omega)}
 \le C_\Omega q^{-(3-|\beta|)},\qquad |\beta|\le2.
 \label{eq:barron_truncation_input}
\end{equation}
Since the weight $(1+\|\xi\|_1)^4$ is submultiplicative, the Fourier convolution estimate gives
\[
 \int_{\RR^2}(1+\|\xi\|_1)^4|\widehat{\chi G}(\xi)|\,\dd\xi \le C_\chi .
\]
Fourier inversion bounds $\|\chi G\|_\infty$, and the fixed support of $\chi$ then bounds
$\|\chi G\|_{L^1}$ uniformly. With $t=\|\omega\|+|b|$, the
coefficient estimate in \cite[Eq.~(13)]{HuWuInterfaceRaNN} therefore
bounds the integral of $t^3|\alpha_{\bar g}(\omega,-b)|$ uniformly in
$\bar g$. Outside $K_q$ we have $t\ge q$ and hence
$t^{|\beta|}\le q^{-(3-|\beta|)}t^3$. Since the derivatives of
$\tanh$ through order two are bounded, integrating this inequality
against the absolute coefficient density gives
\eqref{eq:barron_truncation_input} with a constant independent of
$\bar g$ and $q$.

\begin{proof}[Proof of Theorem~\ref{thm:stokes_barron_predecessor}]

For $\xi=(\omega,b)$ with law $\pi_q$, define the $H_0^2(\Omega)$-valued random variable and its sample mean by
\[
 Y(\xi):=A\frac{\alpha_{\bar g}(\omega,-b)}{\pi_q(\omega,b)}\Phi_{\omega,b},
 \qquad
 \widetilde\psi_{M,q}:=\frac1M\sum_{j=1}^M Y(\xi_j)\in\mcX_{M,q}.
\]
Choose measurable representatives and put $Y=0$ on any exceptional
null set, so the sample mean belongs to $\mcX_{M,q}$ for every realization.
The feature map is continuous into the separable Hilbert space
$H_0^2(\Omega)$, which gives strong measurability of $Y$.
In two dimensions there are six multi-indices with $|\beta|\le2$, and
\[
 1+|\omega|^4
 \le2\sum_{|\beta|\le2}|\omega^\beta|^2
 \le2\sum_{|\beta|\le2}|\omega^\beta|^2(1+|\omega|^2).
\]

Using \eqref{eq:stokes_feature_growth_bound}, the moment \eqref{eq:barron_sampling_variance}
bounds $\mathbb E\|Y\|_{H^2}^2$ by $C_{\Omega,d_\Gamma}A^2I_q$. Importance sampling gives
$\psi_q:=\mathbb EY=A d_\Gamma^2\bar g_q$. The multiplication estimate and
\eqref{eq:barron_truncation_input} give $\|\psi-\psi_q\|_{H^2}^2\le C_{\Omega,d_\Gamma}A^2
q^{-2}$. Applying \eqref{eq:r1_common_bias_variance} to this comparison function proves the
bound for the infimum.
By continuity in the coefficients, rational coefficient vectors give the same infimum, which is
therefore measurable. For $g=0$, take the zero field.

\end{proof}

\section{Localization and interface conformity}
\label{app:localization_theory}

We consider differential complexes on a domain $\Omega$ for which
scalar multiplication, $\nabla\chi$ and the commutators below are
defined.

Partition-of-unity enrichment and local randomized solvers use subdomains for approximation and
conditioning \cite{BabuskaMelenk1997PU,Dong2020LocalELM,Shang2025Overlapping,Sun2024LocalPDE}.
Commuting local decompositions for differential forms are developed in
\cite{FalkWinther2026Bubble}. Here we test admissibility when scalar weights multiply
independently chosen trial functions. Fix a compatible lift $u_L$.

\subsection{Localization at the predecessor level}

\begin{assumption}[Degree-dependent multiplier structure]
\label{ass:multiplicative}
For each degree $j\in\{0,\dots,m-1\}$, fix a normed class of admissible scalar multipliers $\mathfrak M_j\subset W^{1,\infty}(\Omega)$ and an ambient Hilbert space $\mathcal E^{j+1}$ continuously containing $W^{j+1}$. For every $\chi\in\mathfrak M_j$, the following hold:
\begin{enumerate}[label={\rm(M\arabic*)}]
  \item Multiplication by $\chi$ maps $V^j$ boundedly into itself.
  \item Multiplication by $\chi$ maps $V_0^j$ into itself.
  \item Multiplication by $\chi$ is bounded on $\mathcal E^{j+1}$, and the bounded bilinear commutator $\mcK_j(\grad\chi,v)\in\mathcal E^{j+1}$ satisfies
  \begin{equation}
  D_j(\chi v)=\chi D_jv+\mcK_j(\grad\chi,v)
  \label{eq:Leibniz_general}
  \end{equation}
  for all $v\in V^j$, with boundedness measured using the multiplier-class norm and the $V^j$ norm.
\end{enumerate}
\end{assumption}
Usually $\mathcal E^{j+1}=W^{j+1}$. When $W^{j+1}$ carries a mean-zero condition, we interpret
the product rule in the ambient Sobolev space. The two terms on the right may have nonzero means
individually, although their sum belongs to $W^{j+1}$. For the bounded Stokes realization, the
divergence product rule holds in $\mathcal E^2=L^2(\Omega)$, with $W^2=L_0^2(\Omega)$.

For the first-order de Rham spaces $H^1$, $H(\operatorname{curl})$
and $H(\operatorname{div})$, multipliers in $W^{1,\infty}(\Omega)$
suffice provided they preserve the relative boundary conditions.
For the Stokes space $H_0^2(\Omega)$, we may take
$W^{2,\infty}(\Omega)$ since the product rule involves second
derivatives of the multiplier. The smooth weights in the experiments
satisfy this stronger condition. We use $\mathfrak M_{k-1}$ for
predecessors, $\mathfrak M_k$ for fields and their intersection when
both constructions use the same partition.

\begin{theorem}[Localization before differentiation]
\label{thm:pot_localization}
Under Assumption~\ref{ass:multiplicative}, let $\{\chi_\kappa\}_{\kappa=1}^K\,\subset\mathfrak M_{k-1}$ be a partition of unity, let $\psi_{\kappa,N}\in V_0^{k-1}$, and set
\[
\psi_N^{\mathrm{pot}}:=\sum_{\kappa=1}^K\chi_\kappa\psi_{\kappa,N},
\qquad
u_N^{\mathrm{pot}}:=u_L+D_{k-1}\psi_N^{\mathrm{pot}}+h,
\quad h\in \mcH_0^k.
\]
Then $u_N^{\mathrm{pot}}\in \mcU_{c,g}^k$.
\end{theorem}

\begin{proof}
By (M2) the weighted predecessor sum belongs to $V_0^{k-1}$. Its differential is a homogeneous
cycle by the subcomplex property, as is $h$. Now apply Proposition~\ref{thm:lifting}.
\end{proof}

\begin{theorem}[Commutator for localized fields]
\label{thm:field_defect}
	Under Assumption~\ref{ass:multiplicative}, let
	\(\{\chi_\kappa\}_{\kappa=1}^K\,\subset\mathfrak M_k\)
	be a partition of unity and let
	\(\psi_{\kappa,N}\in V_0^{k-1}\). For
	\[
u_N^{\mathrm{fld}}
	:=
u_L+\sum_{\kappa=1}^K
	\chi_\kappa D_{k-1}\psi_{\kappa,N}+h,
	\qquad h\in\mcH_0^k,
	\]
	one has
	\[
	D_k u_N^{\mathrm{fld}}-c
	=
	\sum_{\kappa=1}^K
	\mcK_k(\nabla\chi_\kappa,D_{k-1}\psi_{\kappa,N}).
	\]
\end{theorem}

\begin{proof}
Apply \eqref{eq:Leibniz_general} to each term and use $D_kD_{k-1}=0$, $D_ku_L=c$, and $D_kh=0$.
\end{proof}

\begin{proposition}[Localization of harmonic fields]
Under Assumption~\ref{ass:multiplicative}, let
$\{\chi_\kappa\}_{\kappa=1}^K\subset\mathfrak M_k$ be a partition of unity and
$h_\kappa\in\mcH_0^k$, and set
\[
h^{\mathrm{loc}}:=\sum_{\kappa=1}^K\chi_\kappa h_\kappa.
\]
Then $h^{\mathrm{loc}}\in V_0^k$ and
\[
D_kh^{\mathrm{loc}}=\sum_{\kappa=1}^K
\mcK_k(\grad\chi_\kappa,h_\kappa).
\]
A nonzero right-hand side excludes membership in $\mcH_0^k$.
If the right-hand side vanishes, $h^{\mathrm{loc}}$ is a cycle.
This cycle is harmonic precisely when it is orthogonal to $\mcB_0^k$
in $W^k$.
\end{proposition}
\begin{proof}
Multiplier invariance gives $h^{\mathrm{loc}}\in V_0^k$. The stated identity
follows from \eqref{eq:Leibniz_general} and $D_kh_\kappa=0$.
The last assertion follows from
$\mcH_0^k=\mcZ_0^k\cap(\mcB_0^k)^{\perp_{W^k}}$.
\end{proof}

We now ask which weights preserve the cycle condition for every
exact field.

\begin{assumption}[Exact-space detecting property]
\label{ass:exact_detecting}
If $\chi\,\in\mathfrak M_k$ satisfies
\[
\mcK_k(\grad\chi,b)=0
\qquad\text{for all } b\in \mcB_0^k,
\]
then $\chi$ is almost everywhere constant on each connected component of $\Omega$.
\end{assumption}

The detecting property requires a sufficiently rich exact space. For divergence the commutator
is $\nabla\chi\cdot b$, and for three-dimensional curl it is $\nabla\chi\times b$. When
$\mcB_0^k=\{0\}$ the vanishing commutator gives no restriction on the weight.
For the planar divergence complex, take concentric balls with the
larger ball compactly contained in $\Omega$. Choose a smooth cutoff
$\eta$ supported in the larger ball and equal to one on the smaller.
The relative exact fields $\nabla^\perp(\eta y)$ and
$\nabla^\perp(-\eta x)$ equal $e_1$ and $e_2$ on the smaller ball.
Testing with these two fields gives $\nabla\chi=0$ there. This proves
Assumption~\ref{ass:exact_detecting} by a covering argument. The same
local argument applies on the flat torus.

\begin{theorem}[Rigidity of field localization]
\label{thm:field_rigidity}
Suppose that Assumptions~\ref{ass:multiplicative} and~\ref{ass:exact_detecting}
hold. For $\chi\,\in\mathfrak M_k$, the following are equivalent.
\begin{enumerate}[label={\rm(\alph*)}]
  \item $\chi\,\mcB_0^k\subset \mcZ_0^k$;
  \item $u_L+\chi b+h\in \mcU_{c,g}^k$ for all $b\in \mcB_0^k$ and $h\in \mcH_0^k$;
  \item $\mcK_k(\grad\chi,b)=0$ for all $b\in \mcB_0^k$;
  \item $\chi$ is almost everywhere constant on each connected component of $\Omega$.
\end{enumerate}
\end{theorem}

\begin{proof}
For $b\in \mcB_0^k\subset V_0^k$, condition (M2) of
Assumption~\ref{ass:multiplicative} gives $\chi b\in V_0^k$.
By \eqref{eq:Leibniz_general},
\[
D_k(\chi b)=\mcK_k(\grad\chi,b)
\]
because $D_kb=0$. This proves the equivalence of (a) and (c).
Assumption~\ref{ass:exact_detecting} gives (c)$\Rightarrow$(d),
and the converse follows from $\grad\chi=0$.

Finally, if (a) holds, then for every
\(b\in\mcB_0^k\) and \(h\in\mcH_0^k\), $\chi b+h\in\mcZ_0^k$.
Proposition~\ref{thm:lifting} then gives $u_L+\chi b+h\in\mcU_{c,g}^k$,
which proves (b). Conversely, set \(h=0\) in (b) and use the same
proposition to obtain \(\chi b\in\mcZ_0^k\) for every \(b\in\mcB_0^k\).
This proves (a).
\end{proof}

\begin{corollary}[Rigidity of partitions of unity]
Under Assumptions~\ref{ass:multiplicative} and~\ref{ass:exact_detecting}, let
$\{\chi_\kappa\}_{\kappa=1}^K\subset\mathfrak M_k$ be a partition of unity. If
$\sum_\kappa\chi_\kappa b_\kappa\in\mcZ_0^k$ for every tuple
$(b_1,\ldots,b_K)\in(\mcB_0^k)^K$, then each weight is constant almost everywhere on each connected
component. On a connected domain this rules out a partition subordinate to proper open
subsets.
\end{corollary}

\begin{proof}
Choosing $b_\kappa=b\in\mcB_0^k$ and all other $b_\nu=0$ gives
$\chi_\kappa\mcB_0^k\subset\mcZ_0^k$ for each $\kappa$. By
Theorem~\ref{thm:field_rigidity}, every weight is constant on each connected
component. On connected $\Omega$, a nonzero constant cannot have support
subordinate to a proper open subset; hence the partition-of-unity identity
would be violated.
\end{proof}

\subsection{Nonoverlapping localization and gluing}
\label{sec:nonoverlapping_localization}

On nonoverlapping subdomains we work with piecewise defined fields.
The issue is then whether their traces match across the interfaces. Let
\[
{\overline{\Omega}=\bigcup_{i=1}^M\overline{\Omega_i}},\qquad
\Omega_i^\circ\cap\Omega_j^\circ=\varnothing\ (i\ne j),\qquad
\Sigma=\bigcup_{i\ne j}\partial\Omega_i\cap\partial\Omega_j.
\]
Throughout this subsection we assume that subdomain restrictions are jointly injective on
$W^{k+1}$. Thus if $w\in W^{k+1}$ and $w|_{\Omega_i}=0$ for every $i$, then $w=0$ in $W^{k+1}$.
For $L^2$ fields this holds whenever the subdomains cover $\Omega$ up to a null set.
Assume each $\Omega_i$ carries an induced local complex with operators
$D_j^{(i)}$ and graph spaces $V^j(\Omega_i)$. Distinguish the traces on
physical boundary pieces from those on artificial interfaces:
\[
\mcT_{i,\mathrm{phys}}^j:V^j(\Omega_i)\to\Gamma_{i,\mathrm{phys}}^j,
\qquad
\mcT_{i,\Sigma}^j:V^j(\Omega_i)\to\Gamma_{i,\Sigma}^j.
\]
If a subdomain has no physical boundary portion, the corresponding physical trace space and
trace map are zero. Set
\[
V_{0,i}^j:=\ker\mcT_{i,\mathrm{phys}}^j,
\qquad D_j^{(i)}V_{0,i}^j\subset V_{0,i}^{j+1},
\]
where the local relative-subcomplex property is assumed, with \emph{no}
homogeneous condition on artificial interfaces. Define
\[
\mcZ_0^k(\Omega_i):=\ker(D_k^{(i)}|_{V_{0,i}^k}),\quad
\mcB_0^k(\Omega_i):=D_{k-1}^{(i)}V_{0,i}^{k-1},\quad
\mcH_0^k(\Omega_i):=\mcZ_0^k(\Omega_i)
\cap\bigl(\mcB_0^k(\Omega_i)\bigr)^{\perp_{W^k(\Omega_i)}}.
\]
For local source and physical trace data, let
\[
\mcU_{c_i,g_i}^k(\Omega_i)
:=\{v\in V^k(\Omega_i):D_k^{(i)}v=c_i,
\ \mcT_{i,\mathrm{phys}}^kv=g_i\}.
\]
We assume the following \emph{trace-gluing property}. If the interface
traces match with the appropriate orientations, the assembled field
belongs to $V^k$. In the first-order de Rham complex one matches scalar traces
in $H^1$, tangential traces in $H(\mathrm{curl})$ and normal traces in
$H(\mathrm{div})$. Higher-order spaces may require further traces.
We also assume that the physical traces on the subdomains are the
restrictions of the global trace and determine it in $\Gamma^k$.
Compatibility of the global and local differentials is a separate
hypothesis below.

Assume that \(\mcU_{c_i,g_i}^k(\Omega_i)\neq\varnothing\) for each \(i\), and fix local compatible lifts
\[
u_{L,i}\in \mcU_{c_i,g_i}^k(\Omega_i).
\]
Let
\[
\psi_{i,N}\in V_{0,i}^{k-1},
\qquad
h_i\in \mcH_0^k(\Omega_i),
\]
and define the broken predecessor field by
\begin{equation}
u_N^{\mathrm{br}}|_{\Omega_i}
:=
u_{L,i}+D_{k-1}^{(i)}\psi_{i,N}+h_i,
\qquad i=1,\dots,M.
\label{eq:broken_predecessor_field}
\end{equation}

\begin{theorem}[Local admissibility]
\label{thm:broken_local_exact}
For each subdomain \(\Omega_i\), the broken field \eqref{eq:broken_predecessor_field} satisfies
\[
\mcT_{i,\mathrm{phys}}^k\bigl(u_N^{\mathrm{br}}|_{\Omega_i}\bigr)=g_i,
\qquad
D_k^{(i)}\bigl(u_N^{\mathrm{br}}|_{\Omega_i}\bigr)=c_i.
\]
The commutator in Theorem~\ref{thm:field_defect} does not arise
inside the subdomains. The traces on the artificial interfaces still
have to be matched.
\end{theorem}

\begin{proof}
By the local relative-subcomplex property,
$D_{k-1}^{(i)}\psi_{i,N}\in V_{0,i}^k$ and
$D_k^{(i)}D_{k-1}^{(i)}\psi_{i,N}=0$.
Also $h_i\in\mcH_0^k(\Omega_i)\subset\mcZ_0^k(\Omega_i)$, so both
correction terms have zero physical trace and zero outgoing differential.
The prescribed data are thus inherited from $u_{L,i}$.
\end{proof}

\begin{theorem}[Global admissibility under interface conformity]
\label{thm:global_interface_admissibility}
    Suppose that there exist global data \(c\in W^{k+1}\) and \(g\in\Gamma^k\) such that
    \[
    c|_{\Omega_i}=c_i
    \qquad\text{for each }i,
    \]
    and the local trace data \(g_i\) are induced by \(g\) on the corresponding portions of the global boundary.
	If \(u_N^{\mathrm{br}}\) has matching artificial traces $\mcT_{i,\Sigma}^k$ in the preceding sense and
	\[
	(D_k u_N^{\mathrm{br}})|_{\Omega_i}
	=
	D_k^{(i)}(u_N^{\mathrm{br}}|_{\Omega_i})
	\]
	for each \(i\), then
	\[
u_N^{\mathrm{br}}\in \mcU_{c,g}^k.
	\]
\end{theorem}

\begin{proof}
By the trace-gluing property, the assembled field $u_N^{\mathrm{br}}$ belongs to $V^k$.
Its physical trace is
$g$ by Theorem~\ref{thm:broken_local_exact} and compatibility of the $g_i$.
On each subdomain, differential compatibility gives
$(D_ku_N^{\mathrm{br}})|_{\Omega_i}
=D_k^{(i)}(u_N^{\mathrm{br}}|_{\Omega_i})=c_i=c|_{\Omega_i}$.
Joint injectivity applied to $D_ku_N^{\mathrm{br}}-c\in W^{k+1}$ gives $D_ku_N^{\mathrm{br}}=c$, hence
$u_N^{\mathrm{br}}\in\mcU_{c,g}^k$.
\end{proof}

\begin{corollary}[Global harmonicity under interface conformity]
	Let
	\[
	h_i\in \mcH_0^k(\Omega_i),
	\qquad i=1,\dots,M,
	\]
	and define
	\[
	h^{\mathrm{br}}|_{\Omega_i}:=h_i.
	\]
	Assume that \(h^{\mathrm{br}}\) is interface-conforming and that
	\[
	(D_k h^{\mathrm{br}})|_{\Omega_i}
	=
	D_k^{(i)}h_i
	\qquad\text{for each }i.
	\]
	Then
	\[
	h^{\mathrm{br}}\in \mcZ_0^k.
	\]
	If, in addition,
	\[
	(h^{\mathrm{br}},b)_{W^k}=0
	\qquad
	\text{for all }b\in\mcB_0^k,
	\]
	then
	\[
	h^{\mathrm{br}}\in\mcH_0^k.
	\]
\end{corollary}

\begin{proof}
Interface conformity and zero physical traces yield
$h^{\mathrm{br}}\in V_0^k$.
By differential compatibility and $D_k^{(i)}h_i=0$, the restriction of $D_k h^{\mathrm{br}}$ to
each subdomain vanishes. Joint injectivity of the restriction maps then gives $D_k
h^{\mathrm{br}}=0$, so $h^{\mathrm{br}}\in\mcZ_0^k$. Orthogonality to $\mcB_0^k$ then gives
$h^{\mathrm{br}}\in\mcH_0^k$ by definition.
\end{proof}

Under the interface and differential compatibility
conditions of the corollary, the assembled fields are global cycles.
They are harmonic if they are also orthogonal to $\mcB_0^k$.
In that case they span $\mcH_0^k$ if their rank equals its finite
dimension. For a nested conforming family with finite-dimensional $\mcH_0^k$,
Theorem~\ref{thm:topology_sensitive_density} also requires the union
of the intersections with the relative exact range to be dense in
that range.

\section{Supplementary numerical settings and results}
\label{app:numerics}

\subsection{Two-wire geometry, circulation data and auxiliary fits}
\label{app:two_wire_details}

\begin{example}[Two-wire magnetostatic problem]
\label{subsec:two-wire-magnetostatic}

We consider the two-dimensional two-wire magnetostatic problem on
\begin{equation}
\Omega
=
B_1(0)\setminus
\left(
\overline{B_r(c_1)}
\cup
\overline{B_r(c_2)}
\right),
\qquad
r=0.15,\quad
c_1=(-0.4,0),\quad
c_2=(0.4,0).
\nonumber
\end{equation}
The problem is
\[
\left\{
\begin{aligned}
	\nabla\cdot H &=0
	&&\text{in }\Omega,\\
	\operatorname{curl}H &=0
	&&\text{in }\Omega,\\
	H\cdot n &= g_n
	&&\text{on }\partial\Omega,\\
	\oint_{\gamma_i}H\cdot\tau\,\mathrm{d}s &= I_i,
	&& i=1,2,
\end{aligned}
\right.
\]
where $\gamma_i$ winds once counterclockwise around the $i$th hole and
has winding number zero about the other hole. We denote its oriented
unit tangent by $\tau$.

For $c_i=(x_i,y_i)$, define the globally single-valued fields
\[
 a_i(x,y):=\frac{1}{(x-x_i)^2+(y-y_i)^2}
 \begin{pmatrix}-(y-y_i)\\ x-x_i\end{pmatrix},\qquad i=1,2.
\]
They satisfy $\nabla\cdot a_i=\operatorname{curl}a_i=0$ in $\Omega$ and
$\oint_{\gamma_j}a_i\cdot\tau\,\dd s=2\pi\delta_{ij}$.
As a one-form, $a_i$ is closed but not exact, since it has a
nonzero period. It does have a single-valued stream function,
$-\log|x-c_i|$, since $a_i=-\nabla^\perp\log|x-c_i|$.
This potential is not constant on the outer circle, so the normal
trace of $a_i$ there does not vanish identically. The compatible lift accounts for the prescribed trace.
The exact magnetic field is
\begin{equation}
 H^*=\nabla\Phi+0.5a_1-0.3a_2,
 \nonumber
\end{equation}
where
\begin{equation}
	\Phi(x,y)
	=x+0.3(x^2-y^2)+0.2(x^3-3xy^2).
\nonumber
\end{equation}

The normal datum is $g_n=H^*\cdot n$. Since $\Phi$ is single-valued,
the counterclockwise circulations are $I_1=\pi$ and $I_2=-0.6\pi$.
The induced boundary orientation is clockwise on each hole and would
reverse the signs.
For numerical integration, we take
$\gamma_i(\theta)=c_i+r(\cos\theta,\sin\theta)$ and denote by
$\mathcal C_{i,N}(v)$ the periodic trapezoidal approximation of the
circulation of $v$ at $\theta_j=2\pi j/N$, $j=0,\ldots,N-1$.
Both the main fit and the circulation errors in
Table~\ref{tab:rann_2wire_comparison} use $N=1100$.

\end{example}

We use the divergence-free complex
\begin{equation}
	H_0^1(\Omega)
	\xrightarrow{\nabla^\perp}
	H_0(\operatorname{div};\Omega)
	\xrightarrow{\nabla\cdot}
	L^2(\Omega).
\end{equation}
The two holes give a two-dimensional harmonic space.
We first construct the unnormalized fields
$\widehat h_\ell=\nabla^\perp\widehat\omega_\ell$ by fitting
$\widehat\omega_\ell$ with exterior logarithmic potentials and a constant.
All sources lie outside $\Omega$, so the divergence
and curl vanish in the interior in exact arithmetic.
The normal traces depend on the boundary fit.
For the convention used here, the circulation of
$\nabla^\perp\log|x-s|$ along $\gamma_i$ is $-2\pi$ times the
winding number of $\gamma_i$ about $s$. Thus the circulation of a
rotated logarithmic expansion is $-2\pi$ times the sum of its
coefficients for sources in hole $i$.

\begin{figure}[H]
	\centering
	\includegraphics[width=0.82\textwidth]{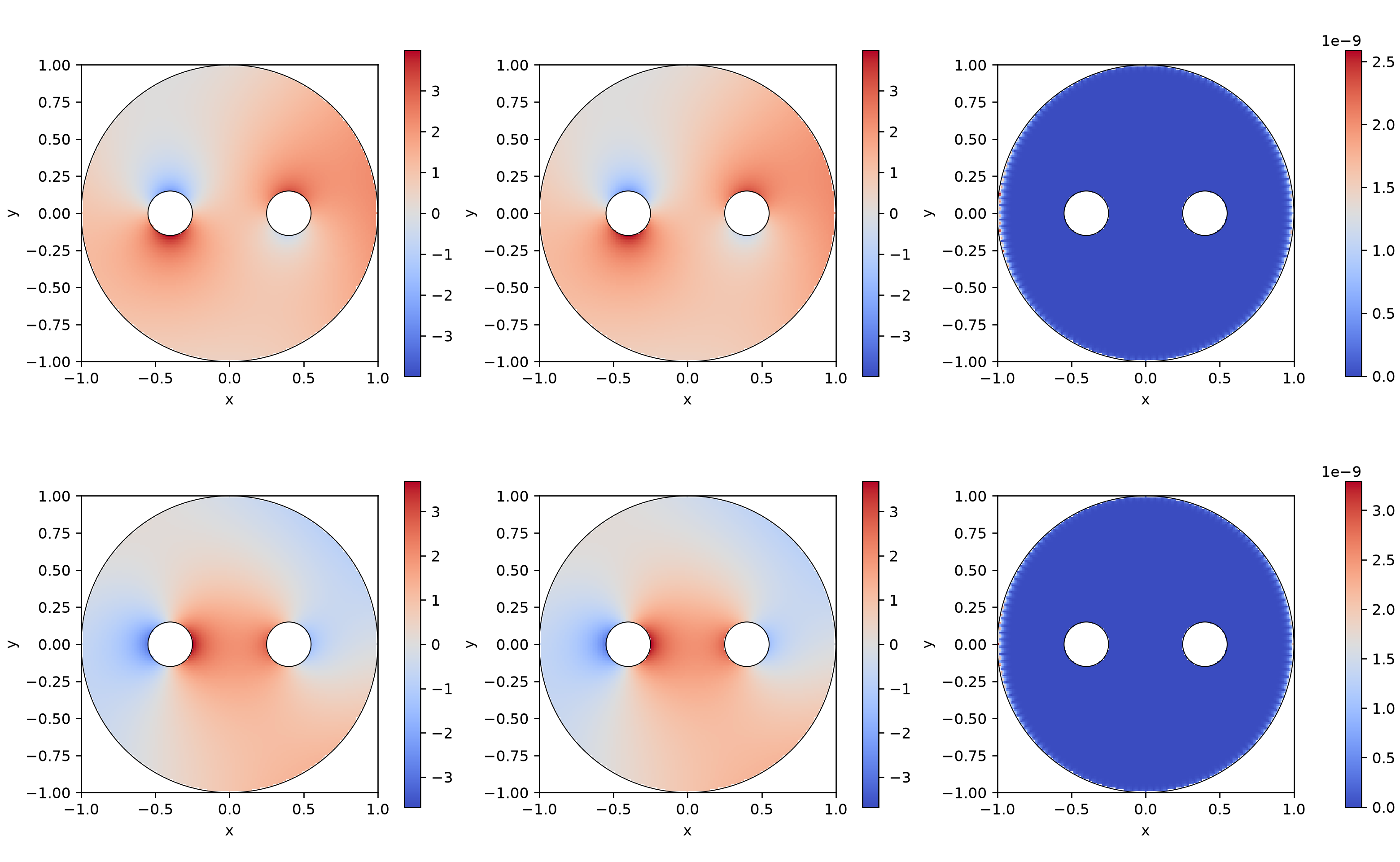}
	\caption{AD3O-RaNN-log two-wire magnetostatic solution with
		$m_{\mathrm{lift}}=2000$, seed $2026$. The rows correspond to $H_x,H_y$.
		The columns show the exact solution, numerical solution and absolute error.}
	\label{fig:two_wire_result}
\end{figure}

\begin{table}[H]
	\centering
	\setlength{\tabcolsep}{2pt}
	\renewcommand{\arraystretch}{0.87}
	\caption{Magnetic field and circulation errors in the two-wire problem.}
	\label{tab:rann_2wire_comparison}
	\footnotesize
	\begin{adjustbox}{max width=\linewidth}
		\begin{tabular}{@{}l*{10}{c}@{}}
			\toprule
			Method & $m$ & MainDOF & $(\mathrm{dof}_L,\mathrm{dof}_H)$
			& $E_{H,\mathrm{rel}L^2}^{\mathrm{RMS}}$
			& $E_{\mathrm{div}}^{\mathrm{RMS}}$
			& $E_{\mathrm{curl}}^{\mathrm{RMS}}$
			& $E_{n,\partial\Omega}^{\mathrm{RMS}}$
			& $E_{\mathrm{circ}}^{\mathrm{RMS}}$
			& $(t_L,t_H,t_s)$ (s) & $t_{\Sigma}$ (s) \\
			\midrule
			AD-RaNN & 100 & 200 & $(--,--)$ & 6.034e-1 & 4.642e-1 & 5.588e-1 & 2.323e-2 & 3.013 & $(--,--,0.96)$ & 0.96 \\
			AD-RaNN & 500 & 1000 & $(--,--)$ & 1.808e-1 & 3.602e-1 & 7.928e-1 & 1.505e-2 & 8.887e-1 & $(--,--,9.13)$ & 9.13 \\
			AD-RaNN & 1000 & 2000 & $(--,--)$ & 1.744e-2 & 6.555e-1 & 5.666e-1 & 3.536e-3 & 5.038e-2 & $(--,--,44.10)$ & 44.10 \\
			AD-RaNN & 2000 & 4000 & $(--,--)$ & 2.242e-2 & 1.135 & 1.532 & 5.846e-4 & 1.408e-3 & $(--,--,238.54)$ & 238.54 \\
			AD-RaNN & 2500 & 5000 & $(--,--)$ & 1.851e-2 & 8.751e-1 & 1.307 & 2.940e-4 & 3.689e-4 & $(--,--,388.49)$ & 388.49 \\
			\midrule
			ADSP-RaNN & 100 & 100 & $(--,--)$ & 5.794e-1 & 8.653e-16 & 1.024 & 6.039e-2 & 2.990 & $(--,--,0.21)$ & 0.21 \\
			ADSP-RaNN & 500 & 500 & $(--,--)$ & 2.046e-1 & 1.402e-10 & 8.371e-1 & 2.104e-2 & 9.944e-1 & $(--,--,2.40)$ & 2.40 \\
			ADSP-RaNN & 1000 & 1000 & $(--,--)$ & 1.393e-2 & 3.589e-9 & 5.576e-1 & 4.445e-3 & 6.206e-2 & $(--,--,10.37)$ & 10.37 \\
			ADSP-RaNN & 2000 & 2000 & $(--,--)$ & 6.442e-3 & 2.087e-9 & 1.851 & 4.665e-4 & 4.762e-4 & $(--,--,46.27)$ & 46.27 \\
			ADSP-RaNN & 2500 & 2500 & $(--,--)$ & 6.910e-3 & 1.366e-9 & 2.134 & 2.526e-4 & 1.856e-4 & $(--,--,72.69)$ & 72.69 \\
			\midrule
			AD3O-RaNN-tanh & 100 & 2 & $(100,402)$ & 1.140e-1 & 9.596e-1 & 5.730e-16 & 4.710e-2 & 3.718e-14 & $(0.19,0.89,0.01)$ & 1.09 \\
			AD3O-RaNN-tanh & 500 & 2 & $(500,402)$ & 6.461e-2 & 7.441e-1 & 3.490e-11 & 2.074e-2 & 1.636e-11 & $(2.34,0.89,0.01)$ & 3.24 \\
			AD3O-RaNN-tanh & 1000 & 2 & $(1000,402)$ & 3.610e-2 & 1.393 & 4.160e-9 & 5.330e-3 & 8.405e-10 & $(10.36,0.89,0.01)$ & 11.26 \\
			AD3O-RaNN-tanh & 2000 & 2 & $(2000,402)$ & 6.355e-2 & 2.583 & 3.116e-9 & 7.342e-4 & 2.651e-10 & $(46.32,0.89,0.01)$ & 47.23 \\
			AD3O-RaNN-tanh & 2500 & 2 & $(2500,402)$ & 9.512e-2 & 4.395 & 2.428e-9 & 3.493e-4 & 9.648e-11 & $(72.35,0.89,0.01)$ & 73.26 \\
			\midrule
			AD3O-RaNN-log & 100 & 2 & $(100,402)$ & 1.733e-5 & 0 & 0 & 2.631e-4 & 3.022e-15 & $(0.23,0.89,0.01)$ & 1.13 \\
			AD3O-RaNN-log & 500 & 2 & $(500,402)$ & 1.137e-10 & 0 & 0 & 2.462e-9 & 1.332e-15 & $(4.02,0.89,0.01)$ & 4.92 \\
			AD3O-RaNN-log & 1000 & 2 & $(1000,402)$ & 1.137e-10 & 0 & 0 & 2.462e-9 & 1.332e-15 & $(13.02,0.89,0.01)$ & 13.92 \\
			AD3O-RaNN-log & 2000 & 2 & $(2000,402)$ & 1.137e-10 & 0 & 0 & 2.462e-9 & 1.332e-15 & $(42.09,0.89,0.01)$ & 42.99 \\
			AD3O-RaNN-log & 2500 & 2 & $(2500,402)$ & 1.137e-10 & 0 & 0 & 2.462e-9 & 1.332e-15 & $(63.78,0.89,0.02)$ & 64.69 \\
			\midrule
			AD3O-combine & 100 & 102 & $(--,402)$ & 1.733e-5 & 0 & 0 & 2.631e-4 & 3.301e-15 & $(--,0.89,0.29)$ & 1.19 \\
			AD3O-combine & 500 & 502 & $(--,402)$ & 1.538e-14 & 0 & 0 & 1.386e-13 & 1.696e-14 & $(--,0.89,4.12)$ & 5.01 \\
			AD3O-combine & 1000 & 1002 & $(--,402)$ & 3.175e-14 & 0 & 0 & 1.014e-13 & 1.060e-13 & $(--,0.89,13.10)$ & 13.99 \\
			AD3O-combine & 2000 & 2002 & $(--,402)$ & 6.226e-14 & 0 & 0 & 1.845e-13 & 1.472e-13 & $(--,0.89,42.53)$ & 43.43 \\
			AD3O-combine & 2500 & 2502 & $(--,402)$ & 1.122e-13 & 0 & 0 & 3.301e-13 & 2.665e-13 & $(--,0.89,63.79)$ & 64.68 \\
			\bottomrule
		\end{tabular}
	\end{adjustbox}
\end{table}

We impose the normal data separately using the minimum-norm lift
\[
H_{\mathrm{mL}}=\nabla\phi,
\]
where
\begin{equation}
	\Delta\phi=0
	\quad\text{in }\Omega,
	\qquad
	\partial_n\phi=g_n
	\quad\text{on }\partial\Omega.
\label{eq:minimal_neumann}
\end{equation}

The fixed-lift variants use tanh or exterior logarithmic potentials. AD3O-combine uses the
logarithmic lifting columns in the main fit. For logarithmic lifting and harmonic potentials, the source groups are centered at $(0,0)$, $(-0.4,0)$ and $(0.4,0)$, with reference radii $1.35$, $0.08$ and $0.08$, respectively. Within each group, angles are equally spaced with an independent random phase drawn from $U([0,2\pi))$ and remain fixed during adaptation. The adaptive scales, constrained to $(0.9,1.1)$, multiply the coordinate offsets from each center, keeping all sources outside $\overline\Omega$. The lifting uses $m_{\mathrm{lift}}$ source points, divided as evenly as possible among the groups, with any remainder assigned in the stated order. The two harmonic potentials share $200$ source points, allocated as $67$, $67$, and $66$ in the same order.

	The strong-form systems use $2200$ interior points sampled uniformly by
	area, $2200$ uniformly spaced outer-boundary points, and $1100$ points on
	each hole boundary. The five widths are $100$, $500$, $1000$, $2000$, and
	$2500$, each tested with seeds $2026$--$2030$. Tanh scales are initialized
	at $(5,5)$, while the three logarithmic source groups are initialized at
	$(1,1)$. Four adaptive steps are performed with learning rate $0.03$ and
	ridge parameter $10^{-12}$, followed by an unregularized final fit.
	The divergence, curl, normal-trace, and circulation residual multipliers
	are set to $1,1,10,10$, respectively. All methods retain the normal-trace and circulation equations in the main system.
	The fixed-lift variants use the same collocation counts, seeds and adaptation parameters for the auxiliary lift. The tanh lift fits divergence and normal-trace data with multipliers \(1\) and \(10\), respectively, while the logarithmic lift fits only the normal trace.
	With $m_h=200$ and seed $1$, we fit the harmonic potentials at
	$600$ outer-boundary nodes and $300$ nodes per hole. Setting
	$C_{i\ell}=\mathcal C_{i,300}(\widehat h_\ell)$, we normalize the fields by
	\[
	 [\widetilde h_1,\widetilde h_2]
	 =[\widehat h_1,\widehat h_2]C^{-1}.
	\]
	The corresponding harmonic degrees of freedom $\mathrm{dof}_H$
	include the additional constant modes. The harmonic fit starts from scales $(1,1)$ in each group and uses four Adam updates with learning rate $0.03$ and ridge parameter $10^{-12}$, followed by an unregularized fit. Field errors and interior residuals use area-weighted Monte Carlo integration with $30000$ independent points. Boundary errors use the main-system boundary nodes with arc-length weights. Divergence, curl, and normal-trace residuals are integral $L^2$ norms without training multipliers. The circulation error is the maximum absolute error over the two holes.

\subsection{Stokes flow on the unit disk}\label{app:disk}

\begin{example}[Weak Stokes problem on the unit disk]
\label{subsec:stokes-disk-weak}

We consider the two-dimensional Stokes problem on the unit disk
\begin{equation}
	\Omega
	=
B_1(0)
	=
	\left\{
	(x,y)\in\mathbb R^2:
	x^2+y^2<1
	\right\},
	\qquad
	\nu=10^{-2}.
\nonumber
\end{equation}
We solve
\begin{equation}
	\left\{
	\begin{aligned}
		-\nu\Delta u+\nabla p&=f
		&&\text{in }\Omega,\\
		\nabla\cdot u&=0
		&&\text{in }\Omega,\\
	u&=0
		&&\text{on }\partial\Omega,\\
		\int_\Omega p\,\mathrm{d}x&=0.
	\end{aligned}
	\right.
\nonumber
\end{equation}
For the manufactured solution, define
\begin{equation}
	d(x,y)=1-x^2-y^2.\nonumber
\end{equation}
We choose
\begin{equation}
	\psi^\ast(x,y)
	=
	\frac{d(x,y)^2}{8}
	\iiint_{[-1,1]^3}
	\bigl(b+0.3w_1-0.2w_2\bigr)
	\tanh
	\left(
	r_0(w_1x+w_2y+b)
	\right)
	\,\mathrm{d}w_1\,\mathrm{d}w_2\,\mathrm{d}b .
\nonumber
\end{equation}
Here $r_0=1$. The parameter integral is evaluated using a $12\times12\times12$ tensor-product Gauss--Legendre rule.
The exact velocity, pressure, and source term are then prescribed by
\begin{equation}
u^\ast
	=
	\nabla^\perp\psi^\ast,
	\qquad
p^\ast=0,
	\qquad
	f=-\nu\Delta u^\ast.
\nonumber
\end{equation}
\end{example}

We use the divergence-free complex
\begin{equation}
	H_0^2(\Omega)
	\xrightarrow{\nabla^\perp}
	H_0^1(\Omega)^2
	\xrightarrow{\nabla\cdot}
	L_0^2(\Omega).
\end{equation}
Since the disk is simply connected, the associated harmonic space is
trivial.

We use the two representations in \eqref{eq:generic-rann-trial-fields}
corresponding to AD-RaNN and AD3O-RaNN. The direct velocity approximation
in AD-RaNN is
\begin{equation}
u_h^{\mathrm{AD}}
	=
	\sum_{j=1}^{m_u}
	d^2\phi_j^{(r_u)}
	\bigl(a_{j,1}e_1+a_{j,2}e_2\bigr).
\end{equation}
For AD3O-RaNN, we take
$D_{k-1}=\nabla^\perp$ and
$w_j=d^2\phi_j^{(r_u)}$, giving
\begin{equation}
u_h^{\mathrm{AD3O}}
	=
	\sum_{j=1}^{m_u}
	b_j\nabla^\perp
	\left(d^2\phi_j^{(r_u)}\right).
\end{equation}
Both velocity spaces satisfy the no-slip condition, and the stream-function
construction also enforces incompressibility. The direct basis satisfies
$\partial_n(d^2\phi_j^{(r_u)}e_i)=0$ on the boundary, whereas
$\partial_n\nabla^\perp(d^2\phi_j^{(r_u)})$ need not vanish there.
The comparison therefore reflects both the treatment of
incompressibility and the different boundary behavior of the two spaces.

Both disk methods use the independent mean-zero pressure bank in
\eqref{eq:pressure-zero-mean-normalization}.

With adaptive feature scaling and $N=m_u$ predecessor features, we measure the RMS $H^2$ error
of the stream function by
\begin{equation}
	E_{\psi,H^2}^{\mathrm{RMS}}(N)
	=
	\left(
	\frac{1}{S}
	\sum_{s=1}^{S}
	\left\|
	\psi^\ast-\psi_N^{(s)}
	\right\|_{H^2(\Omega)}^2
	\right)^{1/2}.
\end{equation}
Here the $H^2$ norm uses the Frobenius norm of the Hessian, counting the squared mixed derivative twice. For two successive widths $N_1<N_2$, the observed log--log slope is
\begin{equation}
	s_{\mathrm{obs}}(N_1,N_2)
	=
	\frac{
		\log\!\left(
		E_{\psi,H^2}^{\mathrm{RMS}}(N_1)/
		E_{\psi,H^2}^{\mathrm{RMS}}(N_2)
		\right)
	}{
		\log(N_1/N_2)
	}.
\label{eq:disk-h2-observed-rate}
\end{equation}
Proposition~\ref{thm:stokes_representation_rate} gives an
$O(N^{-1/2})$ root-mean-square bound for a fixed law and exact
integration. The integral defining $\psi^\ast$ uses independent
uniform parameters $(w_1,w_2,b)$. In \eqref{eq:mc_existing_feature},
the affine offset is instead $-\omega^\top b_j^{(0)}$, with
$\omega=\mathbf r\odot w_j^{(0)}$. The integral for
$\psi^\ast$ does not establish \eqref{eq:stokes_representation_class_identity}
for this sampling law. We use $-1/2$ as a reference slope only.

With $(\cdot,\cdot)_Q$ denoting the training quadrature, define
$R(v)=\nu(\nabla u_h,\nabla v)_Q-(p_h,\nabla\cdot v)_Q-(f,v)_Q$.
AD-RaNN imposes $R(w_je_k)=0$ and $(\nabla\cdot u_h,\eta_\ell)_Q=0$.
AD3O-RaNN first imposes $R(\nabla^\perp w_j)=0$, where the pressure
term vanishes. With $u_h$ fixed, we adapt the pressure scale $r_p$ using
\[
 J_\lambda(r_p)=\min_{\mathbf d\in\mathbb R^{m_p}}
 \frac12\left(\sum_{j=1}^{m_u}\sum_{k=1}^2 R(w_je_k)^2
 +\lambda\|\mathbf d\|_2^2\right),
\]
where $p_h=\sum_{\ell=1}^{m_p}d_\ell\eta_\ell^{(r_p)}$ and $\mathbf d=(d_\ell)_{\ell=1}^{m_p}$.

\begin{figure}[H]
	\centering
	\includegraphics[width=0.82\textwidth]{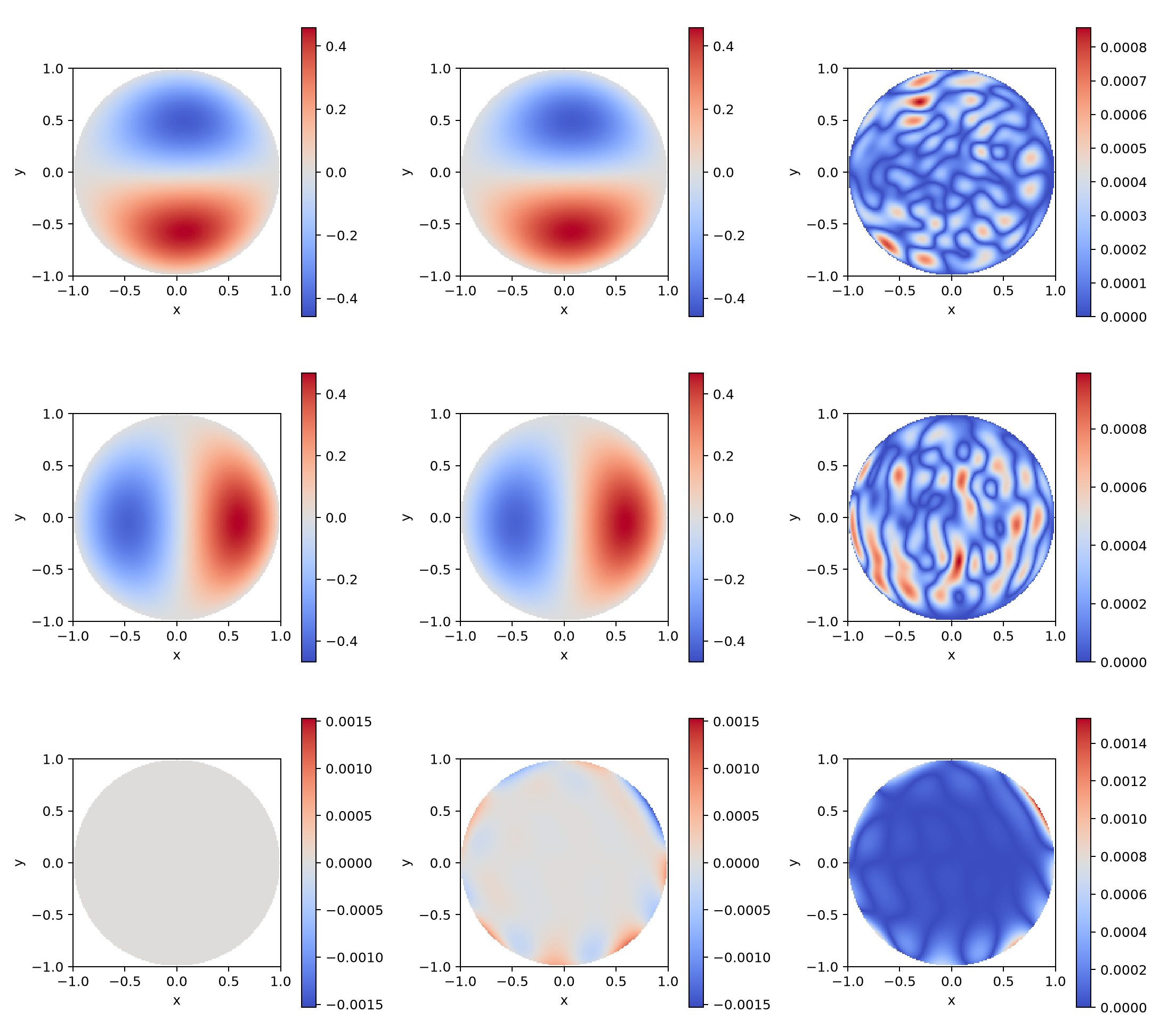}
	\caption{AD3O-RaNN approximation for Example~\ref{subsec:stokes-disk-weak}
		with $(m_u,m_p)=(80,40)$ and seed $2026$.
		The rows correspond to $u_1$, $u_2$ and $p$. The columns show
		the exact solution, numerical approximation and absolute error.}
	\label{fig:stokes_disk_result}
\end{figure}

All weak integrals are evaluated by Gaussian quadrature. We consider
\[
(m_u,m_p)
=
(40,20),\ (80,40),\ (120,60),\ (160,80),
\]
with five independent random seeds, 2026--2030. The training quadrature uses
$24\times72=1728$ interior points, while the reported errors are evaluated
using an independent rule with $32\times96=3072$ interior points and $96$
boundary points. The divergence and boundary residuals are integral $L^2$ norms,
evaluated with area and arc-length weights, respectively. The velocity and pressure feature scales are initialized at $r_u=(8.5,8.5)$ and $r_p=(1,1)$, respectively. AD-RaNN adapts the two scales jointly, whereas AD3O-RaNN adapts them successively. Each scale undergoes four updates with learning rate $0.03$ and ridge parameter $\lambda=10^{-10}$. Final fits use $\lambda=0$.

\begin{table}[H]
	\centering
	\setlength{\tabcolsep}{2pt}
	\caption{Velocity and pressure approximation for Stokes flow on the disk (Example~\ref{subsec:stokes-disk-weak}).}
	\label{tab:stokes_disk_results}
	\footnotesize
	\begin{adjustbox}{max width=\linewidth}
		\begin{tabular}{@{}l*{12}{c}@{}}
			\toprule
			Method & $(m_u,m_p)$ & MainDOF & $\mathrm{dof}_p$
			& $E_{u,\mathrm{rel}L^2}^{\mathrm{RMS}}$
			& $E_{p,L^2}^{\mathrm{RMS}}$
			& $E_{\mathrm{div}}^{\mathrm{RMS}}$
			& $E_{\partial\Omega}^{\mathrm{RMS}}$
			& $E_{p,\mathrm{mean}}^{\mathrm{RMS}}$
			& $E_{\psi,H^2}^{\mathrm{RMS}}$
			& $s_{\mathrm{obs}}$ & $t_p$ (s) & $t_s$ (s) \\
			\midrule
			AD-RaNN & (40,20) & 100 & 20 & 1.436e-1 & 3.770e-3 & 1.942e-1 & 8.190e-32 & 3.858e-15 & -- & -- & -- & 0.56 \\
			AD-RaNN & (80,40) & 200 & 40 & 9.791e-2 & 2.473e-3 & 1.455e-1 & 1.183e-31 & 6.175e-15 & -- & -- & -- & 0.42 \\
			AD-RaNN & (120,60) & 300 & 60 & 6.790e-2 & 1.233e-3 & 9.981e-2 & 1.667e-31 & 5.494e-15 & -- & -- & -- & 0.64 \\
			AD-RaNN & (160,80) & 400 & 80 & 5.637e-2 & 9.668e-4 & 9.573e-2 & 2.046e-31 & 5.976e-15 & -- & -- & -- & 0.92 \\
			\midrule
			AD3O-RaNN & (40,20) & 40 & 20 & 2.874e-2 & 2.018e-3 & 6.913e-17 & 1.657e-16 & 5.330e-16 & 2.389e-1 & -- & 0.07 & 0.32 \\
			AD3O-RaNN & (80,40) & 80 & 40 & 4.251e-3 & 7.577e-4 & 1.074e-16 & 1.897e-16 & 5.695e-15 & 4.818e-2 & $-2.310$ & 0.13 & 0.46 \\
			AD3O-RaNN & (120,60) & 120 & 60 & 1.324e-3 & 4.528e-4 & 1.923e-16 & 1.911e-16 & 6.751e-14 & 1.914e-2 & $-2.277$ & 0.21 & 0.64 \\
			AD3O-RaNN & (160,80) & 160 & 80 & 3.492e-4 & 8.331e-5 & 2.360e-16 & 1.920e-16 & 4.474e-14 & 5.478e-3 & $-4.348$ & 0.36 & 0.90 \\
			\bottomrule
		\end{tabular}
	\end{adjustbox}
\end{table}

At $m_u=160$, the RMS relative velocity error is $3.492\times10^{-4}$
for the stream-function approximation and $5.637\times10^{-2}$ for the
direct approximation (Table~\ref{tab:stokes_disk_results}).
Figure~\ref{fig:stokes_disk_result} also shows the pressure recovered
in the second step.

\subsection{Harmonic modes and localization for periodic flow}\label{app:periodic}

\begin{example}[Periodic Brinkman problem]
\label{subsec:periodic-brinkman}
We consider the periodic Brinkman problem on
\begin{equation}
	\Omega=(0,1)^2\simeq\mathbb T^2.
\nonumber
\end{equation}
The problem is
\begin{equation}
	\left\{
	\begin{alignedat}{3}
		&\alpha\mathbf{u}-\nu\Delta\mathbf{u}+\nabla p
		=\mathbf{f}
		\quad\text{in }\Omega,\\
		&\nabla\cdot\mathbf{u}
		=0
		\quad\text{in }\Omega,\\
		&\mathbf{u}(0,y)=\mathbf{u}(1,y),
		\quad
		\mathbf{u}(x,0)=\mathbf{u}(x,1),\\
		&p(0,y)=p(1,y),
		\quad
	p(x,0)=p(x,1),\\
		&\displaystyle\int_{\Omega}p\,\mathrm{d}\mathbf{x}
		=0.
	\end{alignedat}
	\right.
\nonumber
\end{equation}
Here $\alpha=1$ and $\nu=0.01$. For the manufactured solution, define
\[
S(t)=
\frac{\sin(2\pi t)}
{\sqrt{0.45^2+\sin^2(2\pi t)}},
\qquad
\psi(x,y)=0.12\,S(x-0.02)S(y+0.015).
\]
The exact velocity and pressure are
\begin{equation}
	\begin{aligned}
		\mathbf{u}^{*}(x,y)
		&=
		\begin{pmatrix}
			\partial_y\psi(x,y)+1\\
			-\partial_x\psi(x,y)-0.75
		\end{pmatrix},\\
	p^{*}(x,y)
		&=
		0.70\sin\!\left(2\pi(x-2y)+0.25\right)
		+0.35\sin\!\left(2\pi(3x+2y)-0.60\right).
	\end{aligned}
\nonumber
\end{equation}
The source term is computed from the exact solution.

\end{example}

We use the periodic divergence-free complex
\begin{equation}
	H_{\mathrm{per}}^1(\Omega)
	\xrightarrow{\nabla^\perp}
	H_{\mathrm{per}}(\operatorname{div};\Omega)
	\xrightarrow{\nabla\cdot}
	L_{\mathrm{per}}^2(\Omega).
\nonumber
\end{equation}
The constant fields $e_1$ and $e_2$ span the two-dimensional harmonic
space. Periodicity is built into the trial functions, and there are no
inhomogeneous trace data to lift.

Let
\begin{equation}
	\mathcal{E}(x,y)
	=
	\bigl(
	\sin(2\pi x),\cos(2\pi x),
	\sin(2\pi y),\cos(2\pi y)
	\bigr)^{\mathsf T}
\end{equation}
be the periodic embedding. The corresponding scalar random features are
\begin{equation}
	\phi_{j,\mathrm{per}}^{(\mathbf r)}(\mathbf{x})
	=
	\tanh\!\left(
	\widetilde{\mathbf{w}}_j(\mathbf{r})
	\cdot\mathcal{E}(\mathbf{x})
	+\widetilde b_j(\mathbf{r})
	\right),
\label{eq:periodic-random-feature}
\end{equation}
where $\mathbf{r}=(r_x,r_y)$ and
\begin{equation}
	\widetilde{\mathbf{w}}_j(\mathbf{r})
	=
	\bigl(
	r_xw_{j1},r_xw_{j2},
	r_yw_{j3},r_yw_{j4}
	\bigr)^{\mathsf T},
	\qquad
	\widetilde b_j(\mathbf{r})
	=
	\frac{r_x+r_y}{2}b_j,
\end{equation}
with all components of $\mathbf{w}_j$ and all biases $b_j$ sampled independently from $U([-1,1])$.

The pressure is approximated independently by
\begin{equation}
p_h(\mathbf{x})
	=
	\sum_{\ell=1}^{m_p}
	\beta_\ell
	q_\ell(\mathbf{x};\mathbf{r}_p),
\end{equation}
where $q_\ell(\cdot;\mathbf r_p)$ is an independently sampled periodic
feature of the same form as \eqref{eq:periodic-random-feature}, followed by
the feature-wise zero-mean normalization in
\eqref{eq:pressure-zero-mean-normalization}.

The global methods are obtained from
\eqref{eq:generic-rann-trial-fields} by replacing the Cartesian scalar
feature with the periodic feature defined above. For ADSP-RaNN and
AD3O-RaNN, we take $D_{k-1}=\nabla^\perp$. ADSP-RaNN contains only the
exact block, whereas AD3O-RaNN supplements it with the two constant harmonic
fields $e_1$ and $e_2$.

For the localized variants, we use a smooth periodic partition of unity.
Let $c_0=1/4$ and $c_1=3/4$, and define the periodic bump functions
\[
b_i(t)
=
\rho\!\left(
1-
\frac{\sin^2\!\bigl(\pi(t-c_i)\bigr)}
{\sin^2\!\bigl(\pi(1/4+\delta)\bigr)}
\right),
\qquad
\rho(s)
=
\begin{cases}
	e^{-1/s}, & s>0,\\
	0, & s\le 0.
\end{cases}
\]
With
\[
\eta_i(t)=\frac{b_i(t)}{b_0(t)+b_1(t)},
\]
the four two-dimensional partition functions are
\begin{equation}
	\chi_{ij}(x,y)
	=
	\eta_i(x)\eta_j(y),
	\qquad
	i,j\in\{0,1\},
\end{equation}
and satisfy
\[
\sum_{i,j=0}^{1}\chi_{ij}(x,y)=1.
\]
For $\delta\in(0,1/4)$, the two one-dimensional weights are both
positive on an interval of length $2\delta$ about each interface.
For convenience, we enumerate the four patches by
$k=1,\ldots,4$ and write their partition functions as $\chi_k$.
We distribute the $m_u$ velocity features equally among the four patches.
Each patch therefore uses $m_u/4$ independently sampled periodic
features $\phi_{kj,\mathrm{per}}^{(r_k)}$, with its feature scale $r_k$
adapted independently.

AD3O-RaNN-$\phi$ localizes the scalar predecessor before applying
$\nabla^\perp$:
\begin{equation}
u_h^{\mathrm{AD3O}\text{-}\phi}
	=
	\sum_{k=1}^{4}
	\sum_{j=1}^{m_u/4}
	a_{kj}
	\nabla^\perp
	\left(
	\chi_k
	\phi_{kj,\mathrm{per}}^{(r_k)}
	\right)
	+
	c_1^{h}e_1+c_2^{h}e_2.
\end{equation}

AD3O-RaNN-$u$ applies the weights to the vector field obtained after
differentiation,
\begin{equation}
u_h^{\mathrm{AD3O}\text{-}u}
	=
	\sum_{k=1}^{4}
	\sum_{j=1}^{m_u/4}
	a_{kj}
	\chi_k
	\nabla^\perp
	\phi_{kj,\mathrm{per}}^{(r_k)}
	+
	c_1^{h}e_1+c_2^{h}e_2.
\end{equation}

The strong-form systems use 3600 interior collocation points, with 900 sampled uniformly in each quadrant.
 Here $m_u$ denotes the velocity-feature width, excluding any harmonic modes, and $m_p$ denotes the pressure-feature width. We take $m_u=m_p\in\{500,1000,1500,2000\}$ and five independent seeds, 2026--2030.
We initialize the velocity and pressure scales at $r_u=r_p=(1,2.5)$.
The localized methods use the same initial scales on each of the four
patches and adapt them independently. We take four steps with learning
rate $0.05$ and ridge parameter $10^{-7}$, then solve the unregularized
least-squares problem. The overlap parameter is $\delta=0.1$ and the
divergence residual multiplier is $10$.
Volume errors and pressure means use an $80\times80$ tensor-product Gauss--Legendre rule.
Periodic matching errors use $120$ paired Gauss--Legendre nodes on each pair of opposite boundaries.
Divergence and periodic matching residuals are integral $L^2$ norms without training multipliers.
The two constant harmonic modes are analytic and require no auxiliary solve.

\begin{figure}[H]
	\centering
	\includegraphics[width=0.82\textwidth]{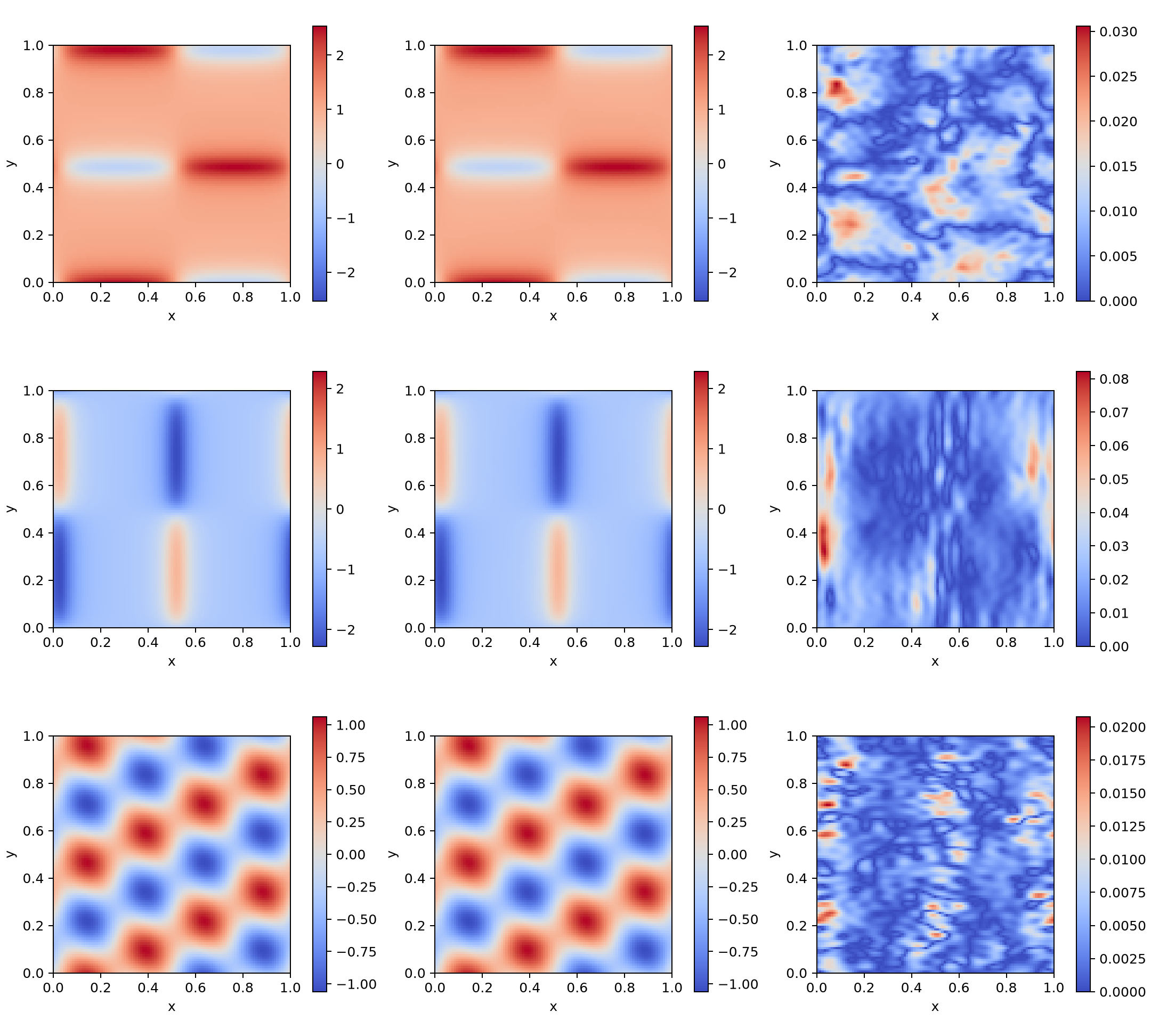}
	\caption{AD3O-RaNN approximation for Example~\ref{subsec:periodic-brinkman}
		with $m_u=m_p=1000$ and seed $2026$.
		The rows correspond to $u_1$, $u_2$ and $p$. The columns show
		the exact solution, numerical approximation and absolute error.}
	\label{fig:periodic_result}
\end{figure}

\begin{table}[H]
	\centering
	\setlength{\tabcolsep}{2pt}
	\caption{Harmonic enrichment and localization for periodic Brinkman flow (Example~\ref{subsec:periodic-brinkman}).}
	\label{tab:periodic_brinkman_results}
	\footnotesize
	\begin{adjustbox}{max width=\linewidth}
		\begin{tabular}{@{}l*{10}{c}@{}}
			\toprule
			Method & $m_u=m_p$ & MainDOF & $\mathrm{dof}_p$
			& $E_{u,\mathrm{rel}L^2}^{\mathrm{RMS}}$
			& $E_{p,\mathrm{rel}L^2}^{\mathrm{RMS}}$
			& $E_{\mathrm{div}}^{\mathrm{RMS}}$
			& $E_{u,\mathrm{per}}^{\mathrm{RMS}}$
			& $E_{p,\mathrm{per}}^{\mathrm{RMS}}$
			& $E_{p,\mathrm{mean}}^{\mathrm{RMS}}$
			& $t_s$ (s) \\
			\midrule
			AD-RaNN & 500 & 1500 & 500 & 3.946e-2 & 2.070e-2 & 4.475e-2 & 7.712e-13 & 1.178e-13 & 1.289e-13 & 7.42 \\
			AD-RaNN & 1000 & 3000 & 1000 & 1.406e-2 & 9.414e-3 & 2.044e-2 & 4.659e-11 & 2.934e-12 & 1.995e-12 & 21.67 \\
			AD-RaNN & 1500 & 4500 & 1500 & 8.257e-3 & 5.682e-3 & 1.310e-2 & 1.427e-9 & 3.255e-11 & 2.672e-11 & 53.05 \\
			AD-RaNN & 2000 & 6000 & 2000 & 7.155e-3 & 5.280e-3 & 9.928e-3 & 2.083e-9 & 2.639e-10 & 2.848e-10 & 134.00 \\
			\midrule
			ADSP-RaNN & 500 & 1000 & 500 & 8.636e-1 & 2.955e-2 & 3.567e-14 & 7.224e-14 & 2.258e-13 & 2.577e-13 & 3.21 \\
			ADSP-RaNN & 1000 & 2000 & 1000 & 8.663e-1 & 5.571e-2 & 1.589e-12 & 4.436e-12 & 3.549e-12 & 2.890e-12 & 8.89 \\
			ADSP-RaNN & 1500 & 3000 & 1500 & 8.822e-1 & 1.197e-1 & 2.974e-11 & 7.801e-11 & 1.792e-10 & 3.074e-10 & 17.54 \\
			ADSP-RaNN & 2000 & 4000 & 2000 & 9.299e-1 & 2.196e-1 & 6.142e-11 & 1.856e-10 & 6.138e-9 & 4.720e-9 & 32.60 \\
			\midrule
			AD3O-RaNN & 500 & 1002 & 500 & 3.317e-2 & 1.723e-2 & 3.406e-14 & 6.587e-14 & 7.244e-14 & 5.242e-14 & 3.20 \\
			AD3O-RaNN & 1000 & 2002 & 1000 & 1.484e-2 & 8.764e-3 & 1.193e-12 & 3.488e-12 & 3.903e-12 & 4.233e-12 & 8.95 \\
			AD3O-RaNN & 1500 & 3002 & 1500 & 9.369e-3 & 6.351e-3 & 2.448e-11 & 7.782e-11 & 2.756e-11 & 3.580e-11 & 17.36 \\
			AD3O-RaNN & 2000 & 4002 & 2000 & 7.810e-3 & 4.841e-3 & 3.011e-10 & 9.515e-10 & 3.749e-10 & 3.326e-10 & 31.51 \\
			\midrule
			AD3O-RaNN-$\phi$ & 500 & 1002 & 500 & 2.166e-2 & 9.771e-3 & 1.269e-14 & 1.953e-14 & 8.043e-14 & 5.454e-14 & 3.30 \\
			AD3O-RaNN-$\phi$ & 1000 & 2002 & 1000 & 1.037e-2 & 4.821e-3 & 1.912e-13 & 2.646e-13 & 6.934e-13 & 5.022e-13 & 8.99 \\
			AD3O-RaNN-$\phi$ & 1500 & 3002 & 1500 & 4.006e-3 & 2.397e-3 & 9.329e-13 & 1.730e-12 & 1.150e-11 & 8.207e-12 & 17.36 \\
			AD3O-RaNN-$\phi$ & 2000 & 4002 & 2000 & 3.170e-3 & 1.694e-3 & 2.330e-12 & 4.166e-12 & 7.083e-11 & 4.221e-11 & 31.70 \\
			\midrule
			AD3O-RaNN-$u$ & 500 & 1002 & 500 & 3.589e-2 & 1.636e-2 & 6.356e-2 & 3.408e-15 & 6.110e-14 & 8.080e-14 & 4.11 \\
			AD3O-RaNN-$u$ & 1000 & 2002 & 1000 & 9.760e-3 & 5.957e-3 & 1.933e-2 & 1.825e-14 & 2.013e-12 & 5.618e-13 & 11.02 \\
			AD3O-RaNN-$u$ & 1500 & 3002 & 1500 & 5.360e-3 & 3.224e-3 & 7.038e-3 & 6.762e-14 & 1.190e-11 & 1.032e-11 & 21.49 \\
			AD3O-RaNN-$u$ & 2000 & 4002 & 2000 & 2.822e-3 & 1.770e-3 & 3.729e-3 & 2.431e-13 & 6.029e-11 & 5.416e-11 & 37.14 \\
			\bottomrule
		\end{tabular}
	\end{adjustbox}
\end{table}

Every periodic rotated gradient has zero mean. The
manufactured velocity has mean $(1,-0.75)^{\trans}$ on the unit torus,
so the relative $L^2$ error of ADSP-RaNN is at least
$1.25/\|\mathbf u^*\|_{L^2(\Omega)}\approx0.8625$.
This accounts for a persistent error in
Table~\ref{tab:periodic_brinkman_results} but does not explain its
increase with width.
For the two localized spaces, the divergence residual is much smaller
when the weights multiply the stream functions before differentiation.
Figure~\ref{fig:periodic_result} shows the global approximation with both
constant modes.

\subsection{Magnetic flux in a cylindrical shell}\label{app:shell}

\begin{example}[Three-dimensional MHD system on a cylindrical shell]
	\label{ex:cylindrical_shell_mhd}
	We consider the cylindrical shell
	\[
	\Omega
	=
	\left\{
	(x,y,z)\in\mathbb{R}^3:
	r_{\mathrm{in}}<\sqrt{x^2+y^2}<r_{\mathrm{out}},
	\quad
	0<z<L
	\right\},
	\qquad
	(r_{\mathrm{in}},r_{\mathrm{out}},L)=(0.45,1,1.2).
	\]

	The boundary is connected. Its four faces are the inner and outer cylindrical walls
and the two annular end faces.

	The benchmark is obtained by linearizing the steady incompressible resistive
	MHD equations about the uniform background magnetic field
	\[
B_0=\beta a,
	\qquad
	a=\frac{1}{\sqrt{3}}(1,1,1)^{\mathsf T},
	\]
	where $B$ denotes the magnetic perturbation.

	To determine the global magnetic harmonic component, we introduce the fixed
	cut surface
	\[
	\Sigma
	=
	\left\{
	(r,0,z):
	r_{\mathrm{in}}<r<r_{\mathrm{out}},
	\quad
	0<z<L
	\right\},
	\qquad
	n_\Sigma=e_y.
	\]
	The resulting problem is
	\begin{equation}
		\left\{
		\begin{aligned}
			-\nu\Delta u+\nabla p-\beta(a\cdot\nabla)B
			&=f_u
			&&\text{in }\Omega,\\
			-\eta\Delta B-\beta(a\cdot\nabla)u
			&=f_B
			&&\text{in }\Omega,\\
			\nabla\cdot u
			=0,\quad
			\nabla\cdot B
			&=0
			&&\text{in }\Omega,\\
		u=0,\quad B\cdot n
			&=0
			&&\text{on }\partial\Omega,\\
			n\times\operatorname{curl}B
			&=n\times\operatorname{curl}B^*
			&&\text{on }\partial\Omega,\\
			\int_\Omega p\,\mathrm{d}\mathbf{x}
			=0,\quad
			\int_\Sigma B\cdot n_\Sigma\,\mathrm{d}S
			&=
			\frac{L}{2}
			\log\!\left(
			\frac{r_{\mathrm{out}}}{r_{\mathrm{in}}}
			\right).
		\end{aligned}
		\right.
	\end{equation}
	Here
	\[
	(\nu,\eta,\beta)=(0.1,0.1,0.5),
	\qquad
	a\cdot\nabla
	=
	\frac{1}{\sqrt{3}}
	\left(
	\partial_x+\partial_y+\partial_z
	\right).
	\]

Writing $r^2=x^2+y^2$, define
\begin{equation}
	q(x,y,z)=
	\frac{(r^2-r_{\mathrm{in}}^2)(r_{\mathrm{out}}^2-r^2)}
	{(r_{\mathrm{out}}^2-r_{\mathrm{in}}^2)^2/4}
	\frac{z(L-z)}{L^2/4}.
\nonumber
\end{equation}
The manufactured solution is
\begin{equation}
u^*=\nabla\times(q^2e_z),\qquad
B^*=\nabla\times(q^3e_x)+\frac{1}{2x^2+2y^2}(-y,x,0)^T,\qquad
p^*=x.
\nonumber
\end{equation}
Here $e_x=(1,0,0)^T$ and $e_z=(0,0,1)^T$. The factor $q^3$ makes both the polynomial magnetic
trace and its curl trace vanish on all four boundary faces. Thus $B^*\cdot n=0$ and
$n\times\operatorname{curl}B^*=0$, while the harmonic term supplies the prescribed cut flux.
Substituting the manufactured velocity, magnetic field, and pressure into the equations gives
the sources $f_u$ and $f_B$.
\end{example}

For the magnetic field, we use the complex
\begin{equation}
	H_0(\operatorname{curl};\Omega)
	\xrightarrow{\nabla\times}
	H_0(\operatorname{div};\Omega)
	\xrightarrow{\nabla\cdot}
	L^2(\Omega).
\end{equation}
Since the cylindrical shell has one nontrivial topological cycle, the
associated harmonic space is one-dimensional and is spanned by
\[
h_{\mathrm{sh}}(x,y,z)
=
\frac{1}{x^2+y^2}(-y,x,0)^T .
\]
This field carries the circulation around the shell. We use no lift.

AD-RaNN uses componentwise tanh features for $u$ and $B$,
imposing divergence, boundary, and cut-flux conditions through
residual equations. ADSP-RaNN generates velocity and magnetic
fields by taking curls of $q^2\phi_j^{(r_u)}v_j^u$ and
$q^3\phi_j^{(r_B)}v_j^B$, respectively.
AD3O-RaNN adds the single shell harmonic magnetic mode.
The vectors $v_j^u,v_j^B$ are normalized independent draws
from $U([-1,1]^3)$ and remain fixed during scale adaptation.
Each curl-generated column has one scalar coefficient.

We use $m_u=m_B=m_p\in\{400,800,1200,1600\}$ and seeds
$2026$--$2030$, with $2100$ interior collocation points and,
for AD-RaNN, $600$ points per boundary face.
The initial scales are $r_u=(7.5,1,1)$, $r_B=(5,2,1)$,
and $r_p=(5.5,0.5,1)$. Four adaptive steps use learning rate
$0.05$ and ridge parameter $10^{-8}$, followed by an
unregularized refit. The cut-flux multiplier is $400$ and all others are $1$.
We center pressure features and evaluate field errors and interior residuals
with a $12\times24\times12$ cylindrical Gauss rule. Boundary quadrature uses
$24\times12$ nodes per cylindrical surface and $12\times24$ per annular end face.
We report interior and boundary $L^2$ residuals without training
multipliers. The flux equation and absolute error share a $24\times24$ Gauss rule on~$\Sigma$.

\begin{figure}[H]
	\centering
	\includegraphics[width=0.82\textwidth]{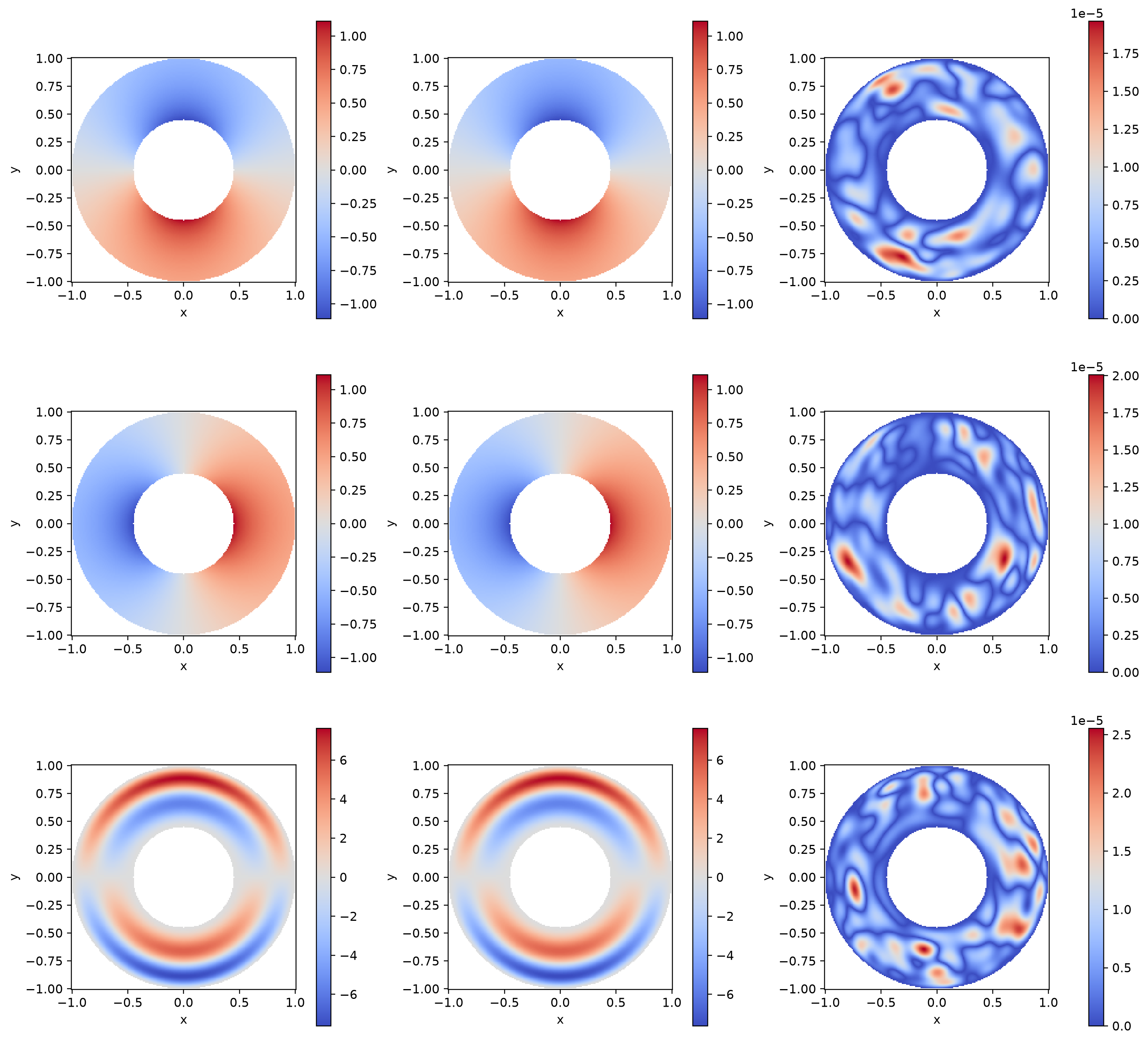}
	\caption{Magnetic field approximation for Example~\ref{ex:cylindrical_shell_mhd}
		on the section $z=L/2=0.6$ using AD3O-RaNN with
		$(m_u,m_B,m_p)=(800,800,800)$ and seed $2026$.
		The rows correspond to $B_1,B_2,B_3$. The columns show the exact
		solution, numerical approximation and absolute error.}
	\label{fig:mhd_result_B}
\end{figure}

\begin{table}[H]
	\centering
	\setlength{\tabcolsep}{2pt}
	\caption{Field errors and magnetic flux across the cut in the cylindrical shell.}
	\label{tab:mhd_shell_comparison}
	\footnotesize
	\begin{adjustbox}{max width=\linewidth}
		\begin{tabular}{@{}l*{11}{c}@{}}
			\toprule
			Method & $m$ & MainDOF & $\mathrm{dof}_p$
			& $E_{u,\mathrm{rel}L^2}^{\mathrm{RMS}}$
			& $E_{B,\mathrm{rel}L^2}^{\mathrm{RMS}}$
			& $E_{p,\mathrm{rel}L^2}^{\mathrm{RMS}}$
			& $E_{u,\partial\Omega}^{\mathrm{RMS}}$
			& $E_{B,n,\partial\Omega}^{\mathrm{RMS}}$
			& $E_{B,\mathrm{curl},\partial\Omega}^{\mathrm{RMS}}$
			& $E_{B,\mathrm{flux}}^{\mathrm{RMS}}$
			& $t_s$ (s) \\
			\midrule
			AD-RaNN & 400 & 2800 & 400 & 2.782 & 4.768 & 21.033 & 38.792 & 20.030 & 55.282 & 2.157e-3 & 45.52 \\
			AD-RaNN & 800 & 5600 & 800 & 1.273 & 1.618 & 9.569 & 18.921 & 14.152 & 40.018 & 5.043e-4 & 184.78 \\
			AD-RaNN & 1200 & 8400 & 1200 & 8.184e-1 & 1.069 & 6.971 & 11.097 & 9.427 & 25.031 & 1.012e-4 & 637.83 \\
			AD-RaNN & 1600 & 11200 & 1600 & 4.232e-1 & 5.798e-1 & 3.947 & 5.794 & 5.600 & 14.429 & 2.970e-5 & 1511.66 \\
			\midrule
			ADSP-RaNN & 400 & 1200 & 400 & 7.072e-4 & 3.106e-1 & 3.385e-1 & 2.542e-12 & 2.117e-10 & 1.409e-9 & 4.791e-1 & 8.48 \\
			ADSP-RaNN & 800 & 2400 & 800 & 3.538e-4 & 3.106e-1 & 3.614e-1 & 2.543e-12 & 2.119e-10 & 1.409e-9 & 4.791e-1 & 18.90 \\
			ADSP-RaNN & 1200 & 3600 & 1200 & 3.029e-4 & 3.106e-1 & 3.674e-1 & 2.544e-12 & 2.119e-10 & 1.409e-9 & 4.791e-1 & 38.96 \\
			ADSP-RaNN & 1600 & 4800 & 1600 & 3.021e-4 & 3.106e-1 & 3.691e-1 & 2.544e-12 & 2.119e-10 & 1.409e-9 & 4.791e-1 & 77.55 \\
			\midrule
			AD3O-RaNN & 400 & 1201 & 400 & 4.709e-4 & 1.781e-4 & 2.569e-3 & 2.542e-12 & 2.117e-10 & 1.409e-9 & 3.047e-6 & 8.35 \\
			AD3O-RaNN & 800 & 2401 & 800 & 3.199e-5 & 9.248e-6 & 2.439e-4 & 2.543e-12 & 2.118e-10 & 1.409e-9 & 1.265e-7 & 19.48 \\
			AD3O-RaNN & 1200 & 3601 & 1200 & 4.341e-6 & 1.538e-6 & 4.714e-5 & 2.543e-12 & 2.119e-10 & 1.409e-9 & 1.006e-8 & 39.35 \\
			AD3O-RaNN & 1600 & 4801 & 1600 & 1.132e-6 & 3.099e-7 & 1.735e-5 & 2.543e-12 & 2.119e-10 & 1.409e-9 & 1.529e-9 & 78.51 \\
			\bottomrule
		\end{tabular}
	\end{adjustbox}
\end{table}

The boundary curl column of Table~\ref{tab:mhd_shell_comparison} gives
the RMS $L^2(\partial\Omega)$ error in $n\times(\nabla\times B)$.
The vector potentials used for ADSP-RaNN vanish on the
boundary. Their curls are orthogonal to $h_{\mathrm{sh}}$, and
Stokes' theorem gives zero flux across $\Sigma$ because
$\partial\Sigma\subset\partial\Omega$. Since
$\|h_{\mathrm{sh}}\|_{L^2(\Omega)}^2=2\pi L\log(r_{\mathrm{out}}/r_{\mathrm{in}})$,
the relative magnetic error is at least
$\|h_{\mathrm{sh}}\|_{L^2(\Omega)}/(2\|B^*\|_{L^2(\Omega)})\approx0.3106$.
The missing flux is $(L/2)\log(r_{\mathrm{out}}/r_{\mathrm{in}})\approx0.4791$.
Both values agree to four decimal places with the ADSP-RaNN results
at all four widths.
Figure~\ref{fig:mhd_result_B} shows the magnetic field with the harmonic
mode included. At $m=1600$, AD-RaNN and AD3O-RaNN use different trial
spaces and numbers of free coefficients, with main solve times of
$1511.66$ and $78.51$ seconds, respectively.

The flux condition also affects the pressure. Write $h=h_{\mathrm{sh}}$.
Since $a$ is constant and $\nabla\times h=0$, we have
$(a\cdot\nabla)h=\nabla(a\cdot h)$. Also $\Delta h=0$.
If we omit the cut-flux condition, the fields
$(u^*,B^*-h/2,p^*-(\beta/2)a\cdot h)$ satisfy all the remaining
equations and boundary conditions. By symmetry, the pressure shift
has zero mean and $\|a\cdot h\|_{L^2(\Omega)}^2=\|h\|_{L^2(\Omega)}^2/3$.
The norm of the shift relative to $\|p^*\|_{L^2(\Omega)}$ is about
$0.3725$, close to the ADSP-RaNN pressure error of $0.3691$ at
$m=1600$. This comparison does not give a lower bound for the
discrete pressure error.

\end{document}